\documentclass[numbers,webpdf,imanum]{ima-authoring-template}

\usepackage{float}
\usepackage{etoolbox}
\usepackage{placeins}

\newcounter{imapanel}
\AtBeginEnvironment{figure}{\setcounter{imapanel}{0}}
\AtBeginEnvironment{figure*}{\setcounter{imapanel}{0}}
\newenvironment{imasubfigure}[2][t]
  {\begin{minipage}[#1]{#2}}
  {\end{minipage}}
\newcommand{\imasubcaption}[1]{%
  \stepcounter{imapanel}\par\smallskip
  \centering\small(\Alph{imapanel})\ #1\par}

\makeatletter
\newenvironment{imatimingtable}
  {\par\addvspace{\intextsep}\noindent\begin{minipage}{\linewidth}%
   \let\@makecaption\@tablecaption\captionsetup{type=table}}
  {\end{minipage}\par\addvspace{\intextsep}}
\makeatother

\makeatletter
\patchcmd{\@maketitle}
  {\hspace*{-.5pt}{\fontsize{10bp}{12pt}\selectfont\href{https://doi.org/\@DOI}{https://doi.org/\@DOI}}\\}
  {\ifx\@DOI\@empty\else
     \hspace*{-.5pt}{\fontsize{10bp}{12pt}\selectfont\href{https://doi.org/\@DOI}{https://doi.org/\@DOI}}\\%
   \fi}
  {}{\ClassWarning{ima-submission}{Could not patch the DOI placeholder}}
\patchcmd{\@maketitle}
  {{\fontsize{10bp}{12pt}\selectfont\leftskip0pt plus1fill\rightskip0pt plus1fill [\@history] \par}}
  {\ifx\@history\@empty\else
     {\fontsize{10bp}{12pt}\selectfont\leftskip0pt plus1fill\rightskip0pt plus1fill [\@history] \par}%
   \fi}
  {}{\ClassWarning{ima-submission}{Could not patch the history placeholder}}
\makeatother

\hypersetup{
  pdftitle={A fully discrete method for the fast solution of parabolic problems using model order reduction and the Laplace transform},
  pdfauthor={Michael Feischl, Fernando Henriquez, David Niederkofler},
  pdfsubject={Manuscript prepared for submission to the IMA Journal of Numerical Analysis},
  pdfkeywords={parabolic problems, model order reduction, Laplace transform, reduced basis methods, adaptive time stepping},
  pdfstartview={XYZ null null 2.4},
  pdffitwindow=false
}

\makeatletter
\if@twoside
  \@mparswitchfalse
\fi
\makeatother

\usepackage{mathtools}
\algdef{SE}[DOWHILE]{Do}{doWhile}{\algorithmicdo}[1]{\algorithmicwhile\ #1}%
\def\reg#1{\II}

\theoremstyle{thmstyleone}
\newtheorem{theorem}{Theorem}[section]
\newtheorem{proposition}[theorem]{Proposition}
\newtheorem{lemma}[theorem]{Lemma}

\newtheorem{assumption}[theorem]{Assumption}
\theoremstyle{thmstyletwo}
\newtheorem{remark}{Remark}
\theoremstyle{thmstyleone}
\numberwithin{equation}{section}

\def\R{{\mathbb R}}

\def\N{{\mathbb N}}
\def\Z{{\mathbb Z}}

\def\C{{\mathbb C}}

\def\MM{{\mathcal M}}

\def\PP{{\mathcal P}}

\def\II{{\mathcal I}}

\def\SS{{\mathcal S}}

\def\TT{{\mathcal T}}

\def\UU{\mathcal U}

\def\XX{{\mathcal X}}
\def\YY{{\mathcal Y}}

\DeclareMathOperator*{\argmin}{arg\,min}

\def\tend{{t_{\rm end}}}

\def\norm#1#2{\|#1\|_{#2}}
\def\Bignorm#1#2{\Big\|#1\Big\|_{#2}}
\def\Biggnorm#1#2{\Bigg\|#1\Bigg\|_{#2}}
\def\seminorm#1#2{\vert #1\vert_{#2}}
\def\set#1#2{\big\{#1\,:\,#2\big\}}

\def\eps{\varepsilon}

\def\normL2#1#2{\|#1\|_{L^2(#2)}}

\newcommand{\dual}[3][]{#1\langle#2\,,\,#3#1\rangle}

\def\T{\mathbb T}

\begin{document}

\DOI{}
\copyrightyear{2026}
\vol{00}
\pubyear{2026}
\access{}
\appnotes{Paper}
\copyrightstatement{}
\firstpage{1}

\title[Fully discrete Laplace-MOR]{A fully discrete method for the fast
solution of parabolic problems using model order reduction and the Laplace
transform}

\author{Michael Feischl, Fernando Henr\'iquez* and David Niederkofler
\address{\orgdiv{Institute for Analysis and Scientific Computing},
\orgname{TU Wien},
\orgaddress{\street{Wiedner Hauptstra{\ss}e 8--10},
\postcode{1040}, Vienna, \country{Austria}}}}

\authormark{Feischl et al.}

\corresp[*]{Corresponding author:
\href{mailto:fernando.henriquez@asc.tuwien.ac.at}{fernando.henriquez@asc.tuwien.ac.at}}

\abstract{
We consider an abstract parabolic problem with time-independent coefficients formulated in a Gelfand triple of finite-dimensional spaces. We propose a fully discrete algorithm for the fast and efficient numerical approximation of this problem, relying on two main tools: (i) a reduced-basis compression computed using the Laplace transform and (ii) an optimal-adaptive Radau IIA time-stepping scheme.
Before performing the time discretization, we construct a tailored finite-dimensional approximation space from samples of the Laplace-domain counterpart of the time evolution problem, which are then compressed to obtain a suitable reduced space.
Once this space has been computed, we discretize the resulting reduced system in time using the aforementioned Radau IIA scheme on a time mesh whose refinement is steered by a provably optimal adaptive algorithm.
A first contribution of this work is to prove that reduced-basis compression of the solution manifold based on Laplace-domain samples yields discretization-independent exponential convergence rates, thereby improving existing results. Building on this result, we derive a fully discrete error estimate that accounts for the dimension of the reduced space, the number of Laplace-domain samples used to construct it, and the error contributions arising from the adaptively refined time discretization.
Finally, we present numerical experiments supporting our theoretical findings and illustrating the advantages of the proposed method over standard discretization schemes in terms of accuracy and computational speed-up.
}

\keywords{parabolic problems, model order reduction, Laplace transform,
reduced basis methods, adaptive time stepping.}

\maketitle

\section{Introduction}
The fast and efficient solution of time-dependent partial differential equations
is an essential task in numerous applications within science and engineering.
A critical application is the thermal modelling and design of microelectronic
devices, where heat generated during operation must be dissipated to limit the
temperature rise. Predicting the resulting temperature distribution is therefore
an important part of the design process~\cite{sultan2019thermal,atienza2025thermal}.
This requires solving transient
heat-conduction problems, which are described by parabolic partial differential
equations, see,~e.g.,~\cite{meyer2017thermal}.
After a spatial discretization, these problems lead to finite-dimensional
systems of ordinary differential equations.
Furthermore, the numerical approximation in time of this system may become
computationally expensive when a fine temporal resolution is needed, when the
time interval is long, or when repeated simulations of the same model are
required.
Consequently, the increasing complexity of existing mathematical models therefore
calls for numerical methods that can reduce this computational cost without
compromising accuracy.

In this work, we construct and analyze a fully discrete method for the fast and
accurate numerical approximation of parabolic problems with time-independent
coefficients. The method combines reduced-basis compression based on the Laplace
transform with an optimal-adaptive Radau IIA time-stepping scheme. The Laplace
transform allows us to construct a smaller computational model before
discretizing the evolution in time, thereby reducing the size of the problems
solved at each time step. The adaptive scheme then adjusts the time resolution
to the behaviour of the solution, concentrating the computational effort where
greater accuracy is needed. We analyze the complete procedure to understand how
model reduction and time discretization contribute to the overall error and how
their accuracy depends on the computational effort. Numerical experiments
illustrate the accuracy and computational savings of the proposed approach.

\subsection{Model Order Reduction}
Model order reduction (MOR) encompasses a family of techniques aiming at reducing
the complexity of high-dimensional problems. The success of MOR is based on the
identification of an intrinsic low-dimensional structure in the full-order
model, even when its high-fidelity discretization involves a large number of
degrees of freedom. The high-fidelity approximation can then be replaced by one
of considerably lower computational complexity that can still be rapidly and
accurately evaluated.

Among the many techniques covered by MOR, the reduced basis (RB) method stands
as one of the most commonly used. It is divided into an offline and an online
phase. In the offline phase, one computes a collection of high-fidelity
solutions, usually referred to as snapshots, and uses them to construct a
reduced space. In the online phase, the high-fidelity model is projected onto
this space, and only a system of much smaller dimension needs to be solved. Two
main approaches are commonly used to construct the reduced basis, namely Proper
Orthogonal Decomposition (POD)~\cite{liang2002proper} and greedy strategies
\cite{hesthaven2014efficient,bui-thanh_model_2008,buffa_priori_2012,devore_greedy_2013}.
POD extracts the basis from the singular value decomposition of a prescribed
snapshot set. Greedy strategies instead select snapshots sequentially according
to their contribution to the approximation of the solution manifold. There
exists a vast literature on RB methods for stationary problems with certified
error control. We refer to
\cite{hesthaven2016certified,quarteroni2015reduced,prud2002reliable,rozza2014fundamentals}
for further details.

\subsection{MOR for Time-Dependent Problems}
For time-dependent problems, a variety of MOR approaches have been proposed.
These include RB methods for linear evolution equations
\cite{haasdonk2008reduced}, structure-preserving methods, and non-intrusive or
data-driven techniques. We refer to~\cite{Hesthaven2022} for a recent survey. In
time-domain snapshot-based methods, the snapshots are computed by discretizing
the evolution problem in time. Consequently, the
offline stage depends on a particular time-stepping scheme and temporal grid,
and the snapshot set already contains a temporal discretization error. Moreover,
many intermediate high-fidelity solutions may be required when the time interval
is long or when a fine temporal resolution is needed.

An alternative path for constructing a reduced model consists of applying
the Laplace transform to the original evolution problem. This yields a family of
time-independent problems that depend solely on the complex Laplace variable.
The latter can be interpreted as a parameter, and a reduced basis can be
constructed in the Laplace domain using available techniques for stationary
problems. The corresponding shifted problems are independent of each other and
can be solved without time-stepping the high-fidelity evolution problem.
The Laplace transform also
contains information on the complete time evolution rather than only on a
prescribed collection of time nodes.

A related perspective is provided by system-theoretic MOR for linear dynamical
systems, including balanced truncation and interpolatory reduction, where the
objective is to preserve the relation between inputs and observed
outputs~\cite{antoulas2005approximation}. Rational Krylov methods construct
projection spaces by solving shifted linear systems associated with the
transfer function~\cite{antoulas2020interpolatory}. In particular, the iterative
rational Krylov algorithm (IRKA) updates the interpolation points to target
first-order conditions for $\mathcal{H}_2$-optimal
reduction~\cite{gugercin2008h_2}. These interpolatory methods share with the
approach considered here the use of Laplace-domain information without
time-stepping the full system. Their approximation criteria concerns an
input--output map, whereas our analysis focus on the
fully discrete approximation of the corresponding parabolic problem.

For parabolic problems, the inverse Laplace transform can also serve directly
as a time solver. In this case, the solution at a given time is recovered by numerical
quadrature of an inverse Laplace integral, rather than by advancing from one
time level to the next. This use of the Laplace transform as a
time-discretization method for parabolic problems is described
in~\cite{thomee2006galerkin}. MOR can then reduce the cost of solving the shifted
problems needed to evaluate the integral, as in
\cite{huynh_laplace_2011,guglielmi2023model}. In particular,
\cite{guglielmi2023model} applies the same contour integral formulation to the
full and reduced problems. More recently, \cite{gugercin2026contour} extended
this point of view to parametric linear control systems and constructed the
projection spaces using a greedy algorithm driven by an error estimate for the
contour integral method.

The Laplace Transform Model Order Reduction (LT-MOR) method introduced
in~\cite{henriquez2026fast} follows a different route. Laplace-domain samples
are used only to construct a single reduced space. The evolution problem is
then projected onto this space and solved using a time-stepping scheme. No
numerical inversion of the Laplace transform is performed, and the reduced
space can be combined with a time integrator chosen according to the problem at
hand.

\subsection{Optimal Adaptivity in Time}
The separation between the construction of the reduced space and the time
discretization allows us to select the latter independently.
We use this freedom to choose an adaptive method that controls the
temporal error and allocates time steps according to the solution behaviour.

For parabolic problems, the lack of symmetry and coercivity in the
space--time formulation prevents a direct use of the orthogonality arguments
familiar from elliptic problems. The analysis in~\cite{infsup} derives the
required quasi-orthogonality from uniform inf-sup stability and proves rate
optimality for adaptive Crank--Nicolson time stepping under a CFL condition
coupling the temporal and spatial resolutions.

The analysis in~\cite{feischl2026optimaltimev2} removes this CFL
restriction for Radau IIA methods with at least two stages. It introduces an
equivalent conforming Petrov--Galerkin formulation with trial and test spaces
that remain nested under the prescribed refinements. Uniform inf-sup stability
on moderately graded time meshes then provides the quasi-orthogonality needed
for the optimality proof.

With residual-based estimation and D\"orfler marking using a
sufficiently small marking parameter, the adaptive algorithm is rate optimal:
its estimator decays, with respect to the number of time steps, at every
algebraic rate achievable by admissible refinements. Equivalently, this
concerns the space--time error plus data oscillation. The optimality constant
is independent of the dimension of the spatial approximation space, which is
essential for applying the result to reduced spaces of different dimensions.
We therefore use this algorithm to discretize the reduced evolution problem.

\subsection{Main Contribution}
The primary objective of this work is to extend and improve the LT-MOR method
introduced in~\cite{henriquez2026fast}. In particular, we aim to provide a fully
discrete convergence result that accounts for the reduced-basis compression,
the numerical sampling in the Laplace domain, and the adaptive time
discretization analyzed in~\cite{feischl2026optimaltimev2}. The method is
divided into two main steps.

\begin{enumerate}
\item \emph{Offline.} Firstly, we apply the Laplace transform to the
time-dependent parabolic PDE and obtain a family of elliptic PDEs depending on
the complex Laplace variable. We solve these problems on a judiciously selected
a priori set of instances of the Laplace variable and, using POD, construct a
reduced basis tailored to the problem.
This construction does not require the computation of high-fidelity solution
using a particular time-stepping scheme.

\item \emph{Online.} In the second step, we project the parabolic
evolution problem onto the reduced space constructed offline, obtaining a
smaller system for the time-dependent coefficients of the reduced solution.
We discretize this system using the optimal-adaptive Radau IIA method
of~\cite{feischl2026optimaltimev2}. Refinement of the time mesh is steered by
a residual a posteriori error estimator, while the reduced space remains
fixed.
\end{enumerate}

The analysis presented here improves the results in~\cite{henriquez2026fast} in
three respects. First, while the reduced space therein is constructed using
snapshots of the solution, here we use an augmented collection containing
Laplace-domain samples of both the solution and its time derivative. This allows
us to control the reduced-basis error in the space--time norm used below. Second,
the estimate in~\cite{henriquez2026fast} contains an inverse-inequality constant,
and its convergence factor depends on the extremal eigenvalues of the spatially
discrete operator. These quantities may deteriorate as the spatial
discretization is refined. The convergence rate obtained here is independent of
them. Any remaining dependence on the spatial discretization enters only through
the displayed norms of the data. Finally, although~\cite{henriquez2026fast}
accounts for the reduced dimension and the numerical sampling in the Laplace
domain, it does not include the error introduced by the subsequent time
discretization of the reduced problem. In the present work, the Laplace-domain
sampling error is quantified separately and combined with the error of the
optimal-adaptive Radau IIA scheme. We thus obtain a fully discrete estimate that
accounts simultaneously for the reduced dimension, the number of Laplace
samples, and the adaptive time discretization.

\subsection{Outline}
This work is organized as follows. In Section~\ref{sec:model_problem}, we
introduce the model problem to be used throughout this work, namely a linear
parabolic problem with time-independent coefficients, and recall the Radau IIA
time-stepping scheme together with the corresponding adaptive algorithm and its
optimal-adaptive properties. Section~\ref{sec:MOR_Laplace_Parabolic} introduces
the Laplace Transform Model Order Reduction method as presented in
\cite{henriquez2026fast}, and recalls the main tools and concepts used in the
subsequent analysis. In particular, we prove that the model problem under
consideration is amenable to a reduced-basis compression with a guaranteed
exponential rate of convergence that does not depend on the underlying discrete
finite-dimensional space. In Section~\ref{sec:fully_discrete}, we present a
complete error analysis which accounts not only for the reduced-basis
compression error and the application of the adaptive Radau IIA time-stepping
scheme, but also for the error introduced by the Laplace-domain
sampling needed for the practical computation of the tailored reduced-basis space.
Section~\ref{sec:numerical_results} presents comprehensive numerical experiments
supporting our theoretical claims. Finally,
Section~\ref{sec:concluding_remarks} provides some concluding remarks and
sketches directions for future research.

\section{Model Problem \& Discretization}
\label{sec:model_problem}
We consider a Gelfand triplet $V \hookrightarrow H \hookrightarrow V^\star$ and its discretization by a finite-dimensional subspace $Z\subset V$. With an elliptic and self-adjoint operator $A: V \to V^\star$ one can pose the abstract parabolic problem with time-independent coefficients on the time interval $[0,\tend]$ for the finite-dimensional Gelfand triplet induced by $Z$.
Given $u_0\in Z$ and $f\in H^1(0,\tend;Z^\star)$, we seek $u\in\XX_Z:=L^2(0,\tend;Z)\cap H^1(0,\tend;Z^\star)$ satisfying
\begin{align}\label{eq:parabolic_problem}
\begin{split}
    (\partial_t+A)u &= f\quad\text{in } [0,\tend]\times Z^\star,\\
u(0)&=u_0\quad\text{in } Z.
\end{split}
\end{align}
We equip $\XX_Z$ with the norm
\begin{equation*}
    \norm{u}{\XX_Z}^2
    \coloneqq
    \norm{u}{L^2(0,\tend;Z)}^2
    +
    \norm{\partial_tu}{L^2(0,\tend;Z^\star)}^2.
\end{equation*}
The natural test space for this problem is given by $\YY_Z:=L^2(0,\tend;Z)$. We denote the $Z^\star,Z$ duality brackets and the $H$-inner product by $\dual{\cdot}{\cdot}$, where its meaning will be clear from the context. We slightly abuse notation and write $Au$ and $A^{-1}u$ for the pointwise application in time of $A$ and $A^{-1}$, respectively, i.e., $(Au)(t):=Au(t)$. We recall the well-known inf-sup stability result, which can be found in e.g. \cite[Theorem 5.1]{wavelet_schwab}, for completeness.
\begin{lemma}\label{lem:infsupcont}
Given $u\in\XX_Z$, the test function  $v:=A^{-1}(\partial_t u + Au) \in \YY_Z$ satisfies
\begin{align}\label{eq:infsup}
\begin{split}
    C\norm{(\partial_t +A)u}{L^2(0,\tend;Z^\star)}^2
&\geq  \int_0^\tend \dual{(\partial_t +A)u}{ v}\,dt\\
&\geq c \norm{u}{\XX_Z}^2 + \norm{u(\tend)}{H}^2-\norm{u(0)}{H}^2
\end{split}
\end{align}
and $\norm{v}{\YY_Z}\leq \sqrt{2} \norm{A^{-1}}{Z^\star \to Z}
\max\{1,\norm{A}{Z\to Z^\star}\}\norm{u}{\XX_Z}$. The ellipticity constant $c_A$ of $A\colon Z\to Z^\star$ defines $C:=\norm{A^{-1}}{Z^\star\to Z}$ and $c:=\min\{c_A,c_A/\norm{A}{Z\to Z^\star}^2\}$. Using energy norms on $Z$ and $Z^\star$ with respect to the operator $A$ gives $c=C=1$.
\end{lemma}

\subsection{Radau IIA Time-Stepping Schemes}
\label{sec:modCN}
Following \cite{feischl2026optimaltimev2}, let $\TT$ denote a time-mesh for the interval $[0,\tend]$ of the form
\begin{align*}
\TT = \set{T_i=[t_{i-1},t_{i}]}{i=1,\ldots,\#\TT,\,t_0=0<t_1<\ldots<t_{\#\TT}=\tend}.
\end{align*}
We may also index the time nodes $t_i$ with the elements $T\in\TT$, i.e., $T=[t_T,t_{T+1}]$.
Provided a finite-dimensional vector space $W$,
we define the following polynomial piecewise polynomial spaces
\begin{align}\label{eq:defS2}
\begin{split}
\PP^k(T;W)&:=\set{v\in L^2(T;W)}{v\text{ is a polynomial of degree at most $k$}},\\
\PP^k(\TT;W)&:=\set{v\in L^2(0,\tend;W)}{v|_T \in \PP^k(T;W)\text{ for all }T\in\TT},\\
\SS^k(\TT;W)&:=\set{v\in H^1(0,\tend;W)}{v|_T \in \PP^k(T;W)\text{ for all }T\in\TT}\quad\text{and}\\
\XX_\TT(W)&:=\SS^k(\TT;W).
\end{split}
\end{align}
Define $\Pi_\TT^k\colon L^2(0,\tend;Z^\star)\to \PP^k(\TT;Z^\star)$ as the $L^2$-orthogonal projection onto piecewise polynomials of order $k$ in time.
For $k\geq 2$, the following characterization of Radau IIA time-stepping to approximate the solution of \eqref{eq:parabolic_problem} is introduced in \cite{feischl2026optimaltimev2}: we seek $u_\TT\in\XX_\TT(Z)$ satisfying $u_\TT(0)=u_0\in Z$ and
\begin{align}\label{eq:cnscheme}
\int_0^\tend \dual{\partial_t u_\TT}{v}+\dual{Au_\TT}{v}\,ds &= \int_0^\tend \dual{f}{v}\,ds \quad\text{for all }v\in \PP^{k-2}(\TT;Z),\\
\dual{\partial_t u_\TT(t_{T+1})}{v}+\dual{Au_\TT(t_{T+1})}{v}&= \dual{\Pi_\TT^{k} f(t_{T+1})}{v} \quad\text{for all }T\in\TT\text{ and }v\in Z.\notag
\end{align}
\subsection{The Adaptive Time-Stepping Algorithm}
\label{sec:adaptive_algorithm}
The adaptive time-stepping algorithm (Algorithm~\ref{alg:timeadapt} ahead) uses the standard adaptive loop known from stationary mesh refinement and selects elements by D\"orfler marking. It uses the elementwise residual-based error estimator
\begin{align}\label{eq:estimator}
\begin{split}
     \eta_{\TT}^2&:=\sum_{T \in \TT}\eta_{\TT}(T)^2, \\
    \eta_{\TT}(T)^2&:=|T|^2 \norm{\partial_t f-\partial_t^2u_{\TT} -\partial_t Au_{\TT}}{L^2(T,Z^\star)}^2,
\end{split}
\end{align}
which is a quasi upper bound for the error $\norm{u-u_\TT}{\XX_Z}$.
For $k=2$, each refined element $T$ must be split into three equal parts
$\TT_T:=\{T_1,T_2,T_3\}$, whereas for $k>2$ bisection into $\TT_T:=\{T_1,T_2\}$ suffices.
Moreover, as outlined in more detail in \cite{feischl2026optimaltimev2}, it is required that the mesh elements do not grow too fast in size in the forward time direction, i.e., there exists $G_0>1$ with
\begin{align}\label{eq:graded}
   |T_{i+1}|/|T_i| \leq G_0 \quad\text{for all }T_i, T_{i+1} \in\TT.
\end{align}
Provided an initial time mesh $\TT_0$,
the marking parameter $0<\theta<1$, and the grading parameter
\begin{align*}
    g_0\geq |T_{i+1}^0|/|T_i^0| \quad \text{ for all } T_i^0, T_{i+1}^0 \in \TT_0.
\end{align*}
the adaptive algorithm reads as follows:
\begin{algorithm}[H]
\caption{Adaptive time stepping}\label{alg:timeadapt}
\begin{algorithmic}[1]
\For{$\ell=0,1,2,\ldots$}
    \State Solve~\eqref{eq:cnscheme} to obtain $u_\ell:=u_{\TT_\ell}$
    \State Compute $\eta_\ell(T):= \eta_{\TT_\ell}(T)$ for all $T\in\TT_\ell$
    \State Find a set of minimal cardinality $\MM_\ell\subseteq \TT_\ell$ such that
    \begin{align*}
        \sum_{T\in\MM_\ell}\eta_\ell(T)^2\geq \theta \eta_\ell^2
    \end{align*}
    \Do
    \State Define $\UU:=\set{T_{i+1}\in\TT_\ell\setminus\MM_\ell}{T_i \in \MM_\ell \text{ and }|T_{i+1}|/|T_i|>g_0}$
    \State Set $\MM_\ell:=\MM_\ell\cup \UU$
    \doWhile{$\UU\neq \emptyset$}

    \State Set
    $\displaystyle
    \TT_{\ell+1}
    :=
    \left(\bigcup_{T\in\MM_\ell}\TT_T\right)
    \cup(\TT_\ell\setminus\MM_\ell)$.
\EndFor
\end{algorithmic}
\end{algorithm}
Let $\TT_0$ be some uniform initial mesh, and denote by $\T$ the set of all meshes that can be obtained via recursive bisections (for $k>2$) and trisections (for $k=2$) starting from $\TT_0$ (without any grading).
The following result has been proved in \cite{feischl2026optimaltimev2}.

\begin{theorem}[{\cite[Thm 3.1]{feischl2026optimaltimev2}}]\label{thm:optimal_timestepping}
    Let the initial mesh be $\TT_0$. Moreover, let the marking parameter $0<\theta\leq 1$ be sufficiently small. Given $s_Z>0$, define
    \begin{align}\label{eq:approxclass}
        C_{\rm approx}:=\sup_{N\in\N}\inf_{\substack{\TT\in\T\\\#\TT-\#\TT_0\leq N}} \eta_\TT N^{s_Z}.
    \end{align}
    The adaptive algorithm produces a sequence of meshes $\TT_\ell$ and solutions $u_\ell\in\XX_{\TT_\ell}(Z)$ that satisfy
    \begin{align*}
       \eta_\ell\leq C_{\rm opt}C_{\rm approx} \#\TT_\ell^{-s_Z}\quad\text{for all }\ell\in\N,
    \end{align*}
    where the constant $C_{\rm opt}$ is independent of $\ell$, $u$, and the subspace $Z$.
\end{theorem}
\begin{remark}\label{rem:error_oscillation}
    Note that the optimality result of Theorem~\ref{thm:optimal_timestepping} can equivalently be formulated in terms of the sum of error and data oscillations
    \begin{align*}
        \norm{u-u_\ell}{\XX_Z} + \Big(\sum_{T \in \TT_\ell}|T|^2 \norm{\partial_t (f-\Pi^k_\TT f)}{L^2(T,Z^\star)}^2\Big)^{1/2} \simeq \eta_\ell.
    \end{align*}
\end{remark}

Theorem \ref{thm:optimal_timestepping} shows that the adaptive algorithm
attains every convergence rate $s_Z>0$ for which the corresponding
approximation-class constant $C_{\rm approx}$ is finite. Moreover, the
constant $C_{\rm opt}$ is independent of the space $Z$. This is particularly
important because, in what follows, different finite-dimensional spaces $Z$
are used in the discrete approximation.

\section{Model Order Reduction Using the Laplace Transform}
\label{sec:MOR_Laplace_Parabolic}
In this section, we consider a finite-dimensional subspace $V_h \subset V$ and the abstract parabolic problem introduced in \eqref{eq:parabolic_problem} for $Z=V_h$, equipped with the initial condition $u_0=u_{0,h} \in V_h$.
In the following, we denote its solution by $u_h \in \XX_h\coloneqq \XX_{V_h}$,
i.e., $u_h$ is the solution of
\begin{align}\label{eq:parabolic_problem_V_h}
\begin{split}
    (\partial_t+A)u_h &= f\quad\text{in } (0,\tend]\times V_h^\star,\\
u_h(0)&=u_{0,h}\quad\text{in } V_h.
\end{split}
\end{align}
\subsection{The LT-MOR Method}
\label{sec:laplace_transform}
For the sake of simplicity, in the following, we do not distinguish between a
Hilbert space and its complexification when clear from the context. We assume
that $A$, $f$, and $u_{0,h}$ are real-valued.
Recall that the Laplace transform of a causal signal $g: [0,\infty)\rightarrow \C$
is defined as
\begin{equation*}
	\widehat{g}(s)
	\coloneqq
	\int_{0}^{\infty}g(t) e^{-st} d{t},
	\quad
	s \in \mathbb{C}.
\end{equation*}
By assumption, the right-hand side satisfies $f \in H^1(0,\tend;V_h^\star)$. To employ the Laplace transform, we fix an extension of $f$ from $(0,\tend)$ to $\R_+$ with the regularity and decay properties required below, and consider \eqref{eq:parabolic_problem_V_h} on $\R_+$. For the sake of simplicity, in what follows, we refer to this extension again as $f$.
For $\alpha \geq 0$, we set
$
	\Pi_\alpha \coloneqq \left\{ z\in \mathbb{C}: \Re\{z\} >\alpha \right\}.
$
Following \cite[Chapter 4]{RR97} and \cite[Section 6.4]{hille1996functional},
we introduce the Hardy spaces $\mathscr{H}^{p}_\alpha(V)$ of holomorphic functions $f:\Pi_\alpha\rightarrow V$ for a complex Hilbert space $V$, $\alpha\in\R$, and $p\in [1,\infty)$, equipped with the norm
$$
	\norm{f}{\mathscr{H}^{p}_\alpha(V)}
	\coloneqq
	\sup_{\sigma>\alpha}
	\left(
		\int_{-\infty}^{+\infty}
		\norm{
			f(\sigma+\imath \tau)
		}{V}^p
		\frac{
		\normalfont\text{d}
		\tau}{2\pi}
	\right)^{\frac{1}{p}}.
$$
The well-known Paley-Wiener Theorem~\cite[Section 4.8, Theorem E]{RR97} states that $\widehat{(\cdot)}:
	L^2_\alpha(\R_+;V)
	\rightarrow
	\mathscr{H}^2_\alpha(V)$ is an isometric isomorphism, i.e.,
\begin{equation}\label{eq:norm_equiv}
	\norm{f}{L^2_\alpha\left(\mathbb{R}_+;V\right)}
	=
	\norm{
		\widehat{f}
	}{\mathscr{H}^2_\alpha\left(V\right)},
\end{equation}
where $L^2_\alpha(\R_+;V)$ denotes the weighted space containing all Bochner measurable functions $f: \R_+ \to V$ such that
\begin{align*}
    \norm{f}{L^2_\alpha(\R_+;V)}\coloneqq \Big(\int_0^\infty \norm{f(t)}{V}^2 e^{-2\alpha t} \, \mathrm{d}t \Big)^{1/2}< \infty.
\end{align*}
The application of the Laplace transform to
\eqref{eq:parabolic_problem_V_h} shows that $\widehat{u}_h$, i.e.,
the Laplace transform of $u_h$, solves the following problem in
the Laplace domain: for each $s \in \Pi_\alpha$,
\begin{equation}\label{eq:laplace_domain_heat}
    \left(
        s + A
    \right)
    \widehat{u}_h(s)
    =
    \widehat{f}(s)
    +
    u_{0,h}
    \quad
    \text{in } V^\star_h.
\end{equation}
As proposed in~\cite{henriquez2026fast}, we perform a reduced-basis compression of the solution to the time-continuous problem \eqref{eq:parabolic_problem_V_h} by approximating the set
\begin{equation*}
    \mathcal{M}
    \coloneqq
    \left\{
        u_h(t): \; t \in \mathbb{R}_+
    \right\}
    \subset V_h,
\end{equation*}
using the Laplace-transformed problem \eqref{eq:laplace_domain_heat}
at the continuous level, i.e., without any time-stepping.
More precisely, we construct a finite-dimensional subspace $V^{(\text{rb})}_R \subset V_h$ of reduced dimension $R\ll {\rm dim}(V_h)$ which still provides a good approximation of the elements in $\mathcal{M}$, i.e.,
\begin{equation}\label{eq:min_time_domain_2}
	{V}^{\text{(rb)}}_R
	=
	\argmin_{
	\substack{
		V_R \subset {V}_h
		\\
		\text{dim}(V_R)\leq R
	}
	}
    \varepsilon
    \left(
        V_R
    \right),
\end{equation}
where  ${P}_{V_R}: V_h \rightarrow V_R$ denotes the $V_h$--orthogonal projection
onto $V_R \subset V_h$ and
\begin{equation}\label{eq:min_epsilon_time}
    \varepsilon
    \left(
        V_R
    \right)
    \coloneqq
    \norm{
		{\widehat{ {u}_h}}
		-
		{P}_{V_R}
		{\widehat{ {u}_h}}
		}{{\mathscr{H}^2_\alpha({V}_h)}}^2
    +
		\norm{
			{\widehat{
        \partial_t
            u_h}
    			-
			      {P}_{V_R}
           \widehat{\partial_t  {u}_h }
        }
		}{{\mathscr{H}^2_\alpha(V_h)}}^2.
\end{equation}
Observe that the second term in \eqref{eq:min_epsilon_time} is measured in
$V_h$. Its finiteness follows from Lemma~\ref{lem:add_reg_derivative}.
Following \cite{henriquez2026fast}, the continuous embedding
$V_h\hookrightarrow V_h^\star$ and an application of the Paley--Wiener
theorem~\eqref{eq:norm_equiv} yield
\begin{align}\label{eq:eps_V_R_Laplace}
\begin{split}
   \norm{u_h-{P}_{V_R}u_h}{\XX_h}^2
   &\lesssim
   \norm{u_h-{P}_{V_R}u_h}{L^2(0,\tend;V_h)}^2
   +
   \norm{\partial_t(u_h-{P}_{V_R}u_h)}{L^2(0,\tend;V_h)}^2
   \\
   &\leq e^{2\alpha\tend}\varepsilon(V_R).
\end{split}
\end{align}
This justifies the choice of $\varepsilon
    \left(
        V_R
    \right)$.
This perspective allows us to compute an approximation of the reduced space ${V}^{\text{(rb)}}_R$ without any time-stepping method.
In contrast to~\cite{henriquez2026fast}, we incorporate both the solution $u_h \in \XX_h$ and its time derivative $\partial_t u_h$. Thus, the construction approximates the augmented solution manifold
\begin{equation*}
    \mathcal{M}_{\rm aug}
    \coloneqq
    \left\{
        \bigl(u_h(t),\partial_tu_h(t)\bigr):\; t\in\R_+
    \right\}
    \subset V_h\times V_h.
\end{equation*}
Once the reduced space $V_R^{\normalfont\text{(rb)}} \subset V_h$ has been constructed, we consider the solution $u_R^{\rm (rb)} \in \XX_R^{\rm (rb)}:=\XX_{V_R^{\rm (rb)}}$ to problem \eqref{eq:parabolic_problem} for $Z=V_R^{\rm (rb)}$ and initial condition  $P_{R}^{\rm (rb)}u_{0,h} \in V_R^{\rm (rb)}$, where $P_{R}^{\rm (rb)}:=P_{V_R^{\rm (rb)}}$. Namely, $u_R^{\rm (rb)}$ is the solution to
\begin{align}\label{eq:parabolic_problem_V_R}
\begin{split}
    (\partial_t+A)u_R^{\rm (rb)} &= f \quad\text{in } (0,\tend]\times {V_R^{\rm (rb)}}^\star,\\
u_R^{\rm (rb)}(0)&=P_R^{\rm (rb)}u_{0,h}\quad\text{in } V_R^{\rm (rb)}.
\end{split}
\end{align}
Here, the operator $A$ and the right-hand side $f$ are understood through their restrictions to the reduced test space $V_R^{\rm (rb)}$.
This parabolic evolution problem posed in $\XX_R^{\rm (rb)}$ is further approximated in time by Radau IIA time-stepping, thus yielding fully discrete solutions $u_{R,\TT}^{\rm (rb)} \in \XX_\TT(V_R^{\rm (rb)})$ on a mesh $\TT \in \mathbb{T}$.
In the following, for a subspace $W\subset V_h$, we denote by
$\iota_W:W\hookrightarrow V_h$ the inclusion and by
$\iota_W^\star:V_h^\star\to W^\star$ its dual restriction. Thus,
$(\iota_W^\star\ell)(w)=\ell(w)$ for all $\ell\in V_h^\star$ and $w\in W$.
For $w_h\in\XX_h$ and $w_W\in\XX_W$, we set
\begin{equation}\label{eq:mixed_energy_norm}
\begin{aligned}
    \norm{w_h-w_W}{\mathcal X_W}^2
    \coloneqq
    \norm{w_h-w_W}{L^2(0,\tend;V_h)}^2
    +
    \norm{\iota_W^\star\partial_tw_h-\partial_tw_W}
         {L^2(0,\tend;W^\star)}^2.
\end{aligned}
\end{equation}
When both trajectories are $W$-valued, this is the natural $\XX_W$-norm, with
the norm on $W$ inherited from $V_h$. Furthermore, for $w_h\in\XX_h$,
\begin{equation}\label{eq:mixed_ambient_control}
    \norm{w_h}{\mathcal X_W}
    \leq \norm{w_h}{\XX_h}.
\end{equation}
As a consequence of Theorem \ref{thm:optimal_timestepping}, we have the following result.
\begin{theorem}\label{thm:convergence_time_approx_V_rb_R}
Consider the setting of Theorem \ref{thm:optimal_timestepping}
and $V^{\normalfont\text{(rb)}}_R$ as in \eqref{eq:min_time_domain_2}.
Let $u_h \in \XX_h$ be the solution of \eqref{eq:parabolic_problem_V_h}
and let $u^{\normalfont\text{(rb)}}_{R,\TT_\ell}\in \XX_{\TT_\ell}(V_R^{\rm (rb)})$ be a sequence of solutions obtained from Algorithm~\ref{alg:timeadapt} applied to problem \eqref{eq:parabolic_problem_V_R}.
Then, for each $R \in \N$, we have
\begin{align*}
    \norm{
        u_h
        -
        u^{\normalfont\text{(rb)}}_{R,\TT_\ell}
    }{\mathcal X_R^{\rm (rb)}}
    \lesssim
    \min
    \left\{
        \eta_{\ell}^{\rm (rb)},
        C_{\rm approx}^{\rm (rb)}
        \#\TT_\ell^{-{s^{\rm (rb)}_R}}
    \right\}
    +
    \norm{
        u_h - P^{\normalfont\text{(rb)}}_R u_h
    }{\mathcal X_R^{\rm (rb)}}
    \quad
    \text{for all }\ell\in\N,
\end{align*}
where ${s^{\rm (rb)}_R}>0$ is the optimal rate in the sense of~\eqref{eq:approxclass} for $Z=V_R^{\rm (rb)}$, $C_{\rm approx}^{\rm (rb)}$ is the corresponding approximation-class constant, and $\eta_{\ell}^{\rm (rb)}$ is the estimator in \eqref{eq:estimator} associated with $Z=V_R^{\rm (rb)}$.
\end{theorem}

\begin{proof}
Let $u^{\normalfont\text{(rb)}}_{R} \in \mathcal{X}^{\normalfont\text{(rb)}}_{R}$ be the solution to \eqref{eq:parabolic_problem_V_R}, and set
\begin{equation*}
    \rho^{\text{(rb)}}_R
    \coloneqq
        u^{\text{(rb)}}_R - P^{\text{(rb)}}_R u_h
    \in
    \mathcal{X}^{\text{(rb)}}_R.
\end{equation*}
Therefore, $\rho^{\text{(rb)}}_R(0) = 0$.
By Lemma~\ref{lem:infsupcont}, with $\YY_R^{\rm (rb)}:= \YY_{V_R^{\rm (rb)}}$, we obtain
\begin{equation*}
\begin{aligned}
    \norm{\rho^{\text{(rb)}}_R}{\mathcal{X}^{\text{(rb)}}_R}
    &
    \lesssim
    \sup_{v^{\text{(rb)}}_R \in \YY^{\text{(rb)}}_R \setminus\{0\}}
    \frac{
        \displaystyle\int_0^\tend
        \dual{
            (\partial_t + A)\rho^{\text{(rb)}}_R
        }{
            v^{\text{(rb)}}_R
        } \,\text{d}t
    }{
        \norm{v^{\text{(rb)}}_R}{\YY^{\text{(rb)}}_R}
    }
    \\
    &
    \hspace{-0.5cm}
    =
    \sup_{v^{\text{(rb)}}_R \in \YY^{\text{(rb)}}_R \setminus\{0\}}
    \frac{
        \displaystyle\int_0^\tend
        \dual{
            f
        }{
            v^{\text{(rb)}}_R
        }
        -
        \dual{
            (\partial_t + A)
            P^{\text{(rb)}}_R u_h
        }{
            v^{\text{(rb)}}_R
        }
        \,\text{d}t
    }{
        \norm{v^{\text{(rb)}}_R}{\YY^{\text{(rb)}}_R}
    }
    \\
    &
    \hspace{-0.5cm}
    =
    \sup_{v^{\text{(rb)}}_R \in \YY^{\text{(rb)}}_R \setminus\{0\}}
    \frac{
        \displaystyle\int_0^\tend
        \dual{
            (\partial_t + A)u_h
        }{
            v^{\text{(rb)}}_R
        }
        -
        \dual{
            (\partial_t + A)
            P^{\text{(rb)}}_R u_h
        }{
            v^{\text{(rb)}}_R
        }
        \,\text{d}t
    }{
        \norm{v^{\text{(rb)}}_R}{\YY^{\text{(rb)}}_R}
    }.
\end{aligned}
\end{equation*}
This immediately yields
\begin{equation*}
    \norm{\rho^{\text{(rb)}}_R}{\mathcal{X}^{\text{(rb)}}_R}
    \lesssim
    \norm{
        \iota_{V_R^{\rm (rb)}}^\star\partial_t
        \left(
            u_h
            -
            P^{\text{(rb)}}_R
            u_h
        \right)
    }{L^2(0,\tend; {V_R^{\normalfont\text{(rb)}}}^\star)}
    +
    \norm{
        u_h - P^{\text{(rb)}}_R u_h
    }{L^2(0,\tend;V_h)}.
\end{equation*}
Theorem~\ref{thm:optimal_timestepping}, the reliability of the error estimator, and repeated applications of the triangle inequality yield
\begin{align*}
    \norm{
        u_h
        -
        u^{\normalfont\text{(rb)}}_{R,\TT_\ell}
    }{\mathcal X_R^{\rm (rb)}}
    \leq
    &
    \norm{u_R^{\rm (rb)}-u_{R,\TT_\ell}^{\rm (rb)}}{\XX_R^{\rm (rb)}} + \norm{
        u_h
        -
        P_R^{\rm (rb)}u_h}
    {\XX_R^{\rm (rb)}}
    +\norm{
        u_R^{\rm (rb)}
        -
         P_R^{\rm (rb)}u_h
    }{\XX_R^{\rm (rb)}}\\
    \lesssim
    & \min
    	\left\{
		\eta_{\ell}^{\rm (rb)},C_{\rm approx}^{\rm (rb)}\#\TT_\ell^{-{s^{\rm (rb)}_R}}
	\right\}
    +
    \norm{
        u_h - P^{\normalfont\text{(rb)}}_R u_h
    }{\mathcal X_R^{\rm (rb)}}.
\end{align*}
This concludes the proof.
\end{proof}

\begin{remark}\label{rem:reduced_time_stepping}
The significance of Theorem~\ref{thm:convergence_time_approx_V_rb_R} is as
follows. Instead of applying the optimal adaptive time-stepping method from
Section~\ref{sec:modCN} to the high-fidelity problem
\eqref{eq:parabolic_problem_V_h}, we consider this problem discretized in
$V_R^{\rm (rb)}$, determined in \eqref{eq:min_time_domain_2}.
\end{remark}

\subsection{Exponential Convergence}\label{sec:exp_conv}
For $d \in (0,\pi/2)$, we set
\begin{equation*}
    \widehat{\mathcal{D}}_d
    \coloneqq
    \left\{
        z \in \mathbb{C}:
        \seminorm{\Im\{z\}}{} < d
    \right\}
    \quad
    \text{and}
    \quad
    {\mathcal{D}}_d
    \coloneqq
    \left\{
        z \in \mathbb{C}:
        \seminorm{\operatorname{Arg}(z+\sqrt{1+z^2})}{}
        <d
    \right\}.
\end{equation*}
Here and in what follows, the principal branches of the square root and the logarithm are used. The function
$\phi(z) := \operatorname{arsinh}(z)=\log(z+\sqrt{1+z^2})$ defines a conformal
map from $\mathcal{D}_d$ onto $\widehat{\mathcal{D}}_d$.
A key tool in the analysis and implementation of
the reduced-basis compression strategy using the Laplace transform
introduced in Section~\ref{sec:laplace_transform}
is provided by ``sinc" approximation methods on curves,
as described in \cite[Section 4]{stenger2012numerical}, which
rely on the use of the function
\begin{equation*}
    \text{Sinc}(x)
    \coloneqq
    \left\{
    \begin{array}{cl}
        \frac{\sin(\pi x)}{\pi x}, & x \neq 0,\\
        1, & x=0.
    \end{array}
    \right.
\end{equation*}

For $\alpha>0$ and $\vartheta>0$ we set
\begin{equation}\label{eq:sinc_points}
    z_k \coloneqq \sinh(k \vartheta ),\quad
    s_k = \alpha + \imath z_k
    \quad
    \text{and}
    \quad
    \omega_k = \vartheta \cosh(k\vartheta),
    \quad
    k \in \Z.
\end{equation}
Following \cite[Definitions~1.1.5 and~3.1.1]{stenger2012numerical},
for a Banach space $X$, $p\in[1,\infty)$, and $d\in(0,\pi/2)$,
we denote by $\mathcal N_p(\mathcal D_d;X)$ the space of $X$-valued
functions $F$ that are analytic in $\mathcal D_d$ and satisfy
\begin{equation*}
    \norm{F}{\mathcal{N}_p(\mathcal{D}_d;X)}
    \coloneqq
    \lim_{\delta\downarrow0}
    \left(
        \int_{\partial\mathcal{D}_{d,\delta}}
        \norm{F(z)}{X}^p
        \seminorm{\normalfont\text{d}z}{}
    \right)^{\frac{1}{p}}
    <
    \infty.
\end{equation*}
Here, $\mathcal D_{d,\delta}:=\phi^{-1}(\widehat{\mathcal D}_{d,\delta})$,
where
\begin{equation*}
    \widehat{\mathcal D}_{d,\delta}
    :=\bigl\{z\in\mathbb C:
        |\Re z|<\delta^{-1},\quad |\Im z|<d(1-\delta)\bigr\},
    \qquad 0<\delta<1.
\end{equation*}
The space $\mathcal N_p(\widehat{\mathcal D}_d;X)$ is defined analogously
using $\widehat{\mathcal D}_{d,\delta}$. Throughout, boundary integrals
are understood in this limiting sense.
In the following, we impose an additional regularity assumption on the
right-hand side.

\begin{assumption}\label{assump:regularity_f}
There exists $d\in(0,\pi/2)$ such that
$f,\partial_tf\in L^2_{\alpha}(\mathbb{R}_+;V_h^\star)$ and
\[
\widehat f(\alpha+\imath\,\cdot),
\widehat{\partial_t f}(\alpha+\imath\,\cdot)
\in\mathcal N_2(\mathcal D_d;V_h^\star).
\]
Moreover, there exist $C_f>0$ and $\mu>\frac12$ such that
\begin{align*}
    \norm{\widehat{ f}(\alpha+\imath \tau)}{V_h^\star}
    +
    \norm{\widehat{\partial_t f}(\alpha+\imath \tau)}{V_h^\star}
    \leq
    \frac{{C}_f}{(\alpha^2+\tau^2)^{\frac{\mu}{2}}},
    \quad
    \tau \in \mathbb{R}.
\end{align*}
\end{assumption}
In the following, we set
\begin{equation}\label{eq:def_gamma}
    \gamma\coloneqq\min\{\mu,1\}>\frac12.
\end{equation}
Since $f,\partial_tf\in L^2_\alpha(\mathbb R_+;V_h^\star)$, the value $f(0)$
is well defined. We define the map $\Pi_h:V_h^\star\to V_h$,
which assigns each functional its $H$-Riesz representative, by
\begin{equation*}
    (\Pi_h\ell_h,w_h)_H=\dual{\ell_h}{w_h}
    \qquad\text{for all }w_h\in V_h,\quad \ell_h\in V_h^\star.
\end{equation*}
We further set
\begin{equation}\label{eq:def_g0h}
    g_{0,h}\coloneqq\Pi_h\bigl(f(0)-Au_{0,h}\bigr)\in V_h,
\end{equation}
and
\begin{equation}\label{eq:def_C_RB}
\begin{aligned}
    \mathcal C_{\rm RB}
    \coloneqq
    &
    \kappa_{\rm RB}(d,\gamma)
    \left(
        C_f
        +
        \norm{\widehat f(\alpha+\imath\,\cdot)}
       {\mathcal N_2(\mathcal D_d;V_h^\star)}
        +
        \norm{\widehat{\partial_t f}(\alpha+\imath\,\cdot)}
       {\mathcal N_2(\mathcal D_d;V_h^\star)}
    \right.
    \\
    &
    \left.
        \qquad
        \qquad
        \qquad
        +
        \norm{u_{0,h}}{V_h}
        +
        \norm{g_{0,h}}{V_h}
    \right),
\end{aligned}
\end{equation}
where $\kappa_{\rm RB}(d,\gamma)>0$ is independent of $R$ and of the dimension
of $V_h$. The following corresponds to the main result of this section, which
asserts the reduced-basis compressibility of the parabolic solution manifold
up to the error introduced by the adaptive Radau IIA time-stepping scheme.

\begin{theorem}\label{thm:exp_conv}
Consider the setting of Theorem~\ref{thm:optimal_timestepping} and let
$V_R^{\normalfont\text{(rb)}}$ be as in \eqref{eq:min_time_domain_2}.
Furthermore, let Assumption~\ref{assump:regularity_f} be satisfied and assume
$\alpha\geq1$. Then, for each $R\in\N$, Algorithm~\ref{alg:timeadapt} applied to problem \eqref{eq:parabolic_problem_V_R}
produces a sequence of meshes $\mathcal T_\ell$ and corresponding solutions
$u^{\normalfont\text{(rb)}}_{R,\TT_\ell}\in\XX_{\TT_\ell}(V_R^{\rm (rb)})$ satisfying
\begin{equation*}
\begin{aligned}
    \norm{
        u_h-u^{\normalfont\text{(rb)}}_{R,\TT_\ell}
    }{\XX_R^{\rm (rb)}}
    \lesssim
    \min
    \left\{
        \eta_{\ell}^{\rm (rb)},
        C_{\rm approx}^{\rm (rb)}
        \#\TT_\ell^{-{s^{\rm (rb)}_R}}
    \right\}
    +
    e^{\alpha\tend}\mathcal C_{\rm RB}
    R^{1/4}
    e^{-\sqrt{\frac{\pi d(\gamma-\frac12)R}{2}}}
    \quad
    \text{for all $\ell\in\N$},
\end{aligned}
\end{equation*}
where ${s^{\rm (rb)}_R}>0$ is the optimal rate in the
sense of~\eqref{eq:approxclass}, $C_{\rm approx}^{\rm (rb)}$ is the
corresponding approximation-class constant, and $\eta_{\ell}^{\rm (rb)}$ is
the estimator in \eqref{eq:estimator} associated with $V_R^{\rm (rb)}$.
The constant $\kappa_{\rm RB}(d,\gamma)$ entering \eqref{eq:def_C_RB} diverges as
$d\to0$, $d\to\pi/2$, or $\gamma\to\frac12$.
\end{theorem}

Before proving Theorem~\ref{thm:exp_conv}, we introduce some auxiliary results
to handle the projection term in
Theorem~\ref{thm:convergence_time_approx_V_rb_R}.

\begin{lemma}\label{lmm:regularity_solution}
Let Assumption~\ref{assump:regularity_f} be satisfied and, furthermore, assume
$\alpha\geq1$. Then the solution $u_h\in\XX_h$ to
\eqref{eq:parabolic_problem_V_h} satisfies
\begin{equation*}
    \widehat{u}_h(\alpha +\imath \cdot)
    \in \mathcal{N}_2(\mathcal{D}_d;V_h)
    \quad
    \text{and}
    \quad
    \widehat{\partial_t u_h}(\alpha +\imath \cdot)
    \in \mathcal{N}_2(\mathcal{D}_d;V^\star_h)
\end{equation*}
as well as
\begin{equation}\label{eq:bound_norm_u_dt_u_N_2}
\begin{aligned}
    \norm{
        \widehat{u}_h(\alpha +\imath \cdot)
    }{\mathcal{N}_2(\mathcal{D}_d;V_h)}
    +
    \norm{
        \widehat{\partial_t u_h}(\alpha +\imath \cdot)
    }{\mathcal{N}_2(\mathcal{D}_d;V^\star_h)}
    \lesssim
    C(d)
    \left(
        \norm{
        		\widehat{f}(\alpha +\imath \cdot)
        }{\mathcal{N}_2(\mathcal{D}_d;V_h^\star)}
        +
        \norm{u_{0,h}}{H}
    \right),
\end{aligned}
\end{equation}
where $C(d)>0$ depends only on $d$
and $C(d)\rightarrow \infty$ as $d \to\pi/2$.
Furthermore, it holds that
\begin{align}\label{eq:u_decay}
    \norm{\widehat{u}_h(\alpha+\imath \tau)}{V_h}
    +
    \norm{\widehat{\partial_t u_h}(\alpha+\imath \tau)}{V_h^\star }
    \lesssim
    \frac{
        C_f + \norm{u_{0,h}}{V_h}
    }{(\alpha^2+\tau^2)^{\frac{\gamma}{2}}},
    \quad
    \tau \in \mathbb{R},
\end{align}
where the hidden constant is independent of $\alpha$
and of $V_h$.
\end{lemma}

\begin{proof}
Let ${e}_{1,h},{e}_{2,h},\ldots,{e}_{N_h,h}$ denote the $H$-normalized
eigenfunctions of $A|_{V_h}\colon V_h\to V_h^\star$, with corresponding
eigenvalues $\lambda_{1,h}\leq\lambda_{2,h}\leq\cdots\leq\lambda_{N_h,h}$.
We choose equivalent norms on $V_h$ and $V_h^\star$ such that
$\norm{{e}_{i,h}}{V_h}=\lambda_{i,h}^{1/2}
=\norm{{e}_{i,h}}{V_h^\star}^{-1}$ for all
$i\in\{1,\ldots,N_h\}$, and such that
$\{{e}_{i,h}\}_{i=1}^{N_h}$ is an orthogonal basis of both spaces under the
$H$-pivot identification.
The solution to \eqref{eq:laplace_domain_heat} reads as follows:
\begin{equation}\label{eq:sol_u_h_Laplace}
    \widehat{u}_h(s)
    =
    \sum_{i=1}^{N_h}
    \frac{
        {\dual{\widehat{f}(s)}{{e}_{i,h}}}
        +
        {\dual{u_{0,h}}{{e}_{i,h}}}
    }{
        s+\lambda_{i,h}
    }
    {e}_{i,h},
    \quad
    s \in \Pi_\alpha.
\end{equation}
The only possible poles in the $z$-plane are
$z=\imath(\alpha+\lambda_{i,h})$. Since
$\alpha+\lambda_{i,h}>1$ and $\mathcal D_d$ intersects the imaginary axis
only where $|\Im z|<\sin(d)<1$, these poles lie outside $\mathcal D_d$.
It follows from Assumption~\ref{assump:regularity_f} and
\eqref{eq:sol_u_h_Laplace} that the map
$z\mapsto\widehat u_h(\alpha+\imath z)$ admits a unique analytic extension to
$\mathcal D_d$.

Furthermore, one has
\begin{equation}\label{eq:norm_u_h}
    \norm{\widehat{u}_h(s)}{V_h}^2
    \lesssim
    \sum_{i=1}^{N_h}
    \frac{
        \seminorm{{\dual{\widehat{f}(s)}{{e}_{i,h}}}}{}^2
        +
        \seminorm{{\dual{u_{0,h}}{{e}_{i,h}}}}{}^2
    }{
        \seminorm{s+\lambda_{i,h}}{}^2
    }
    \lambda_{i,h},
    \quad
    s=\alpha+\imath z,
    z \in \mathcal{D}_d.
\end{equation}
In particular, for $s=\alpha+\imath \tau$, $\tau \in \mathbb{R}$, one has
\begin{align*}
    \norm{\widehat{u}_h(\alpha+\imath \tau)}{V_h}^2
    \lesssim
    \sum_{i=1}^{N_h}
    \frac{
        {\seminorm{\dual{\widehat{f}(\alpha+\imath \tau)}{{e}_{i,h}}}{}^2}
        +
        \seminorm{{\dual{u_{0,h}}{{e}_{i,h}}}}{}^2
    }{
        \tau^2+(\alpha+\lambda_{i,h})^2
    }
    \lambda_{i,h},
\end{align*}
which yields, for $\tau\in\mathbb R$, the following bound:
\begin{equation}\label{eq:estimate_u_h_Laplace}
\begin{aligned}
    \norm{\widehat{u}_h(\alpha+\imath \tau)}{V_h}^2
    &
    \lesssim
    \sum_{i=1}^{N_h}
    \frac{{\seminorm{\dual{\widehat{f}(\alpha+\imath \tau)}{{e}_{i,h}}}{}^2}}{\lambda_{i,h}}
    +
    \frac{1}{\tau^2+\alpha^2}
    \sum_{i=1}^{N_h}
    \seminorm{{\dual{u_{0,h}}{{e}_{i,h}}}}{}^2 \lambda_{i,h}
    \\
    &
    \lesssim
    \norm{\widehat{f}(\alpha+\imath \tau)}{V_h^\star}^2
    +
    \frac{\norm{u_{0,h}}{V_h}^2}{\tau^2+\alpha^2}.
\end{aligned}
\end{equation}
Using again Assumption~\ref{assump:regularity_f}, we obtain
\begin{align}\label{eq:u_decay_1}
    \norm{\widehat{u}_h(\alpha+\imath \tau)}{V_h}^2
    \lesssim
    \frac{C_f^2}{(\alpha^2+\tau^2)^{\mu}}
    +
    \frac{\norm{u_{0,h}}{{V}_h}^2}{\alpha^2+\tau^2},
    \quad
    \tau \in \mathbb{R},
\end{align}
where the hidden constant is independent of {$\alpha\geq1$} and of $V_h$.
{Since $\alpha^2+\tau^2\geq1$, both terms on the right-hand side
are bounded by the corresponding numerators divided by
$(\alpha^2+\tau^2)^\gamma$, also when $\alpha=1$.}

Recalling \eqref{eq:norm_u_h}, we may further estimate
\begin{equation}\label{eq:compute_N_d_u_h}
\begin{aligned}
	\norm{
		\widehat{u}_h(\alpha+\imath \cdot)
    }{
        \mathcal{N}_2(\mathcal{D}_d;V_h)
    }^2
    \vspace{-2cm}
    &=
    \int_{\partial\mathcal{D}_d}
    \norm{ \widehat{u}_h(\alpha+\imath z)}{V_h}^2
    \seminorm{\normalfont\text{d}z}{}
    \\
    \lesssim
    &
    \sum_{i=1}^{N_h}
    \sup_{z \in \partial \mathcal{D}_d}
    \frac{\lambda_{i,h}}{\seminorm{\alpha+\imath z+\lambda_{i,h}}{}^2}
    \int_{\partial\mathcal{D}_d}
    \left\lvert{\dual{\widehat{f}(\alpha+\imath z)}{{e}_{i,h}}}\right\rvert^2
    \seminorm{\normalfont\text{d}z}{}\\
    &
    +
    \sum_{i=1}^{N_h}
    \lambda_{i,h}
    \left\lvert {\dual{u_{0,h}}{{e}_{i,h}}}\right\rvert^2\underbrace{\int_{\partial\mathcal{D}_d}\frac{\seminorm{\normalfont\text{d}z}{}}{|\alpha +\imath z + \lambda_{i,h}|^2}}_{
     \Theta_{\alpha,\lambda_{i,h}}\coloneqq\Theta_{i,h}}.
\end{aligned}
\end{equation}
Using item (ii) from Lemma~\ref{lem:contour_integrals}, we get
\begin{align}\label{eq:estimate_N_2}
\begin{split}
   \norm{
		\widehat{u}_h(\alpha+\imath \cdot)
    }{
        \mathcal{N}_2(\mathcal{D}_d;V_h)
    }^2
    \lesssim
    &
    \sum_{i=1}^{N_h}
    \frac{\lambda^{-1}_{i,h}}{\cos(d)^2}
    \int_{\partial\mathcal{D}_d}
    \seminorm{{\dual{{\widehat{f}}(\alpha+\imath z)}{{e}_{i,h}}}}{}^2
    \seminorm{\normalfont\text{d}z}{}
    \\
    &
    +
    \sum_{i=1}^{N_h}
    \lambda_{i,h}
    \left\lvert{\dual{u_{0,h}}{{e}_{i,h}}}\right\rvert^2
    \Theta_{i,h}
    \\
    \lesssim
    &
    \norm{
        {\widehat{f}}(\alpha +\imath \cdot)
    }{\mathcal{N}_2(\mathcal{D}_d;V^\star_h)}^2
    +
    \sum_{i=1}^{N_h}
    \lambda_{i,h}
    \left\lvert{\dual{u_{0,h}}{{e}_{i,h}}}\right\rvert^2
    \Theta_{i,h}.
\end{split}
\end{align}
Item (i) in Lemma~\ref{lem:contour_integrals} yields
$\Theta_{i,h}\lesssim\lambda_{i,h}^{-1}/\cos(d)^2$, hence
\begin{equation}\label{eq:bound_N_d_u_h}
	\norm{
     	\widehat{u}_h(\alpha+\imath \cdot)
     }{
        \mathcal{N}_2(\mathcal{D}_d;V_h)
    }^2
    \leq
    C(d)
    \left(
        \norm{
        		\widehat{f}(\alpha +\imath \cdot)
        }{\mathcal{N}_2(\mathcal{D}_d;V_h^\star)}^2
        +
        \norm{u_{0,h}}{H}^2
    \right),
\end{equation}
where $C(d)\to \infty$ as $d\to \pi/2$.
Next, recalling that ${\widehat{\partial_t u_h}(s)}
    =
    s  \widehat{u}_h(s) - u_{0,h}$,
we obtain
\begin{equation}\label{eq:partial_u_Laplace}
\begin{aligned}
   {\widehat{\partial_t u_h}}(s)
    =
    \sum_{i=1}^{N_h}
        \Bigg({\dual{\widehat{f}(s)}{{e}_{i,h}}}
        -
        \lambda_{i,h}
       { \dual{\widehat{u}_h(s)}{{e}_{i,h}}}\Bigg)
    {e}_{i,h},
    \quad
    s \in \Pi_\alpha.
\end{aligned}
\end{equation}
Again, as a consequence of Assumption~\ref{assump:regularity_f},
the map $z\mapsto \widehat{\partial_t u_h}(\alpha+\imath z)$ defined by \eqref{eq:partial_u_Laplace} admits a unique analytic extension
to $\mathcal{D}_d$, and we obtain
\begin{equation}\label{eq:bound_laplace_d_u_Laplace}
\begin{aligned}
    \norm{{\widehat{\partial_t {u}_h}}(s)}{V^\star_h}^2
    &
    \lesssim
    \sum_{i=1}^{N_h}
    \Big(\big|{\dual{\widehat{f}(s)}{{e}_{i,h}}}\big|^2+ \lambda_{i,h}^2
        |{ \dual{\widehat{u}_h(s)}{{e}_{i,h}}}|^2\Big)\lambda^{-1}_{i,h}
        \\
        &\lesssim\norm{\widehat{f}(s)}{V_h^\star}^2
        +\norm{\widehat{u}_h(s)}{V_h}^2.
\end{aligned}
\end{equation}
The application of \eqref{eq:u_decay_1}, Assumption~\ref{assump:regularity_f},
and \eqref{eq:bound_laplace_d_u_Laplace} yields \eqref{eq:u_decay}.
Finally, using \eqref{eq:bound_laplace_d_u_Laplace}
and proceeding as in \eqref{eq:compute_N_d_u_h}--\eqref{eq:estimate_N_2}, we obtain
\begin{equation*}
\begin{aligned}
	\norm{
        \widehat{\partial_t u_h}(\alpha+\imath \cdot)
    }{
        \mathcal{N}_2(\mathcal{D}_d;V_h^\star)
    }^2
    \lesssim
    &
    C(d)
    \left(
        \norm{
        		\widehat{f}(\alpha +\imath \cdot)
        }{\mathcal{N}_2(\mathcal{D}_d;V_h^\star)}^2
        +
        \norm{u_{0,h}}{H}^2
    \right),
\end{aligned}
\end{equation*}
Here $C(d)\to\infty$ as $d\to\pi/2$. Combining the preceding
estimate with \eqref{eq:bound_N_d_u_h} yields \eqref{eq:bound_norm_u_dt_u_N_2}.
\end{proof}

\begin{lemma}\label{lem:add_reg_derivative}
Let Assumption~\ref{assump:regularity_f} be satisfied, assume $\alpha\geq1$, and
let $u_h\in\XX_h$ be the solution to \eqref{eq:parabolic_problem_V_h}. Then
$\widehat{\partial_tu_h}(\alpha+\imath\,\cdot)
\in\mathcal N_2(\mathcal D_d;V_h)$ and
\begin{equation}\label{eq:bound_u_h_der_Laplace_V_h}
\begin{aligned}
	\norm{
        \widehat{\partial_t u_h}(\alpha +\imath \cdot)
    }{\mathcal{N}_2(\mathcal{D}_d;V_h)}
    \lesssim
    &
    C(d)
    \Big(
    \norm{
        \widehat{\partial_t f}(\alpha +\imath \cdot)
    }{\mathcal{N}_2(\mathcal{D}_d;V_h^\star)}
    \\
    &
    +
    \norm{g_{0,h}}{H}
    \Big),
\end{aligned}
\end{equation}
where $C(d)>0$ depends only on $d$
and $C(d)\rightarrow \infty$ as $d \to\pi/2$.
Furthermore, we have that
\begin{equation}\label{eq:dtu_decay2}
\begin{aligned}
    \norm{\widehat{\partial_t u_h}(\alpha+\imath \tau)}{V_h }
    \lesssim
    \frac{
        {C}_f
        +
         \norm{g_{0,h}}{V_h}
    }{
        \left(\alpha^2+\tau^2\right)^{\frac{\gamma}{2}}
    },
    \quad
    \tau \in \mathbb{R}.
\end{aligned}
\end{equation}
\end{lemma}

\begin{proof}
Observe that $\varphi_h(s)\coloneqq\widehat{\partial_tu_h}(s)
=s\widehat u_h(s)-u_{0,h}$ solves
\begin{equation*}
	s \varphi_h(s) + A \varphi_h(s)
	=
	s
	\widehat{f}(s)
	-
	A  u_{0,h}.
\end{equation*}
Thus, one has
\begin{align*}
    \varphi_h(s)
    &=
    \sum_{i=1}^{N_h}
    \frac{
	{\dual{\widehat{\partial_t f}(s)}{{e}_{i,h}}}
	+
	{\dual{f(0)}{{e}_{i,h}}}
	-\dual{Au_{0,h}}{{e}_{i,h}}
    }{
        s+\lambda_{i,h}
    }
    {e}_{i,h},
\end{align*}
where we have used $\widehat{\partial_t f}(s) = s \widehat{f}(s) - f(0)$.
Furthermore, one has
\begin{align}\label{eq:norm_dt_u_h}
\begin{split}
    \norm{\varphi_h(s)}{V_h}^2
    \lesssim
    \sum_{i=1}^{N_h}
    \frac{
        \seminorm{{\dual{ {\widehat{\partial_t f}}(s)}{{e}_{i,h}}}
        }{}^2
        +
        \seminorm{
            {\dual{f(0) - A u_{0,h}
            }{{e}_{i,h}}}
        }{}^2
    }{
        \seminorm{s+\lambda_{i,h}}{}^2
    }
    \lambda_{i,h}.
\end{split}
\end{align}
As in the proof of Lemma~\ref{lmm:regularity_solution}, by recalling
Assumption~\ref{assump:regularity_f}, we obtain
\begin{align*}
    \norm{\varphi_h(\alpha+\imath \tau)}{V_h}^2
    \lesssim
    \frac{
        {C}^2_f
    }{
        (\alpha^2+\tau^2)^\mu
    }
    +
    \frac{
        \norm{g_{0,h}}{V_h}^2
    }{
        \alpha^2+\tau^2
    },
    \quad
    \tau \in \mathbb{R},
\end{align*}
which yields \eqref{eq:dtu_decay2}. Moreover, Assumption~\ref{assump:regularity_f}
and the preceding representation imply that the map
$z\mapsto\varphi_h(\alpha+\imath z)$ admits an analytic extension to
$\mathcal D_d$. Also, as in the proof of
Lemma~\ref{lmm:regularity_solution}, integration of
\eqref{eq:norm_dt_u_h} along $\partial\mathcal D_d$ yields
\begin{equation*}
\begin{aligned}
	\norm{
        {\widehat{\partial_t {u}_h}}(\alpha+\imath \cdot)
    }{
        \mathcal{N}_2(\mathcal{D}_d;V_h)
    }^2
    \leq
    &
    C(d)
    \left(
    \norm{
        {\widehat{\partial_t f}}(\alpha +\imath \cdot)
    }{\mathcal{N}_2(\mathcal{D}_d;V_h^\star)}^2
    +
    \norm{g_{0,h}}{H}^2
    \right),
\end{aligned}
\end{equation*}
where $C(d)\to\infty$ as $d\to\pi/2$, which proves the bound stated in
\eqref{eq:bound_u_h_der_Laplace_V_h}.
\end{proof}

\begin{lemma}\label{lem:exponential_convergence_RB}
Let Assumption~\ref{assump:regularity_f} be satisfied, assume {$\alpha\geq1$}, and
let $u_h\in\XX_h$ be the solution to \eqref{eq:parabolic_problem_V_h}. Then,
for all $R\in\mathbb N$, it holds that
\begin{align*}
    \inf_{
    \substack{
        V_R \subset V_h
        \\
        \normalfont\text{dim}(V_R)\leq R
    }}
    \varepsilon(V_R)
    \leq
    \mathcal C_{\rm RB}^2
    R^{\frac{1}{2}}
    e^{-\sqrt{2\pi d(\gamma-\frac12)R}},
\end{align*}
where $\gamma$ and $\mathcal C_{\rm RB}$ are defined in
\eqref{eq:def_gamma} and \eqref{eq:def_C_RB}, respectively.
\end{lemma}

\begin{proof}
For a given $\vartheta>0$, consider
\begin{equation*}
    \normalfont\text{Sinc}(k,\vartheta)(x)
    \coloneqq
    \normalfont\text{Sinc}
    \left(
        \frac{x-k\vartheta}{\vartheta}
    \right)
    =
    \frac{\sin(\pi(x-k\vartheta)/\vartheta)}{\pi(x-k\vartheta)/\vartheta},
    \quad
    k\in\mathbb Z,
    \quad
    x\in\mathbb R.
\end{equation*}
In the following, for each $K\in\mathbb N$, we set
$\vartheta=\left(\frac{\pi d}{(\gamma-\frac12)K}\right)^{1/2}$ and define
\begin{equation*}
    g_K(\tau)
    \coloneqq
    \phi'(\tau)^{1/2}
    \sum_{k=-K}^K
    \frac{\widehat u_h(\alpha+\imath z_k)}{\phi'(z_k)^{1/2}}
    \normalfont\text{Sinc}(k,\vartheta)\circ\phi(\tau),
    \quad
    \tau\in\mathbb R.
\end{equation*}
{For $\alpha\geq1$, the factor $\min\{\alpha^\gamma,1\}$ in
Theorem~\ref{thm:error_L2_sinc} equals one.}
According to Lemma~\ref{lmm:regularity_solution} and
Theorem~\ref{thm:error_L2_sinc}, applied with decay exponent $\gamma$, it holds
that
\begin{equation}\label{eq:error_bound_1}
\begin{aligned}
    \norm{
        \widehat u_h(\alpha+\imath\cdot)-g_K
    }{L^2(\mathbb R;V_h)}
    \lesssim
    C(d,\gamma)
    &
    \Big(
    C_f
    +
    \norm{
        \widehat f(\alpha+\imath\cdot)
    }{\mathcal N_2(\mathcal D_d;V_h^\star)}
    \\
    &+
    \norm{u_{0,h}}{V_h}
    \Big)
    K^{1/4}
    e^{-\sqrt{\pi d(\gamma-\frac12)K}},
\end{aligned}
\end{equation}
where $C(d,\gamma)\to\infty$ as $d\to0$, $d\to\pi/2$, or
$\gamma\to1/2$.
Similarly, we define
\begin{equation*}
\begin{aligned}
    \widetilde g_K(\tau)
    &\coloneqq
    \phi'(\tau)^{1/2}
    \sum_{k=-K}^K
    \frac{\widehat{\partial_tu_h}(\alpha+\imath z_k)}{\phi'(z_k)^{1/2}}
    \normalfont\text{Sinc}(k,\vartheta)\circ\phi(\tau)
    \\
    &=
    \phi'(\tau)^{1/2}
    \sum_{k=-K}^K
    \frac{(\alpha+\imath z_k)\widehat u_h(\alpha+\imath z_k)-u_{0,h}}
    {\phi'(z_k)^{1/2}}
    \normalfont\text{Sinc}(k,\vartheta)\circ\phi(\tau),
    \quad
    \tau\in\mathbb R,
\end{aligned}
\end{equation*}
where we have used that
$\widehat{\partial_tu_h}(s)=s\widehat u_h(s)-u_{0,h}$ at the sample points
$s_k=\alpha+\imath z_k$. Again, according to
Lemma~\ref{lem:add_reg_derivative} and Theorem~\ref{thm:error_L2_sinc}, it
holds that
\begin{equation}\label{eq:error_bound_2}
\begin{aligned}
    \norm{
        \widehat{\partial_tu_h}(\alpha+\imath\cdot)-\widetilde g_K
    }{L^2(\mathbb R;V_h)}
    \leq
    C(d,\gamma)
    &
    \Big(
    C_f
    +
    \norm{
        \widehat{\partial_t f}(\alpha+\imath\cdot)
    }{\mathcal N_2(\mathcal D_d;V_h^\star)}
    \\
    &+
    \norm{g_{0,h}}{V_h}
    \Big)
    K^{1/4}
    e^{-\sqrt{\pi d(\gamma-\frac12)K}},
\end{aligned}
\end{equation}
where $C(d,\gamma)$ has the same dependence as in \eqref{eq:error_bound_1}.
For real-valued data, define the real space
\begin{equation*}
\begin{aligned}
    \widetilde V_K
    \coloneqq
    \operatorname{span}_{\mathbb R}\bigl\{
        u_{0,h},
        \widehat u_h(s_0),
        \Re\widehat u_h(s_k),
        \Im\widehat u_h(s_k)\;:\;1\leq k\leq K
    \bigr\}
    \subset V_h.
\end{aligned}
\end{equation*}
Its complexification contains all snapshots at $s_{-K},\ldots,s_K$, and its
dimension is at most $2K+2$. Finally, for every $R$ for which
$K=\left\lfloor R/2-1\right\rfloor\geq1$, we obtain
\begin{align*}
    \inf_{\substack{V_R\subset V_h\\ \normalfont\text{dim}(V_R)\leq R}}
    \varepsilon(V_R)
    &=
    \inf_{\substack{V_R\subset V_h\\ \normalfont\text{dim}(V_R)\leq R}}
    \left(
        \norm{\widehat u_h-P_{V_R}\widehat u_h}{\mathscr H^2_\alpha(V_h)}^2
        +
        \norm{\widehat{\partial_tu_h}-P_{V_R}\widehat{\partial_tu_h}}{\mathscr H^2_\alpha(V_h)}^2
    \right)
    \\
    &\leq
    \left(
        \norm{\widehat u_h-P_{\widetilde V_K}\widehat u_h}{\mathscr H^2_\alpha(V_h)}^2
        +
        \norm{\widehat{\partial_tu_h}-P_{\widetilde V_K}\widehat{\partial_tu_h}}{\mathscr H^2_\alpha(V_h)}^2
    \right)
    \\
    &\leq
    \left(
        \norm{\widehat u_h(\alpha+\imath\cdot)-g_K}{L^2(\mathbb R;V_h)}^2
        +
        \norm{\widehat{\partial_tu_h}(\alpha+\imath\cdot)-\widetilde g_K}{L^2(\mathbb R;V_h)}^2
    \right),
\end{align*}
where, in the last estimate, we have used the best-approximation property of
the $V_h$-orthogonal projection and the boundary-trace representation of the
Hardy norm. The final result follows from \eqref{eq:error_bound_1} and
\eqref{eq:error_bound_2}, after squaring both estimates and using the choice of
$K$. The remaining finitely many values of $R$ are covered by enlarging the
constant.
\end{proof}

\begin{proof}[Proof of Theorem \ref{thm:exp_conv}]
Combining Theorem~\ref{thm:convergence_time_approx_V_rb_R} with
\eqref{eq:mixed_ambient_control}, \eqref{eq:eps_V_R_Laplace}, and
Lemma~\ref{lem:exponential_convergence_RB}, we obtain the result stated in
Theorem~\ref{thm:exp_conv}.
\end{proof}

\begin{remark}
Assumption~\ref{assump:regularity_f} leaves out of the analysis many
time-dependent functions of common use, in particular, shifted-in-time
functions.\label{rem:shifted_sources} As an example, let us consider
\begin{equation}
    q(t)=\max\{t-t_0,0\}^{\beta},
    \qquad
    \beta>\frac12,
    \qquad
    t_0>0.
\end{equation}
Observe that $q,\partial_tq\in L^2_\alpha(\mathbb R_+;\mathbb R)$ for every
$\alpha>0$. Moreover, since $q(0)=0$, one has
\begin{equation}\label{eq:laplace_transform_shift}
\begin{aligned}
    \widehat q(s)
    =e^{-st_0}\frac{\Gamma(\beta+1)}{s^{\beta+1}},
    \quad
    \text{and}
    \quad
    \widehat{\partial_tq}(s)
    =e^{-st_0}\frac{\Gamma(\beta+1)}{s^{\beta}},
    \qquad s\in\Pi_\alpha.
\end{aligned}
\end{equation}
The factor $e^{-st_0}$ is due to the shift in time and implies that the two
functions in \eqref{eq:laplace_transform_shift} do not belong to the required
$\mathcal N_2$ classes. However, after excluding this exponential factor, the
remaining functions $s\mapsto\Gamma(\beta+1)s^{-\beta-1}$ and
$s\mapsto\Gamma(\beta+1)s^{-\beta}$ satisfy the analyticity and decay
requirements in Assumption~\ref{assump:regularity_f}
{for $\alpha\geq1$}.
We can therefore apply the sinc approximation to the transforms
of the unshifted functions and then multiply the resulting approximations
by $e^{-st_0}$. Along the line $\Re s=\alpha$, this factor has constant
modulus $e^{-\alpha t_0}$, so it changes only the error constant and preserves
the root-exponential convergence rate of Theorem~\ref{thm:error_L2_sinc}.
For zero initial data, the transformed solution contains the same
exponential factor and can be approximated in the same way. For nonzero
initial data, we first separate the solution into the response to the
initial condition and the response to the shifted load, and approximate
each contribution separately.
\end{remark}

\section{Fully Discrete Error Estimate}
\label{sec:fully_discrete}
The goal functional~\eqref{eq:min_epsilon_time}, which is used in the
definition of $V_R^{\text{(rb)}}$ in~\eqref{eq:min_time_domain_2}, is not
computable in general. In this section, we propose a fully discrete and
computable approximation accounting for the reduced-basis approximation, the
sampling in the Laplace domain, and the error introduced by the adaptive
time-stepping algorithm. To that end, we set
\begin{equation*}
    \Gamma_\alpha\coloneqq\{s\in\mathbb C:\Re s=\alpha\}
    =\partial\Pi_\alpha,
\end{equation*}
and consider points and positive weights
$\{(s_j,\omega_j)\}_{j=-M}^{M}\subset\Gamma_\alpha\times\R_+$. We define
\begin{equation}\label{eq:fPOD}
    {V}^{\text{(rb)}}_{R,M}
    \in
    \operatorname*{argmin}_{
    \substack{
        V_R\subset {V}_h
        \\
        \normalfont\text{dim}(V_R)\leq R
    }}
    \varepsilon^{(M)}(V_R),
\end{equation}
where
\begin{equation*}
\begin{aligned}
    \varepsilon^{(M)}(V_R)
    \coloneqq
    \frac{1}{2\pi}\sum_{j=-M}^{M}\omega_j
    \Bigg(
    \norm{
        \widehat{u}_h(s_j)-P_{V_R}\widehat{u}_h(s_j)
    }{{V}_h}^2
    +
    \norm{
        \widehat{\partial_tu_h}(s_j)
        -P_{V_R}\widehat{\partial_tu_h}(s_j)
    }{{V}_h}^2
    \Bigg).
\end{aligned}
\end{equation*}
This is an approximation of \eqref{eq:min_epsilon_time} that only uses samples
in the Laplace domain. Due to the identity
$\widehat{\partial_tu_h}(s)=s\widehat{u_h}(s)-u_{0,h}$, the derivative
snapshots are obtained from $u_{0,h}$ and
$\{\widehat{u}_{h}(s_{-M}),\dots,\widehat{u}_h(s_M)\}\subset V_h^{\mathbb C}$.
Since the operator, the right-hand side, and the initial datum are real, it holds that
\[
    \widehat u_h(s_{-j})=\overline{\widehat u_h(s_j)},\qquad
    \widehat{\partial_tu_h}(s_{-j})
    =\overline{\widehat{\partial_tu_h}(s_j)},\qquad
    \omega_{-j}=\omega_j.
\]
Consequently, only the snapshots associated with $j=0,\ldots,M$ need to be
computed explicitly.
The space
$\XX_{R,M}^{\rm (rb)}:=\XX_{V_{R,M}^{\rm (rb)}}$ and the projection
$P_{R,M}^{\rm (rb)}:=P_{V_{R,M}^{\rm (rb)}}$ are defined as above for the
continuous counterpart. We further set
\begin{equation}\label{eq:def_C_quad}
\begin{aligned}
    \mathcal C_{\rm quad}
    \coloneqq \kappa_{\rm quad}(d,\gamma)\Big(&
       C_f^2
       +\norm{\widehat f(\alpha+\imath\,\cdot)}
          {\mathcal N_2(\mathcal D_d;V_h^\star)}^2
       +\norm{\widehat{\partial_t f}(\alpha+\imath\,\cdot)}
          {\mathcal N_2(\mathcal D_d;V_h^\star)}^2
       \\
       &+\norm{u_{0,h}}{V_h}^2+\norm{g_{0,h}}{V_h}^2\Big),
\end{aligned}
\end{equation}
where $\kappa_{\rm quad}(d,\gamma)>0$ is independent of $R$ and $M$, and tends
to infinity as $d\to0$, $d\to\pi/2$, or $\gamma\to1/2$. The following result
establishes that $\varepsilon^{(M)}(V_R)$ is an exponentially accurate
approximation of $\varepsilon(V_R)$.

\begin{lemma}\label{lmm:quadrature_error}
Let Assumption~\ref{assump:regularity_f} be satisfied and assume $\alpha\geq1$.
Consider the points and weights introduced in \eqref{eq:sinc_points}, with
\begin{equation}\label{eq:quadrature_step}
    \vartheta
    =\left(\frac{2\pi d}{(2\gamma-1)M}\right)^{1/2}.
\end{equation}
Then, for any real subspace $V_R\subset V_h$ of dimension at most $R$, it holds
that
\begin{equation}\label{eq:quadrature_error}
    \left|\varepsilon(V_R)-\varepsilon^{(M)}(V_R)\right|
    \leq
    \mathcal C_{\rm quad}
    e^{-\sqrt{2\pi d(2\gamma-1)M}}.
\end{equation}
\end{lemma}

\begin{proof}
Let $b_h:V_h^{\mathbb C}\times V_h^{\mathbb C}\to\mathbb C$ denote
the complex-bilinear extension of the real $V_h$ inner product, and set
\begin{equation*}
\begin{aligned}
    g_{\pm,1}(z)
    &\coloneqq(I-P_{V_R})\widehat u_h(\alpha\pm\imath z),
    \\
    g_{\pm,2}(z)
    &\coloneqq(I-P_{V_R})\widehat{\partial_tu_h}(\alpha\pm\imath z),
    \qquad z\in\mathcal D_d.
\end{aligned}
\end{equation*}
Lemmas~\ref{lmm:regularity_solution} and
\ref{lem:add_reg_derivative} show that these maps are holomorphic and
$V_h^{\mathbb C}$-valued.  Define
\begin{equation*}
    F(z)\coloneqq
    b_h(g_{+,1}(z),g_{-,1}(z))
    +b_h(g_{+,2}(z),g_{-,2}(z)).
\end{equation*}
Because the data and $P_{V_R}$ are real,
$g_{-,j}(\tau)=\overline{g_{+,j}(\tau)}$ for $\tau\in\mathbb R$.
Consequently,
\begin{equation}\label{eq:F_real_axis}
\begin{aligned}
    F(\tau)
    ={}&\norm{(I-P_{V_R})\widehat u_h(\alpha+\imath\tau)}{V_h}^2
    \\
       &+\norm{(I-P_{V_R})
          \widehat{\partial_tu_h}(\alpha+\imath\tau)}{V_h}^2,
    \qquad \tau\in\mathbb R.
\end{aligned}
\end{equation}
Therefore, $F$ is holomorphic in $\mathcal D_d$ and coincides with the
quadrature integrand on $\mathbb R$.
The contractivity of $P_{V_R}$ in $V_h$ gives, for $z\in\mathcal D_d$,
\begin{equation}\label{eq:Fbound}
\begin{aligned}
    |F(z)|\leq{}&
    \norm{\widehat u_h(\alpha+\imath z)}{V_h}
    \norm{\widehat u_h(\alpha-\imath z)}{V_h}
    \\
    &+\norm{\widehat{\partial_tu_h}(\alpha+\imath z)}{V_h}
    \norm{\widehat{\partial_tu_h}(\alpha-\imath z)}{V_h}.
\end{aligned}
\end{equation}
Equations~\eqref{eq:u_decay} and \eqref{eq:dtu_decay2} imply
\begin{equation}\label{eq:F_decay}
    |F(\tau)|
    \lesssim
    \frac{C_f^2+\norm{u_{0,h}}{V_h}^2+\norm{g_{0,h}}{V_h}^2}
         {(\alpha^2+\tau^2)^\gamma},
    \qquad \tau\in\mathbb R.
\end{equation}
Moreover, $z\in\mathcal D_d$ if and only if $-z\in\mathcal D_d$.
Using \eqref{eq:Fbound}, symmetry, and Cauchy--Schwarz on
$\partial\mathcal D_d$, we obtain
\begin{equation*}
\begin{aligned}
    \norm{F}{\mathcal N_1(\mathcal D_d;\mathbb C)}
    \lesssim
    \norm{\widehat u_h(\alpha+\imath\,\cdot)}
    {\mathcal N_2(\mathcal D_d;V_h)}^2
    +\norm{\widehat{\partial_tu_h}(\alpha+\imath\,\cdot)}
    {\mathcal N_2(\mathcal D_d;V_h)}^2.
\end{aligned}
\end{equation*}
Lemmas~\ref{lmm:regularity_solution} and
\ref{lem:add_reg_derivative} bound the right-hand side by the data entering
$\mathcal C_{\rm quad}$. Since $P_{V_R}$ is time independent, it commutes with
the Laplace transform. Thus, for $v=u_h$ and $v=\partial_tu_h$,
$\widehat{(I-P_{V_R})v}(s) =(I-P_{V_R})\widehat v(s).$
The $L^2$ boundary-trace form of the Paley--Wiener theorem identifies the
weighted $L^2$ norm of each projected time signal with the $L^2$ norm of its
boundary trace on $\Gamma_\alpha$, i.e.,
\begin{equation*}
    \norm{(I-P_{V_R})\widehat v}{\mathscr H^2_\alpha(V_h)}^2
    =\frac1{2\pi}\int_{\mathbb R}
      \norm{(I-P_{V_R})\widehat v(\alpha+\imath\tau)}{V_h}^2
      \,\normalfont\text{d}\tau.
\end{equation*}
This is the same argument used in
\cite[Section~4.1]{henriquez2026fast}. Applying this identity to both terms in
\eqref{eq:min_epsilon_time} and using \eqref{eq:F_real_axis} yields
\begin{equation*}
    \varepsilon(V_R)
    =\frac1{2\pi}\int_{\mathbb R}F(\tau)\,\normalfont\text{d}\tau.
\end{equation*}
Furthermore, since $s_j=\alpha+\imath z_j$, the definition of
$\varepsilon^{(M)}(V_R)$ and \eqref{eq:F_real_axis} give
\begin{equation*}
    \varepsilon^{(M)}(V_R)
    =\frac1{2\pi}\sum_{j=-M}^{M}\omega_jF(z_j).
\end{equation*}
The result follows by applying Theorem~\ref{thm:exponential_convergence_sinc}
in Appendix~\ref{appendix:sinc_methods} to \eqref{eq:F_decay}, with exponent
$\gamma$ and the step size \eqref{eq:quadrature_step}.
{Here $\min\{\alpha^{2\gamma},1\}=1$ for all $\alpha\geq1$.}
\end{proof}

Finally, we state the corresponding extension of Theorem~\ref{thm:exp_conv} to
the case where the reduced space is constructed according to \eqref{eq:fPOD}
instead of \eqref{eq:min_time_domain_2}.

\begin{theorem}\label{thm:fully_discrete_error}
Consider the setting of Theorem~\ref{thm:optimal_timestepping} and let
$V_{R,M}^{\rm (rb)}\subset V_h$ be as in \eqref{eq:fPOD}, with the points and
weights in \eqref{eq:sinc_points} and $\vartheta$ as in
\eqref{eq:quadrature_step}. Furthermore, let
Assumption~\ref{assump:regularity_f} be satisfied and assume $\alpha\geq1$. Then,
for each $R,M\in\mathbb N$, the adaptive algorithm produces a sequence of
meshes $\TT_\ell$ and solutions
$u_{R,M,\TT_\ell}^{\rm (rb)}\in\XX_{\TT_\ell}(V_{R,M}^{\rm (rb)})$ satisfying
\begin{equation}\label{eq:fully_discrete_error}
\begin{aligned}
    \norm{u_h-u_{R,M,\TT_\ell}^{\rm (rb)}}
         {\XX_{R,M}^{\rm (rb)}}
    \lesssim{}&
    \min\left\{
        \eta_{\ell,R,M}^{\rm (rb)},
        C_{{\rm approx},R,M}^{\rm (rb)}
        \#\TT_\ell^{-s_{R,M}^{\rm (rb)}}
    \right\}
    \\
    &+e^{\alpha\tend}\mathcal C_{\rm RB} R^{1/4}
      e^{-\sqrt{\frac{\pi d(\gamma-\frac12)R}{2}}}
    \\
    &+e^{\alpha\tend}\mathcal C_{\rm quad}^{1/2}
      e^{-\sqrt{\pi d(\gamma-\frac12)M}}
\end{aligned}
\end{equation}
for all $\ell\in\mathbb N$, where $s_{R,M}^{\rm (rb)}>0$ and
$C_{{\rm approx},R,M}^{\rm (rb)}$ are the rate and approximation-class
constant in \eqref{eq:approxclass} for $Z=V_{R,M}^{\rm (rb)}$, and
$\eta_{\ell,R,M}^{\rm (rb)}$ is the estimator in \eqref{eq:estimator}
associated with $V_{R,M}^{\rm (rb)}$. The constants displayed in the last two
terms are independent of $R$, $M$, and $\ell$.
\end{theorem}

\begin{proof}
Observe that Theorem~\ref{thm:convergence_time_approx_V_rb_R} holds true for
$V_{R,M}^{\rm (rb)}$ instead of $V_R^{\rm (rb)}$, i.e.,
\begin{equation}\label{eq:fully_discrete_split}
\begin{aligned}
    \norm{u_h-u_{R,M,\TT_\ell}^{\rm (rb)}}
         {\XX_{R,M}^{\rm (rb)}}
    \lesssim{}&
    \min\left\{
        \eta_{\ell,R,M}^{\rm (rb)},
        C_{{\rm approx},R,M}^{\rm (rb)}
        \#\TT_\ell^{-s_{R,M}^{\rm (rb)}}
    \right\}
    \\
    &+
    \norm{u_h-P_{R,M}^{\rm (rb)}u_h}
         {\XX_{R,M}^{\rm (rb)}}.
\end{aligned}
\end{equation}
Furthermore, it follows from \eqref{eq:mixed_ambient_control},
\eqref{eq:eps_V_R_Laplace}, and Lemma~\ref{lmm:quadrature_error} that
\begin{equation}\label{eq:fully_discrete_projection_1}
\begin{aligned}
    \norm{u_h-P_{R,M}^{\rm (rb)}u_h}
         {\XX_{R,M}^{\rm (rb)}}^2
    &\lesssim
    e^{2\alpha\tend}\varepsilon(V_{R,M}^{\rm (rb)})
    \\
    &\leq
    e^{2\alpha\tend}\left(
        \varepsilon^{(M)}(V_{R,M}^{\rm (rb)})
        +\mathcal C_{\rm quad}
         e^{-\sqrt{2\pi d(2\gamma-1)M}}
    \right).
\end{aligned}
\end{equation}
{Furthermore, let $V_R^{\rm (rb)}$ denote the reduced space in
\eqref{eq:min_time_domain_2}. The} minimizing property in \eqref{eq:fPOD} and
Lemma~\ref{lmm:quadrature_error} yield
\begin{equation}\label{eq:fully_discrete_projection_2}
\begin{aligned}
    \varepsilon^{(M)}(V_{R,M}^{\rm (rb)})
    &\leq \varepsilon^{(M)}(V_R^{\rm (rb)})
    \\
    &\leq \varepsilon(V_R^{\rm (rb)})
      +\mathcal C_{\rm quad}
       e^{-\sqrt{2\pi d(2\gamma-1)M}}
    \\
    &\leq \mathcal C_{\rm RB}^2 R^{1/2}
       e^{-\sqrt{2\pi d(\gamma-\frac12)R}}
      +\mathcal C_{\rm quad}
       e^{-\sqrt{2\pi d(2\gamma-1)M}},
\end{aligned}
\end{equation}
where the last inequality follows from
Lemma~\ref{lem:exponential_convergence_RB}. Combining
\eqref{eq:fully_discrete_projection_1} and
\eqref{eq:fully_discrete_projection_2}, taking square roots, and using
$\sqrt{a+b}\leq\sqrt a+\sqrt b$, we obtain
\begin{align*}
    \norm{u_h-P_{R,M}^{\rm (rb)}u_h}
         {\XX_{R,M}^{\rm (rb)}}
    \lesssim{}
    e^{\alpha\tend}\mathcal C_{\rm RB}R^{1/4}
    e^{-\sqrt{\pi d(\gamma-\frac12)R/2}}
    +
    e^{\alpha\tend}\mathcal C_{\rm quad}^{1/2}
    e^{-\sqrt{\pi d(\gamma-\frac12)M}}.
\end{align*}
Inserting this estimate into \eqref{eq:fully_discrete_split} proves
\eqref{eq:fully_discrete_error}.
\end{proof}

\subsection{Cost Comparison}\label{sec:costs}
We conclude this section by providing a cost comparison
between the numerical approximation of the parabolic problem
with and without the reduced-basis compression. In both cases,
we use the adaptive Radau IIA scheme introduced in
Section \ref{sec:modCN} and assume that at each time step we
    can compute the solution in $\mathcal{O}(N_h)$ operations (which is realistic with, e.g., multigrid preconditioning).
    The optimality of the time stepping from Theorem~\ref{thm:optimal_timestepping}, together with linear convergence $\eta_{L} \lesssim q^{L-\ell}\eta_{\ell}$ for all $0\leq \ell<L$ and some $0<q<1$ (see, e.g.,~\cite[Lemma~6]{infsup}), and $\#\TT_L\leq 3\#\TT_{L-1}$ shows
        \begin{equation}\label{eq:bound_cost}
        \sum_{\ell=1}^L
        \# \mathcal{T}_\ell
        \lesssim
        \sum_{\ell=1}^{L-1}
        \# \mathcal{T}_\ell
        +
        \# \mathcal{T}_{L-1}
        \lesssim
        \sum_{\ell=1}^{L-1}
        \eta_\ell^{-1/s}
        \lesssim
        \eta_{L-1}^{-1/s}.
    \end{equation}

\emph{Cost without reduced-basis compression:} After $L+1$ steps of the adaptive algorithm, the total cost is
    \begin{equation*}
        \text{Cost}
        \sim
        N_h
        \sum_{\ell=0}^{L}
        \# \mathcal{T}_\ell\lesssim
        N_h\eta_{L-1}^{-1/s}.
    \end{equation*}

\emph{Cost with reduced-basis compression.}
    With the reduced basis compression, the total cost includes the computational effort to compute the reduced space $ V^{\normalfont\text{(rb)}}_{R,M}$ and the cost of solving the reduced system with the adaptive time-stepping method.
    Although the sinc quadrature contains $2M+1$ points, conjugate symmetry
    reduces the computation to $M+1$ distinct shifted systems. Hence, the
    snapshot cost is $\mathcal O(MN_h)$.
    The full procedure requires the computation of $M+1\ll N_h$ distinct samples in the Laplace domain (cost $\mathcal{O}(N_h)$ per sample), the computation of the reduced space using the SVD, the assembly of the reduced matrices, and the solution of a dense $R \times R$ Galerkin system at each time step.
    After $L+1$ steps of the adaptive algorithm, we have
    \begin{equation*}
        \text{Cost}^{\text{(rb)}}
        \sim
        \underbrace{M N_h}_{\text{Snapshots}}
        +
        \underbrace{N_h M^2}_{\text{SVD}}
        +
        \underbrace{N_hR^2}_{\text{Reduced assembly}}
        +
        \underbrace{
        R^3
        \sum_{\ell=1}^L
        \# \mathcal{T}_\ell
        }_{\text{Time stepping}}
        \lesssim
        M N_h
        +
        N_h M^2
        +
        N_hR^2
        +
        R^3
        \eta_{L-1}^{-1/s}.
    \end{equation*}
If $L$ is the first iteration with $\eta_L < \eps$, we know $\eta_{L-1}^{-1/s}\leq  \eps^{-1/s}$.
Theorem \ref{thm:fully_discrete_error} shows that we require $R = \mathcal{O}(\log(1/\eps)^2)$ and $M = \mathcal{O}(\log(1/\eps)^2)$ to achieve an overall error of $\mathcal{O}(\eps)$, which results in
\begin{equation*}
    \text{Cost}
    \lesssim
    N_h
    \eps^{-1/s}
    \quad
    \text{and}
    \quad
    \text{Cost}^{\text{(rb)}}
    \lesssim
    N_h  \log(1/\eps)^4
    +
    \log(1/\eps)^6
    \eps^{-1/s}.
\end{equation*}
{
Observe that in Theorem \ref{thm:fully_discrete_error} the factor
$e^{\alpha\tend}\mathcal C_{\rm RB}>0$ possibly depends on the
discretization parameter $h>0$, usually in an algebraic fashion.
Therefore, to offset the growth of this constant as $h$
tends to zero, i.e., as one refines the discrete space $V_h$,
one should select $R$ at least $\mathcal{O}(\log(h)^2)$.}
Note that the cost of the reduced-basis compression is additive in $N_h$ and $\eps^{-1/s}$ (up to $\log$-factors), while that of the direct approach is multiplicative.

\begin{remark}\label{rem:common_temporal_rates}
Let $I=(0,\tend)$ and $0<s_h<k$, where $k$ is the temporal
polynomial degree. Suppose that, for some $0<\tau<\infty$,
\[
    f_h:=f|_{V_h}
    \in B^{s_h}_{\tau,\tau}(I;V_h^\star)
       \cap L^2(I;V_h^\star),
    \qquad
    \frac1\tau<s_h+\frac12.
\]
Restriction to the reduced space preserves this regularity.
Under the assumptions of Appendix~\ref{sec:rates}, we obtain
\[
    u_h,\;u_R^{\rm (rb)},\;u_{R,M}^{\rm (rb)}
    \in B^{s_h+1}_{\tau,\tau}(I;V_h)\cap H^1(I;V_h).
\]
The one-dimensional Besov approximation criterion
\cite[Theorem 4.1]{morin23}, applied componentwise, therefore
certifies rate $s_h$ for all three problems in
\eqref{eq:approxclass}. Thus the cost comparison may use
$s_R^{\rm rb}=s_{R,M}^{\rm rb}:=s_h$.
\end{remark}

\begingroup
\raggedbottom
\makeatletter
\setlength{\@fptop}{0pt}
\setlength{\@fpsep}{12pt}
\setlength{\@fpbot}{0pt plus 1fil}
\makeatother
\section{Numerical Results}
\label{sec:numerical_results}

We present numerical results portraying the performance of the fully discrete
LT-MOR method in three aspects:
\begin{itemize}
\item[(i)] Convergence of the residual estimator under uniform and adaptive
time refinement, together with the solution error for the reduced computations.
\item[(ii)] Accuracy with respect to the high-fidelity (HF) solution as the
Laplace sampling parameter $M$ and the dimension $R$ of the reduced space
vary.
\item[(iii)] Speed-up with respect to the adaptive high-fidelity computation,
including assembly and reduced-space construction in the measured costs.
\end{itemize}
We first consider two configurations in the unit square.  We then address the
L-shaped configuration, for which the nonseparable load is approximated by an
adaptively constructed separated representation.
The numerical results to be presented here aim to illustrate the role of time adaptivity in
Theorem~\ref{thm:optimal_timestepping}, reduced-space compression and Laplace
sampling in Theorem~\ref{thm:fully_discrete_error}, and the computational
costs discussed in Section~\ref{sec:costs}.  We compare the three
configurations in Section~\ref{sec:nr_discussion}.

\subsection{High-Fidelity Solver: Finite Element and Time Discretization}
\label{sec:nr_hf_solver}

We consider the abstract problem~\eqref{eq:parabolic_problem} on
$\Omega\subset\mathbb R^2$ with
$V=H_0^1(\Omega)$, $H=L^2(\Omega)$, $V^\star=H^{-1}(\Omega)$, and
$[0,\tend]=[0,1]$.  The operator $A\colon V\to V^\star$ is the
Laplacian equipped with homogeneous Dirichlet boundary conditions, defined
in weak form by $\dual{Av}{w}=\int_\Omega\nabla v\cdot\nabla w\,dx$.
The high-fidelity space $V_h\subset V$ consists of continuous piecewise affine
functions over a spatial triangulation $\mathcal T_h^\Omega$, and $u_h$ denotes the
solution of~\eqref{eq:parabolic_problem_V_h} in $V_h$.
The implementation uses the MATLAB library Gypsilab~\cite{alouges2018fem}.
For the discretization in time of the resulting semi-discrete problem, we
take $k=2$ in~\eqref{eq:cnscheme}, i.e., we consider the Radau IIA method
described in Section~\ref{sec:modCN}.
We initialize the uniform and adaptive computations with ten uniformly spaced
time nodes, including the endpoints of the interval.  Adaptive refinement
uses D\"orfler marking with $\theta=1/2$ as formulated in
Algorithm~\ref{alg:timeadapt}.
Following the numerical evidence presented in \cite{feischl2026optimaltimev2},
we do not perform the mesh closure procedure described in Algorithm~\ref{alg:timeadapt}.
Marked intervals are bisected without enforcing the grading
condition~\eqref{eq:graded}. For $k=2$, midpoint bisection replaces the trisection in
Algorithm~\ref{alg:timeadapt}.
Each time-refinement computation stops when its current mesh contains more
than $5\,000$ intervals or after $2\,500$ iterations.

\subsection{Problem Set-Up}
\label{sec:nr_problem_setup}

The estimate in Theorem~\ref{thm:fully_discrete_error} separates the error
arising from the time discretization from the contributions associated with
the reduced dimension $R$ and the Laplace sampling parameter $M$.  We assess
these contributions by varying $M$ and $R$ independently.  For the computation
of the Laplace snapshots in~\eqref{eq:sinc_points}, we set
{$\alpha=1$ and $\vartheta=1.5M^{-1/2}$} for
$M\in\{25,\,50,\,75,\,100\}$. We retain only the nonnegative indices,
since the remaining samples follow by conjugate symmetry.
The reduced spaces are constructed from the Laplace-domain solution and
time-derivative snapshots.

{All errors} are measured in the space--time norm of $\XX_{V_h}$ against a
fully discrete high-fidelity reference.  For the uniform and adaptive
histories, let $u_{h,\TT^\star}$ denote the final adaptive high-fidelity
solution and let $u^{\mathrm{(rb)}}_{R,M,\TT_\ell}$ be the reduced solution at
iteration $\ell$.  Here, $\TT_\ell$ denotes the mesh in either refinement
sequence.  We use
\begin{equation}\label{eq:nr_adaptive_X_error}
 E_{M,R,\ell}
 :=\norm{
 u_{h,\TT^\star}-u^{\mathrm{(rb)}}_{R,M,\TT_\ell}
 }{\XX_{V_h}}.
\end{equation}
For the fixed-mesh rank study, we compute the space--time error for each
integer rank up to the largest available numerical rank $R_{\max}(M)$ on
$\TT^\star$, without further time adaptivity, and define
\begin{equation}\label{eq:nr_discrete_X_error}
 E_{M,R}
 :=\norm{
 u_{h,\TT^\star}
 -u^{\mathrm{(rb)}}_{R,M,\TT^\star}
 }{\XX_{V_h}}.
\end{equation}

We measure each wall-clock time component once with MATLAB R2024b
under Linux Mint 22 on a workstation equipped with
an Intel Core i5-12400 processor and $32$~GB RAM.  We aggregate finite element
assembly, initial-data assembly, and source construction as
\[
 t_{\rm assm}=t_{\rm FEM}+t_{u_0}+t_f
\]
and define the total measured times and speed-up by
\begin{align}
t_{\rm HF}
 &=t_{\rm assm}+t_{\rm HF}^{\rm ad},
 \label{eq:nr_hf_total}\\
t_{\rm MOR}
 &=t_{\rm assm}+t_{\rm Lap}+t_{\rm RB}+t_{\rm red}
   +t_{\rm MOR}^{\rm ad}+t_{\rm rec},
 \label{eq:nr_mor_total}\\
S_{\rm tot}&=t_{\rm HF}/t_{\rm MOR}.
\label{eq:nr_speedup}
\end{align}
Here, $t_{\rm Lap}$, $t_{\rm RB}$, and $t_{\rm red}$ denote the Laplace solves,
the construction of the reduced basis, and reduced assembly, respectively.
The terms $t_{\rm HF}^{\rm ad}$ and $t_{\rm MOR}^{\rm ad}$ correspond to the
adaptive time-stepping loops, while $t_{\rm rec}$ denotes the reconstruction.
Error evaluation, plotting, and file output are excluded from these totals.

\subsection{Results in the Unit Square}
\label{sec:nr_square}

We compute the solution to the heat equation in the unit square
$\Omega_\square=(0,1)^2$ with the following set-up.
\begin{itemize}
\item[(i)] \textbf{FE Discretization.}  We use a Gypsilab square mesh
with $20\,402$ triangles and $10\,000$ free degrees of freedom in the
$\mathbb{P}^1$ space.  Its mesh size is $h=1.40\times10^{-2}$.
\item[(ii)] \textbf{Construction of the Reduced Space.}  We construct the
reduced spaces using the Laplace parameters specified in
Section~\ref{sec:nr_problem_setup}.
\item[(iii)] \textbf{Problem Data.}  We consider the following two
configurations.
\begin{itemize}
\item[(a)] We set $u_0=0$ and
\begin{equation}\label{eq:nr_abs_power_rhs}
 f(x,t)=\lvert t-1/2\rvert^{0.55},
 \qquad (x,t)\in\Omega_\square\times[0,1].
\end{equation}
The finite element load is exactly separated in this case because the source
is constant in space.
\item[(b)] We set $f=0$ and
$u_0=1$.  This initial condition is not compatible with the homogeneous
Dirichlet boundary condition, i.e., $u_0\notin V_h$.  We therefore use the
$L^2(\Omega_\square)$-orthogonal projection of $u_0$ onto $V_h$.
\end{itemize}
\end{itemize}

\subsubsection{High-Fidelity Adaptivity and Final Time-Step Sizes}

Figures~\ref{fig:nr_square_abs_hf_mesh} and
\ref{fig:nr_square_ic_hf_mesh} portray the high-fidelity residual estimator
and the final time-step sizes $\Delta t_n=t_n-t_{n-1}$ plotted against time on
$[0,1]$.
Both figures also include the corresponding space--time errors.
The final
uniform meshes contain $9\,216$
intervals, whereas the adaptive high-fidelity meshes contain $5\,577$
intervals for configuration~(a) and $5\,657$ intervals for
configuration~(b). The adaptive estimator exhibits approximately
second-order decay in both configurations. Under uniform refinement,
configuration~(a) shows approximately first-order decay, while
configuration~(b) initially follows the $\#\TT^{-1/2}$ reference slope and
becomes steeper on finer meshes.

\begin{figure*}[!t]
\centering
\begin{imasubfigure}[t]{0.485\linewidth}
\centering
\vspace{0pt}
\includegraphics[width=\textwidth]{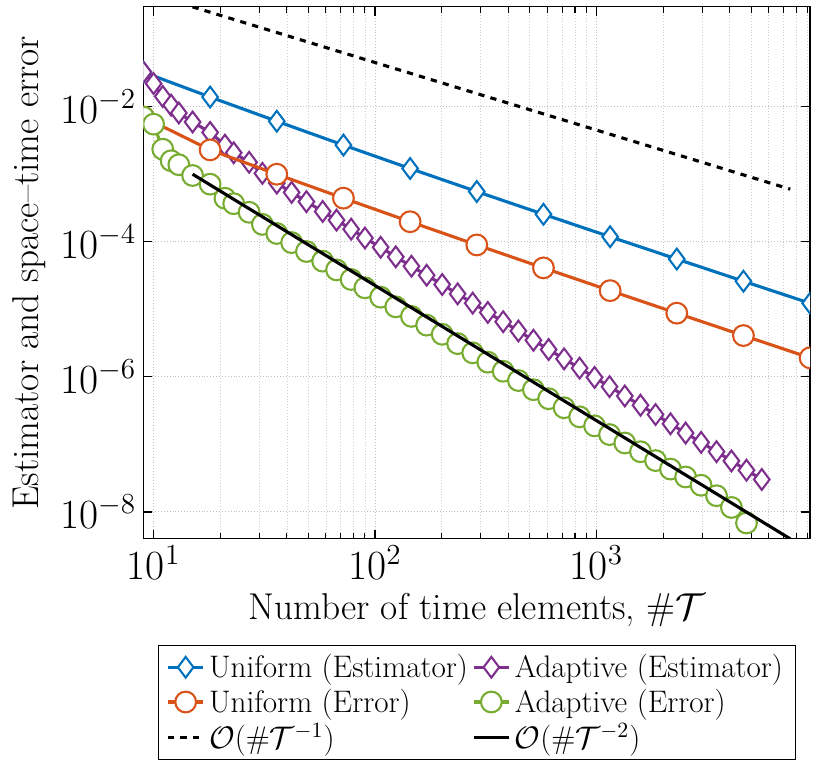}
\end{imasubfigure}\hfill
\begin{imasubfigure}[t]{0.485\linewidth}
\centering
\vspace{0pt}
\includegraphics[width=\textwidth]{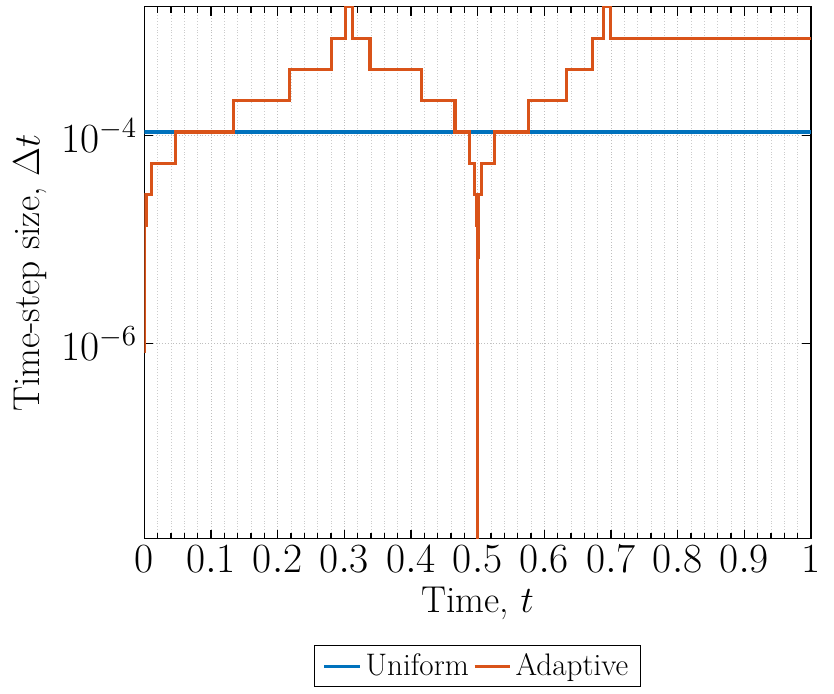}
\end{imasubfigure}
\par
\begin{imasubfigure}[t]{0.485\linewidth}
\imasubcaption{High-Fidelity Estimator and Space--Time Error.}
\end{imasubfigure}\hfill
\begin{imasubfigure}[t]{0.485\linewidth}
\imasubcaption{Final Uniform and Adaptive Time-Step Sizes.}
\end{imasubfigure}
\caption{Configuration~(a), $f(x,t)=\lvert t-1/2\rvert^{0.55}$ and $u_0=0$:
high-fidelity residual estimator and space--time error under uniform and adaptive refinement
(left, log--log) and final time-step sizes $\Delta t_n$ (right, logarithmic
vertical axis).  The estimator reference powers are $\#\TT^{-1}$ and $\#\TT^{-2}$.
The errors are measured in $\XX_{V_h}$ against the final adaptive
high-fidelity solution, whose zero error is omitted from the logarithmic plot.}
\label{fig:nr_square_abs_hf_mesh}
\end{figure*}

\begin{figure*}[!t]
\centering
\begin{imasubfigure}[t]{0.485\linewidth}
\centering
\vspace{0pt}
\includegraphics[width=\textwidth]{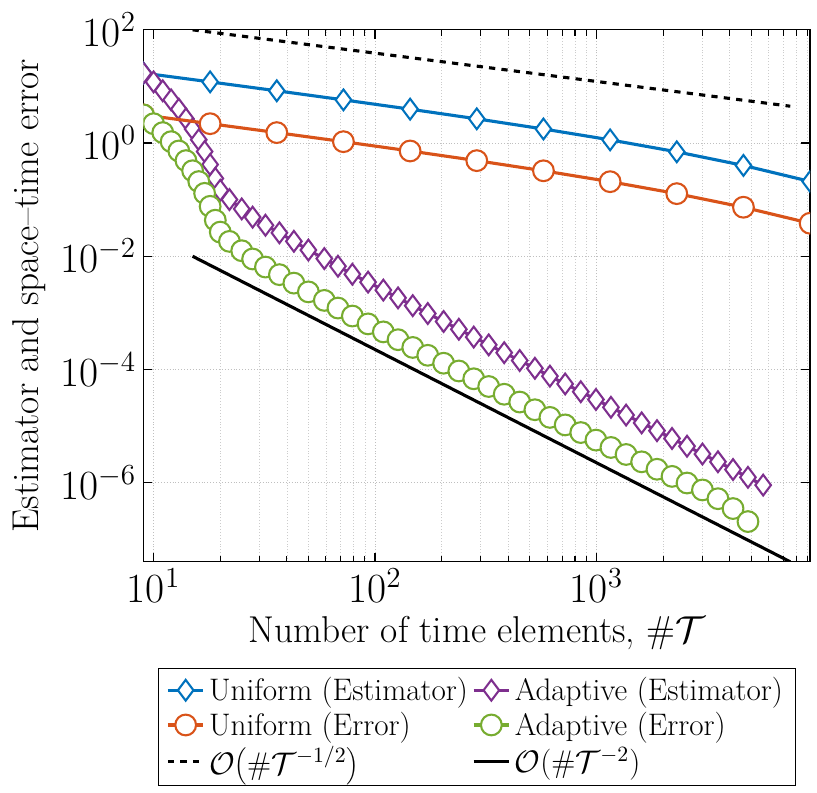}
\end{imasubfigure}\hfill
\begin{imasubfigure}[t]{0.485\linewidth}
\centering
\vspace{0pt}
\includegraphics[width=\textwidth]{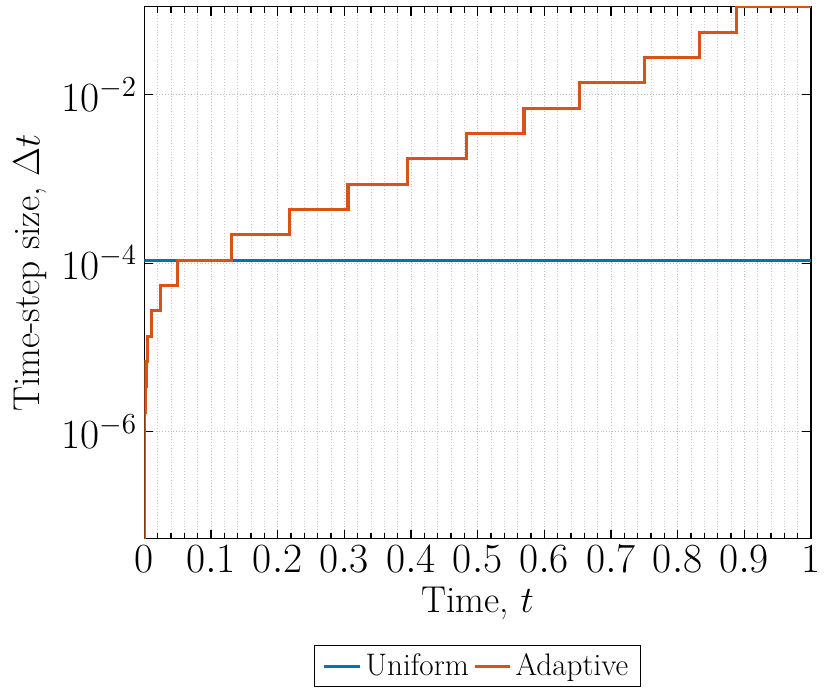}
\end{imasubfigure}
\par
\begin{imasubfigure}[t]{0.485\linewidth}
\imasubcaption{High-Fidelity Estimator and Space--Time Error.}
\end{imasubfigure}\hfill
\begin{imasubfigure}[t]{0.485\linewidth}
\imasubcaption{Final Uniform and Adaptive Time-Step Sizes.}
\end{imasubfigure}
\caption{Configuration~(b), $f=0$ and projected $u_0=1$:
high-fidelity residual estimator and space--time error under uniform and adaptive
refinement (left, log--log) and final time-step sizes $\Delta t_n$ (right,
logarithmic vertical axis).  The estimator reference powers are $\#\TT^{-1/2}$
and $\#\TT^{-2}$.
The errors are measured in $\XX_{V_h}$ against the final adaptive
high-fidelity solution, whose zero error is omitted from the logarithmic plot.}
\label{fig:nr_square_ic_hf_mesh}
\end{figure*}

The meshes resolve two distinct localized temporal features.  For
configuration~(a), the adaptive mesh concentrates sharply around
$t=1/2$, where the time derivative of the load is singular, and is nearly
symmetric away from that point.  Its time-step sizes range from
$1.32\times10^{-8}$ to $1.74\times10^{-3}$.  For configuration~(b), the
smallest elements occur next to $t=0$, resolving the initial
transient.  In this case, the time-step sizes range from
$5.30\times10^{-8}$ to $1.11\times10^{-1}$.  The final uniform
time-step size is $1.09\times10^{-4}$ in both configurations.  Thus, the
adaptive meshes resolve the localized temporal features while retaining much
larger time steps in the regular portions of the interval.

\subsubsection{Rank-Dependent Adaptive Convergence}

Figures~\ref{fig:nr_square_abs_ranks} and
\ref{fig:nr_square_ic_ranks} show the residual estimator together with the
space--time error~\eqref{eq:nr_adaptive_X_error} at every uniform and adaptive
refinement iteration. Figure~\ref{fig:nr_square_abs_ranks} uses $M=50$
and $R\in\{5,\,10,\,20,\,30\}$. Figure~\ref{fig:nr_square_ic_ranks} uses
$M=100$ and $R\in\{1,\,5,\,10,\,20,\,30,\,40\}$.
For each $R$, the uniform and adaptive computations
are refined independently.
For each fixed $R$, the curves show the effect of refining the time mesh.
Comparing the curves for different values of $R$ shows the additional effect
of enlarging the reduced space.

For configuration~(a), increasing $R$ lowers the final adaptive
error from $5.78\times10^{-4}$ at $R=5$ to $1.94\times10^{-9}$ at $R=30$.
At the two largest ranks, the final uniform error remains near
$1.87\times10^{-6}$, whereas the adaptive computation
continues to reduce the temporal contribution.  Reduced-space truncation
dominates for small $R$, whereas the time-discretization error becomes
dominant on the uniform meshes once the reduced space is sufficiently rich.

\begin{figure*}[!t]
\centering
\begin{imasubfigure}[t]{0.485\linewidth}
\centering\vspace{0pt}
\includegraphics[width=\textwidth]{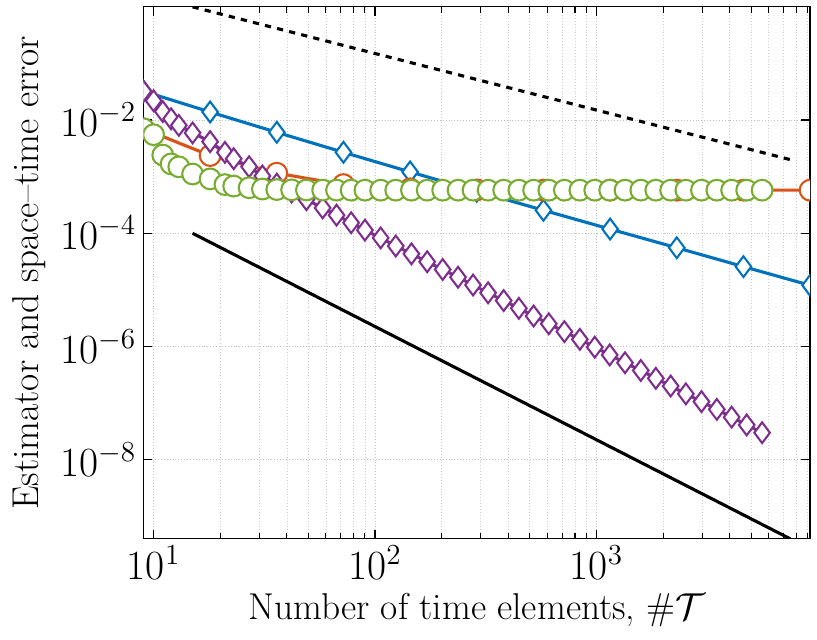}
\imasubcaption{$R=5$.}
\end{imasubfigure}
\hfill
\begin{imasubfigure}[t]{0.485\linewidth}
\centering\vspace{0pt}
\includegraphics[width=\textwidth]{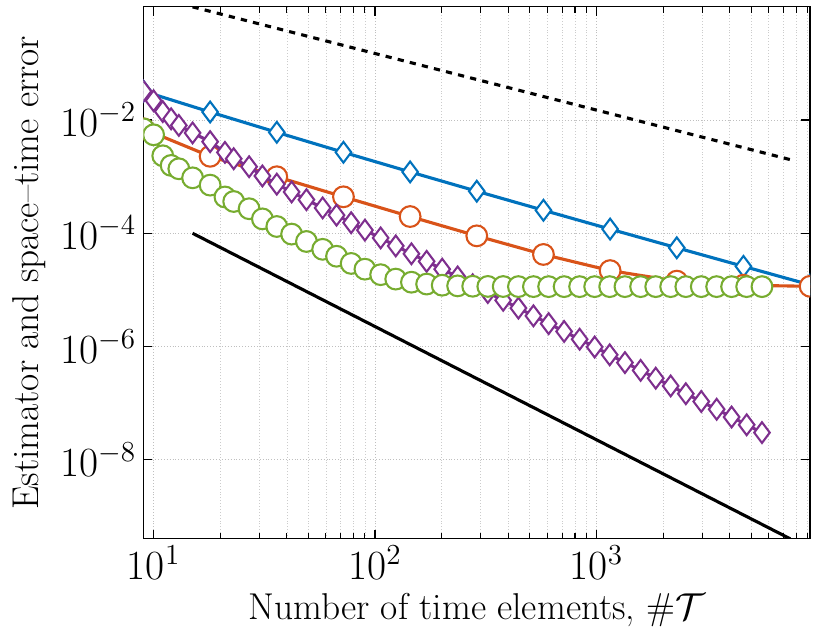}
\imasubcaption{$R=10$.}
\end{imasubfigure}
\par\smallskip
\begin{imasubfigure}[t]{0.485\linewidth}
\centering\vspace{0pt}
\includegraphics[width=\textwidth]{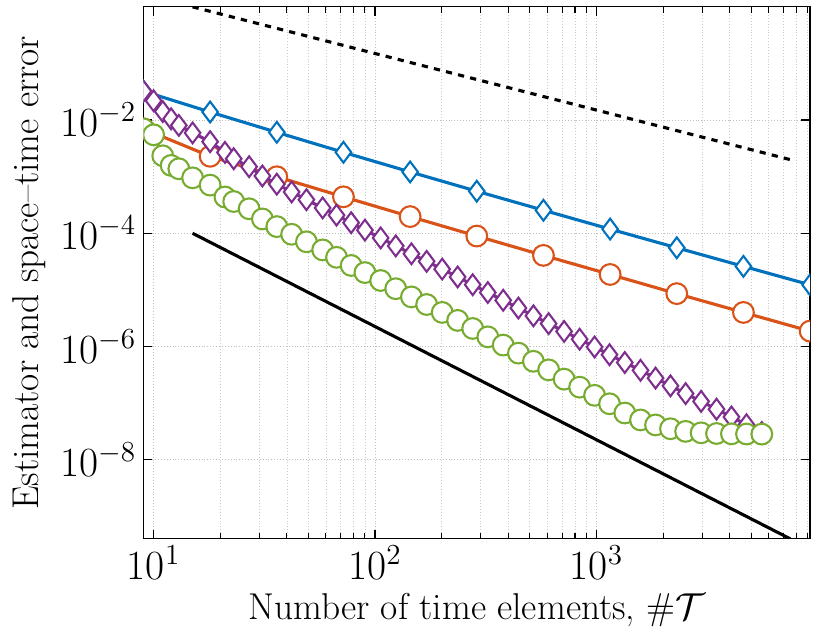}
\end{imasubfigure}
\hfill
\begin{imasubfigure}[t]{0.485\linewidth}
\centering\vspace{0pt}
\includegraphics[width=\textwidth]{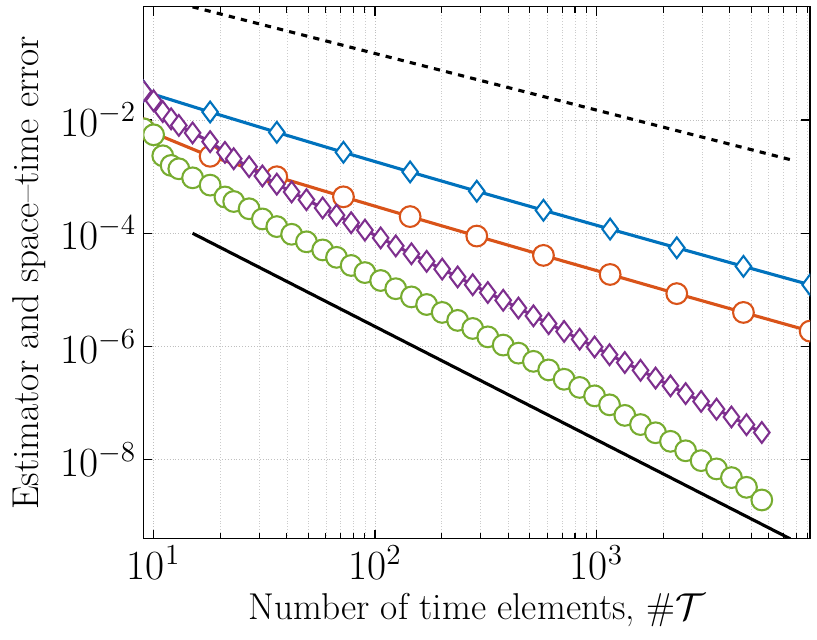}
\end{imasubfigure}
\par
\includegraphics[width=0.80\linewidth]{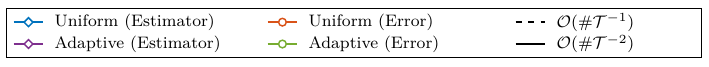}
\par
\begin{imasubfigure}[t]{0.485\linewidth}
\imasubcaption{$R=20$.}
\end{imasubfigure}\hfill
\begin{imasubfigure}[t]{0.485\linewidth}
\imasubcaption{$R=30$.}
\end{imasubfigure}
\caption{Configuration~(a), $f(x,t)=\lvert t-1/2\rvert^{0.55}$ and $u_0=0$:
uniform and adaptive convergence for $M=50$ and $R\in\{5,\,10,\,20,\,30\}$.
Every panel displays the residual estimator and the absolute space--time error over the
complete refinement history. The dashed and solid reference lines are $\#\TT^{-1}$ and
$\#\TT^{-2}$, respectively. Both axes are logarithmic.}
\label{fig:nr_square_abs_ranks}
\end{figure*}

\begin{figure*}[!t]
\centering
\begin{imasubfigure}[t]{0.485\linewidth}
\centering\vspace{0pt}
\includegraphics[width=\textwidth]{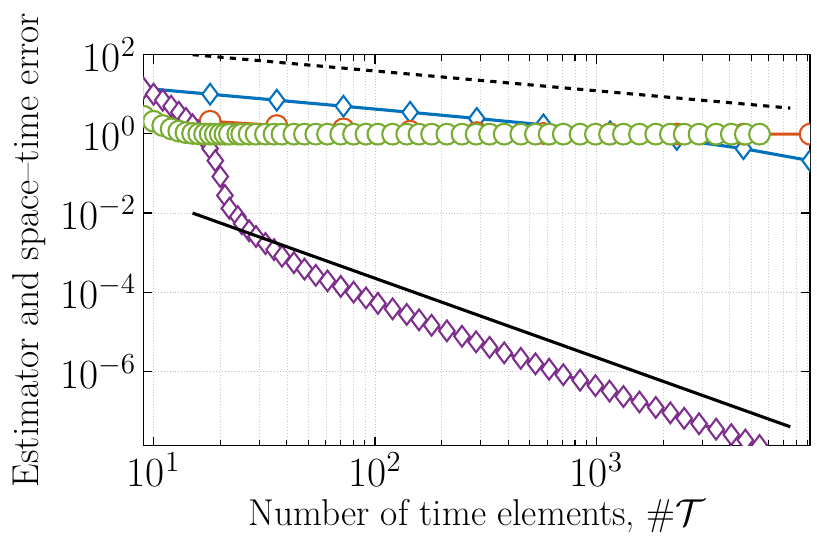}
\imasubcaption{$R=1$.}
\end{imasubfigure}
\hfill
\begin{imasubfigure}[t]{0.485\linewidth}
\centering\vspace{0pt}
\includegraphics[width=\textwidth]{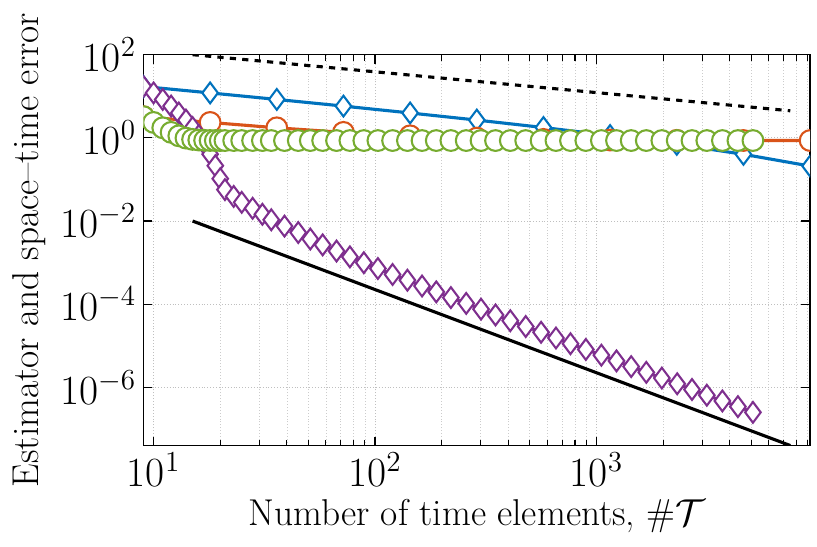}
\imasubcaption{$R=5$.}
\end{imasubfigure}
\par\smallskip
\begin{imasubfigure}[t]{0.485\linewidth}
\centering\vspace{0pt}
\includegraphics[width=\textwidth]{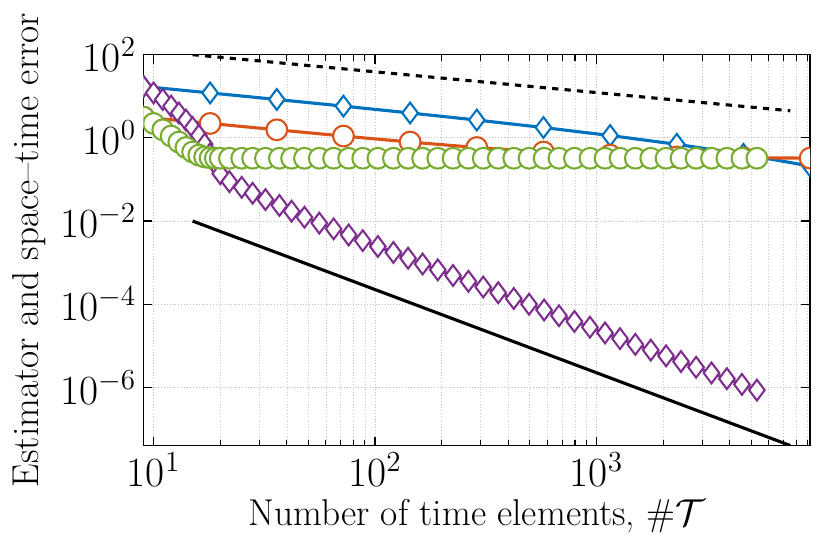}
\imasubcaption{$R=10$.}
\end{imasubfigure}
\hfill
\begin{imasubfigure}[t]{0.485\linewidth}
\centering\vspace{0pt}
\includegraphics[width=\textwidth]{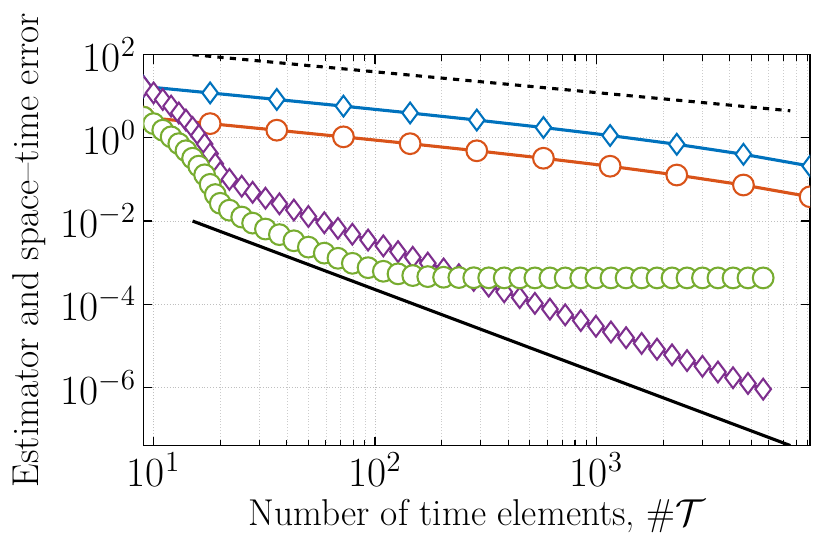}
\imasubcaption{$R=20$.}
\end{imasubfigure}
\par\smallskip
\begin{imasubfigure}[t]{0.485\linewidth}
\centering\vspace{0pt}
\includegraphics[width=\textwidth]{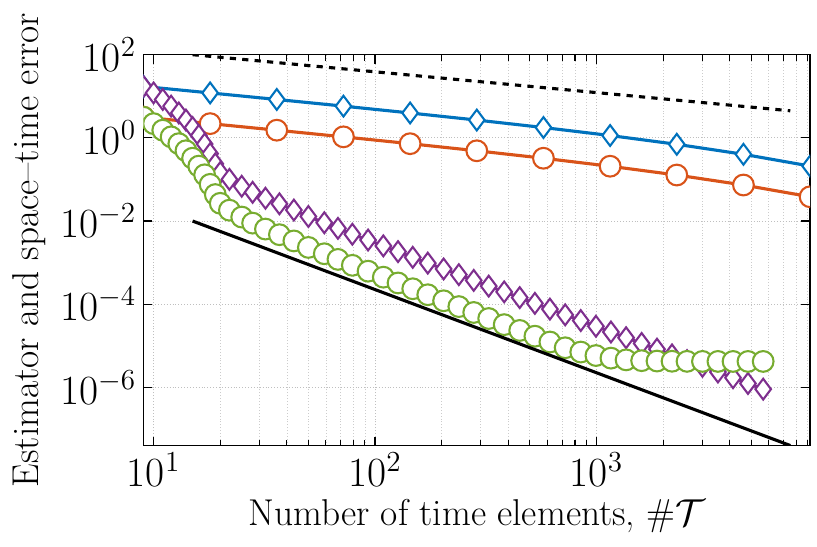}
\end{imasubfigure}
\hfill
\begin{imasubfigure}[t]{0.485\linewidth}
\centering\vspace{0pt}
\includegraphics[width=\textwidth]{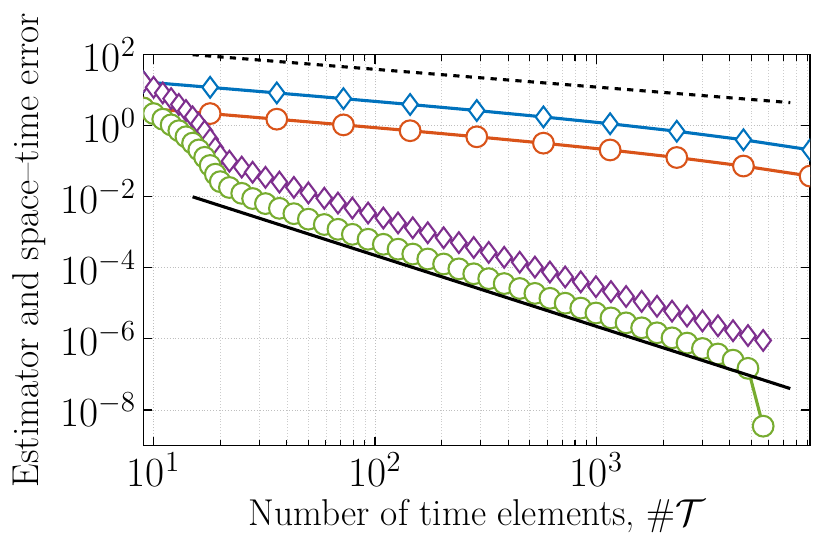}
\end{imasubfigure}
\par
\includegraphics[width=0.80\linewidth]{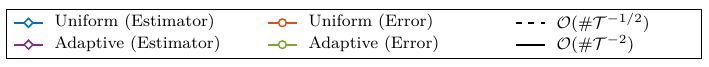}
\par
\begin{imasubfigure}[t]{0.485\linewidth}
\imasubcaption{$R=30$.}
\end{imasubfigure}\hfill
\begin{imasubfigure}[t]{0.485\linewidth}
\imasubcaption{$R=40$.}
\end{imasubfigure}
\caption{Configuration~(b), $f=0$ and projected $u_0=1$:
uniform and adaptive convergence for $M=100$ and $R\in\{1,\,5,\,10,\,20,\,30,\,40\}$.
Every panel displays the residual estimator and the absolute space--time error over the
complete refinement history. The dashed and solid reference lines are $\#\TT^{-1/2}$ and
$\#\TT^{-2}$, respectively. Both axes are logarithmic.}
\label{fig:nr_square_ic_ranks}
\end{figure*}

For configuration~(b), Figure~\ref{fig:nr_square_ic_ranks} shows that
the errors for the smallest reduced spaces level off under time refinement.
At larger $R$, the adaptive histories show the benefit of resolving the initial
transient. At $R=40$, the final adaptive error is
$3.50\times10^{-9}$, whereas the final uniform error is $3.83\times10^{-2}$.

\subsubsection{Laplace Sampling and Reduced Dimension}

Figure~\ref{fig:nr_square_abs_compression} portrays the decay of the normalized
singular values and the convergence of the fixed-mesh error for
configuration~(a).  The numerical ranks of the combined
solution/derivative snapshot matrices are $17$, $30$, $42$, and $44$ for
$M=25$, $50$, $75$, and $100$, respectively.  At the maximum available
dimensions, $E_{M,R}$ is
$1.13\times10^{-6}$,
$1.94\times10^{-9}$, $2.39\times10^{-13}$, and $4.73\times10^{-14}$ as $M$
increases.  The singular-value decay illustrates the compressibility
described in Theorem~\ref{thm:exp_conv}.  Observe that these error values
compare different $M$ and different maximum ranks.  Their decrease reflects
the combined effect of sampling and reduced dimension, rather than the
sampling contribution in Theorem~\ref{thm:fully_discrete_error} alone.
At the last two levels, roundoff may affect the errors, so we do not infer a
further convergence rate from these values.

\begin{figure*}[!t]
\centering
\includegraphics[width=\linewidth]{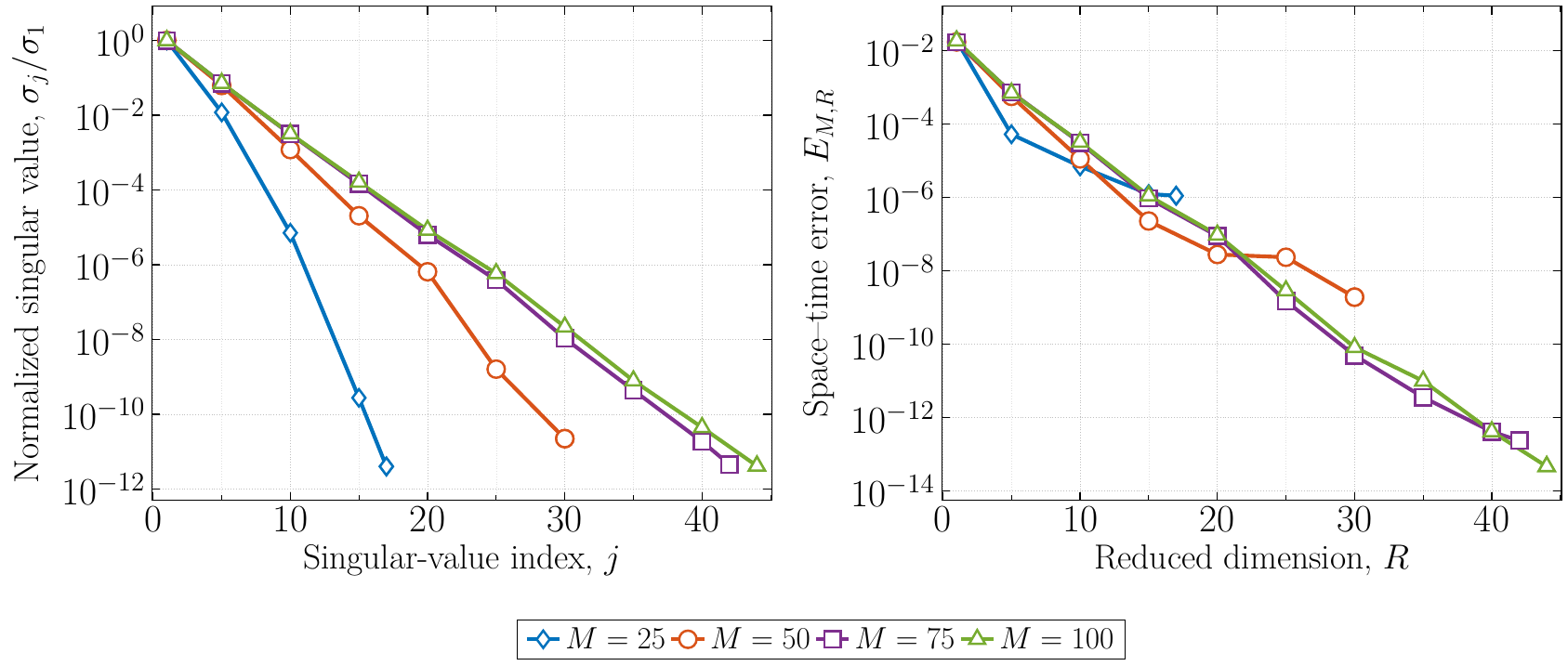}
\par\smallskip
\makebox[0.44\linewidth]{\small (A) Laplace-Snapshot Spectrum}\hfill
\makebox[0.44\linewidth]{\small (B) Error Versus Reduced Dimension}
\caption{Configuration~(a), $f(x,t)=\lvert t-1/2\rvert^{0.55}$ and $u_0=0$:
normalized singular values of the weighted, norm-transformed Laplace
solution/derivative snapshot matrices with
$M\in\{25,\,50,\,75,\,100\}$ (left) and the absolute fixed-mesh space--time error
\eqref{eq:nr_discrete_X_error} versus $R$ (right).  Both vertical axes are
logarithmic.}
\label{fig:nr_square_abs_compression}
\end{figure*}

Figure~\ref{fig:nr_square_ic_compression} shows the decay of the snapshot-matrix
singular values for configuration~(b).  The numerical ranks are
$17$, $31$, $43$, and $47$, and the errors at the maximum available dimensions
are $2.91\times10^{-2}$,
$1.16\times10^{-4}$, $2.07\times10^{-8}$, and $4.57\times10^{-11}$.  For
$M=25$, the error decreases across the displayed ranks but remains
comparatively large at the maximum available rank $R=17$.  Increasing $M$ and
using the corresponding available ranks lowers the
error by several additional orders of magnitude.  The reduced Galerkin
solution does not minimize the space--time error in
\eqref{eq:nr_discrete_X_error}.  Thus, enlarging the reduced space does not
guarantee a decrease in this error at every rank.

\begin{figure*}[!t]
\centering
\includegraphics[width=\linewidth]{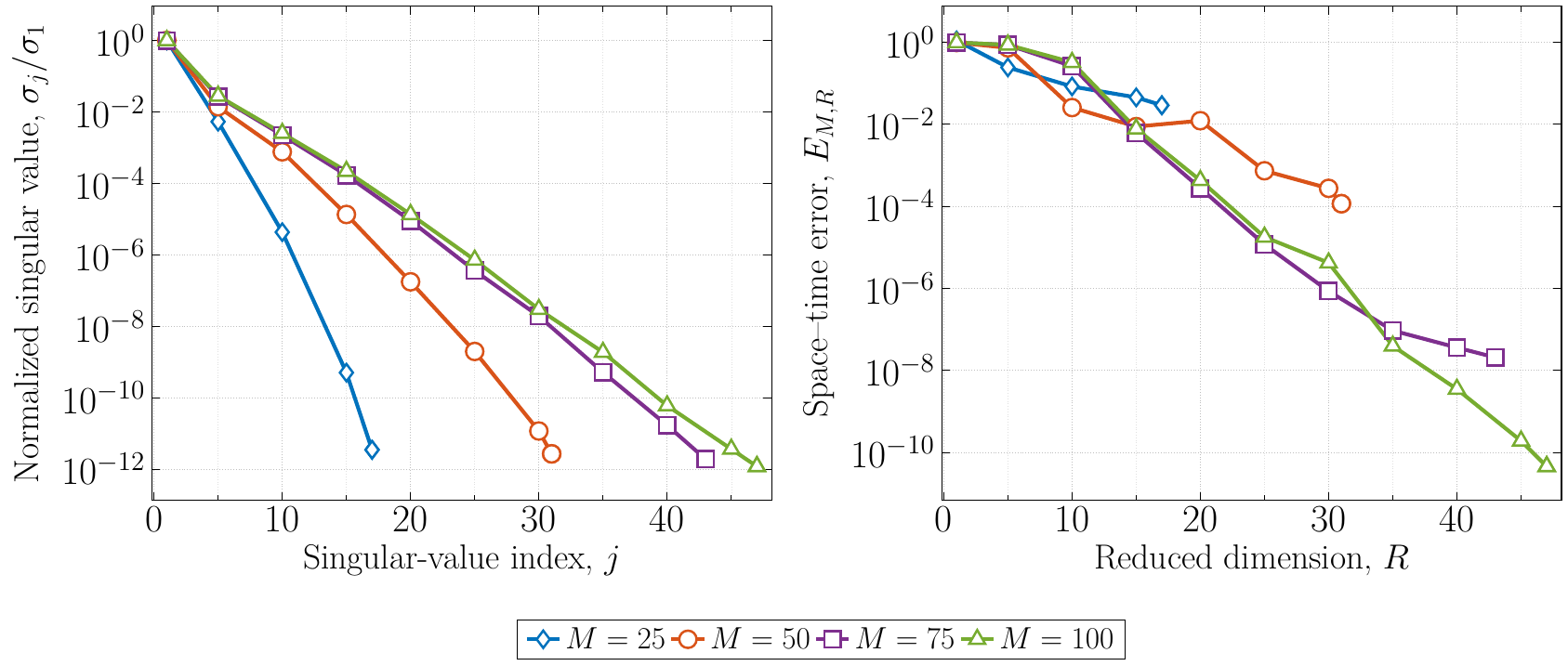}
\par\smallskip
\makebox[0.44\linewidth]{\small (A) Laplace-Snapshot Spectrum}\hfill
\makebox[0.44\linewidth]{\small (B) Error Versus Reduced Dimension}
\caption{Configuration~(b), $f=0$ and projected $u_0=1$: normalized singular
values of the weighted, norm-transformed solution/derivative snapshot
matrices for $M\in\{25,\,50,\,75,\,100\}$ (left) and the absolute
fixed-mesh space--time error versus $R$ (right).  Both vertical axes are
logarithmic.}
\label{fig:nr_square_ic_compression}
\end{figure*}

\subsubsection{Speed-Up}

Figure~\ref{fig:nr_square_speed} portrays the speed-up for the two square
configurations.  At the reduced dimensions listed in
Table~\ref{tab:nr_square_timings}, the speed-up ranges from $57.07$ to $72.13$ for
configuration~(a) and from $57.99$ to $75.08$ for configuration~(b).
Table~\ref{tab:nr_square_timings} presents the corresponding
wall-clock time components and totals.  This comparison measures the costs
of the reported adaptive computations, not the cost of attaining the same
error with both solvers.

\begin{figure*}[!t]
\centering
\begin{imasubfigure}[t]{0.485\linewidth}
\centering
\vspace{0pt}
\includegraphics[width=\textwidth]{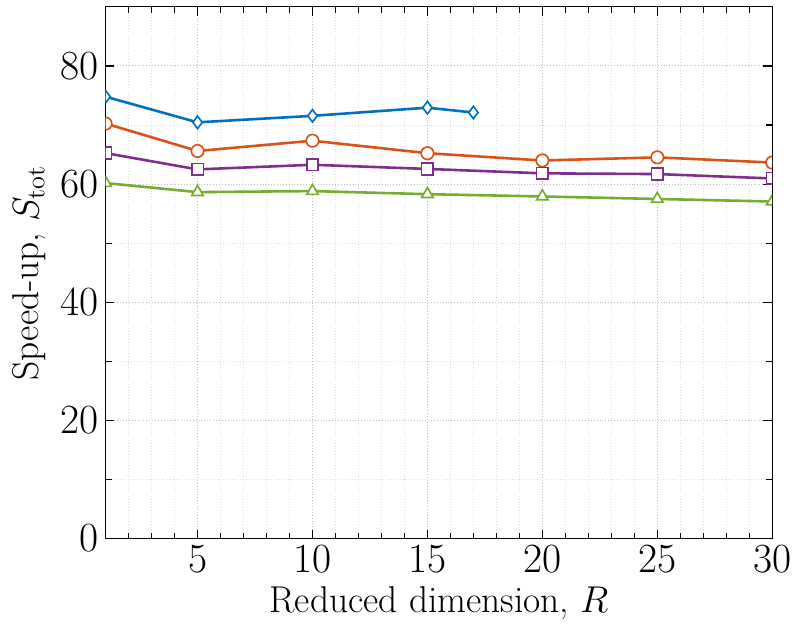}
\end{imasubfigure}\hfill
\begin{imasubfigure}[t]{0.485\linewidth}
\centering
\vspace{0pt}
\includegraphics[width=\textwidth]{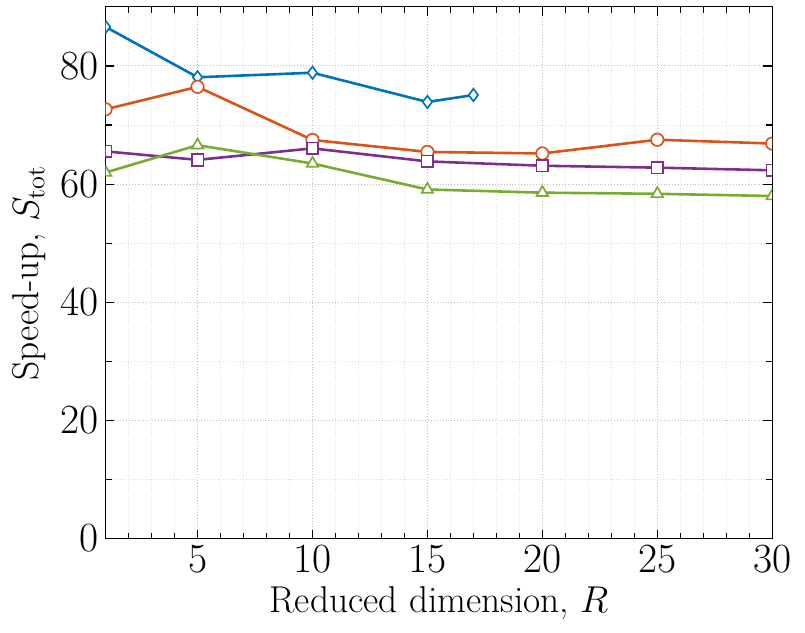}
\end{imasubfigure}
\par\smallskip
\includegraphics[width=0.58\linewidth]{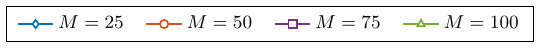}
\par\smallskip
\begin{imasubfigure}[t]{0.485\linewidth}
\imasubcaption{Configuration~(a): $f(x,t)=\lvert t-1/2\rvert^{0.55}$, $u_0=0$.}
\end{imasubfigure}\hfill
\begin{imasubfigure}[t]{0.485\linewidth}
\imasubcaption{Configuration~(b): $f=0$, projected $u_0=1$.}
\end{imasubfigure}
\par\smallskip
\caption{Speed-up~\eqref{eq:nr_speedup} versus $R$ for the unit-square
experiments.  Each curve corresponds to one $M$, equivalently
$N_s=M+1$ distinct Laplace points.  The totals include the offline costs
specified in~\eqref{eq:nr_hf_total}--\eqref{eq:nr_mor_total}.}
\label{fig:nr_square_speed}
\end{figure*}

\clearpage
\begin{imatimingtable}
\centering
\begingroup
\normalsize
\setlength{\tabcolsep}{4.2pt}
\renewcommand{\arraystretch}{1.15}
\begin{tabular*}{\textwidth}{@{\extracolsep{\fill}}lrrr@{}}
\hline
Configuration & $t_{\rm assm}$ & $t_{\rm HF}^{\rm ad}$ & $t_{\rm HF}$ \\
\hline
(a): $f(x,t)=\lvert t-1/2\rvert^{0.55},\quad u_0=0$ & 0.33 & 1083 & 1083 \\
(b): $f=0,\quad \text{projected }u_0=1$ & 0.24 & 1071 & 1071 \\
\hline
\end{tabular*}

\medskip
\begin{tabular*}{\textwidth}{@{\extracolsep{\fill}}rrrrrrrrrr@{}}
\hline
$M$ & $R$ & $t_{\rm assm}$ & $t_{\rm Lap}$ & $t_{\rm RB}$ &
$t_{\rm red}$ & $t_{\rm MOR}^{\rm ad}$ & $t_{\rm rec}$ & $t_{\rm MOR}$ &
$S_{\rm tot}$ \\
\hline
\multicolumn{10}{c}{(a): $f(x,t)=\lvert t-1/2\rvert^{0.55},\quad u_0=0$} \\
\hline
25  & 17 & 0.33 & 1.39 & 0.017 & 0.007 & 13.26 & 0.014 & 15.02 & 72.13 \\
50  & 30 & 0.33 & 2.69 & 0.025 & 0.003 & 13.95 & 0.021 & 17.02 & 63.66 \\
75  & 30 & 0.33 & 3.96 & 0.032 & 0.003 & 13.42 & 0.021 & 17.77 & 60.97 \\
100 & 30 & 0.33 & 5.18 & 0.041 & 0.003 & 13.40 & 0.026 & 18.98 & 57.07 \\
\hline
\multicolumn{10}{c}{(b): $f=0,\quad \text{projected }u_0=1$} \\
\hline
25  & 17 & 0.24 & 1.25 & 0.017 & 0.002 & 12.75 & 0.024 & 14.27 & 75.08 \\
50  & 30 & 0.24 & 2.44 & 0.025 & 0.003 & 13.30 & 0.021 & 16.02 & 66.87 \\
75  & 30 & 0.24 & 3.64 & 0.032 & 0.003 & 13.25 & 0.021 & 17.19 & 62.35 \\
100 & 30 & 0.24 & 4.91 & 0.038 & 0.003 & 13.26 & 0.021 & 18.48 & 57.99 \\
\hline
\end{tabular*}
\endgroup
\par\medskip
\caption{Unit-square configurations: wall-clock time components and totals
for the adaptive computations at the listed reduced dimensions.
All times are in seconds.}
\label{tab:nr_square_timings}
\end{imatimingtable}

\subsection{Results in the Refined L-Shaped Domain}
\label{sec:nr_lshape}
\suppressfloats[t]

In the L-shaped configuration, we compute the solution to the heat equation in
\[
 \Omega_L=(-1,1)^2\setminus\bigl([0,1]\times[-1,0]\bigr).
\]
We use the following set-up.
\begin{itemize}
\item[(i)] \textbf{FE Discretization.} We use continuous piecewise affine
finite elements on a triangulation of $\Omega_L$ geometrically graded
towards the re-entrant corner. The triangulation comprises $20\,344$
triangles, and the resulting space $V_h$ has dimension $N_h=9\,984$.
Figure~\ref{fig:nr_lshape_mesh} shows the mesh and an enlargement near
the re-entrant corner.
\item[(ii)] \textbf{Construction of the Reduced Space.}  We replace the
assembled nonseparable load by an adaptively constructed separated
representation and reuse it for every $M$ and $R$.  We use the common values
of $M$ specified in Section~\ref{sec:nr_problem_setup}.
\item[(iii)] \textbf{Problem Data.}  We prescribe $u_0=0$ and consider the four
shifted heat kernels in~\eqref{eq:nr_heat_kernel_rhs} below.
\end{itemize}

\begin{figure}[H]
\centering
\includegraphics[width=0.98\linewidth]{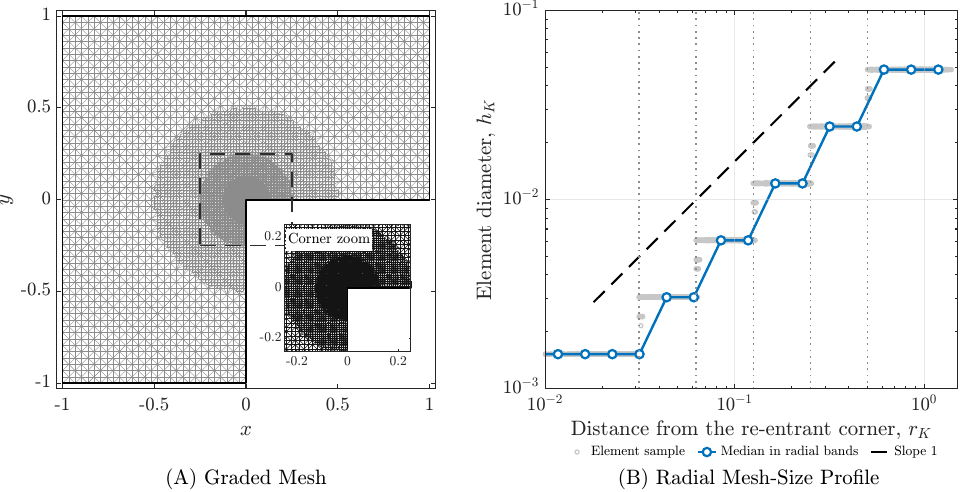}
\caption{Spatially graded mesh for the L-shaped domain with
$N_h=9\,984$.  The complete mesh and an enlargement of the re-entrant corner
are shown on the left.  On the right, $h_K=\operatorname{diam}(K)$ is plotted
against the distance $r_K$ of the element centroid from the re-entrant corner.
Blue circles give the median element diameter within logarithmically spaced
radial bands around the corner. Gray markers show a sample of individual elements.
The vertical dotted lines mark the refinement radii.}
\label{fig:nr_lshape_mesh}
\end{figure}

We consider the nonseparable source
\begin{equation}\label{eq:nr_heat_kernel_rhs}
 f(x,t)=\sum_{q=1}^4
 \frac{A_q}{t+\ell_q}
 e^{-\frac{\lvert x-c_q\rvert^2}
 {4\kappa_q(t+\ell_q)}},
\end{equation}
where $A_q$ incorporates the source weight and the kernel normalization
$1/(4\pi\kappa_q)$. The parameters are listed in
Table~\ref{tab:nr_heat_parameters}. Observe that
the second center lies in the removed quadrant, so only its Gaussian tail
acts on $\Omega_L$.

\begin{table*}[!t]
\centering
\normalsize
\renewcommand{\arraystretch}{1.15}
\begin{tabular*}{0.78\textwidth}{@{\extracolsep{\fill}}ccccc@{}}
\hline
$q$ & $c_q$ & $A_q$ & $\ell_q$ & $\kappa_q$ \\
\hline
1 & $(-0.50,\,-0.50)$ & $1.0/(4\pi)$ & $0.005$ & $1$ \\
2 & $(0.50,\,-0.50)$ & $0.8/(4\pi)$ & $0.010$ & $1$ \\
3 & $(-0.50,\,0.50)$ & $1.1/(4\pi)$ & $0.020$ & $1$ \\
4 & $(-0.15,\,-0.15)$ & $0.9/(4\pi)$ & $0.040$ & $1$ \\
\hline
\end{tabular*}
\par\medskip
\caption{Parameters of the four shifted heat kernels in
\eqref{eq:nr_heat_kernel_rhs}.}
\label{tab:nr_heat_parameters}
\end{table*}

We construct a separable approximation of the assembled load by
combining adaptive cubic Hermite interpolation with weighted POD of the load
and its time derivative. The resulting approximation has rank $Q=14$, with
maximum sampled relative errors of $1.90\times10^{-5}$ in the load and
$4.55\times10^{-5}$ in its time derivative, measured in the discrete dual
norm. We use the same approximation in both the high-fidelity and reduced
computations.

\subsubsection{Rank-Dependent Adaptive Convergence}

Figure~\ref{fig:nr_lshape_ranks} presents the complete uniform and adaptive
histories for $M=100$ and $R\in\{1,\,5,\,10,\,20,\,30,\,40\}$. The residual estimator decreases
under time refinement, while the error~\eqref{eq:nr_adaptive_X_error}
eventually levels off. Increasing $R$ lowers the error attained at this plateau.
Thus, further
time refinement in a fixed reduced space does not remove the dominant
model-reduction error. At $R=40$, the final uniform and adaptive
errors are $3.92\times10^{-6}$ and $3.85\times10^{-6}$, respectively.

\begin{figure*}[!t]
\centering
\begin{imasubfigure}[t]{0.485\linewidth}
\centering\vspace{0pt}
\includegraphics[width=\textwidth]{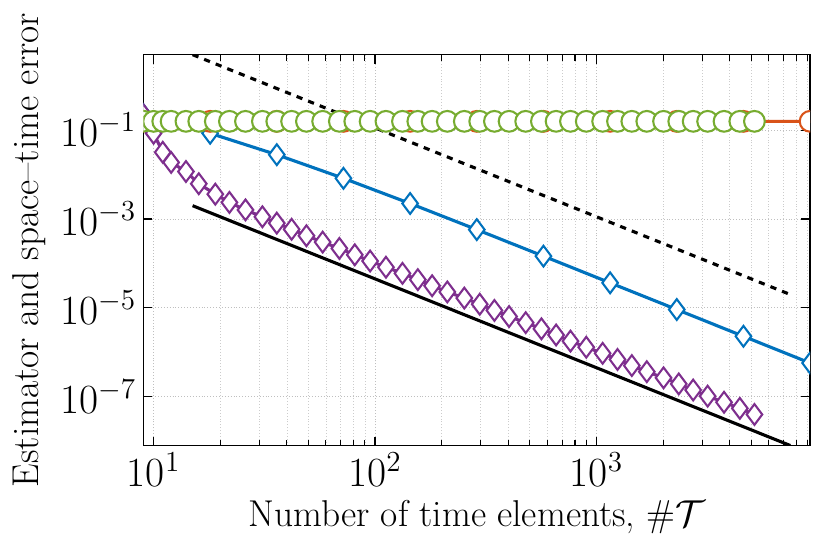}
\imasubcaption{$R=1$.}
\end{imasubfigure}
\hfill
\begin{imasubfigure}[t]{0.485\linewidth}
\centering\vspace{0pt}
\includegraphics[width=\textwidth]{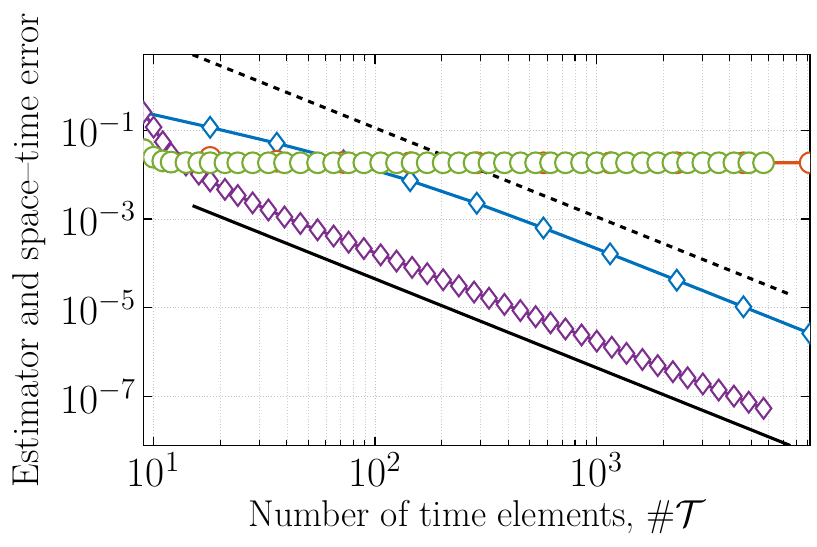}
\imasubcaption{$R=5$.}
\end{imasubfigure}
\par\smallskip
\begin{imasubfigure}[t]{0.485\linewidth}
\centering\vspace{0pt}
\includegraphics[width=\textwidth]{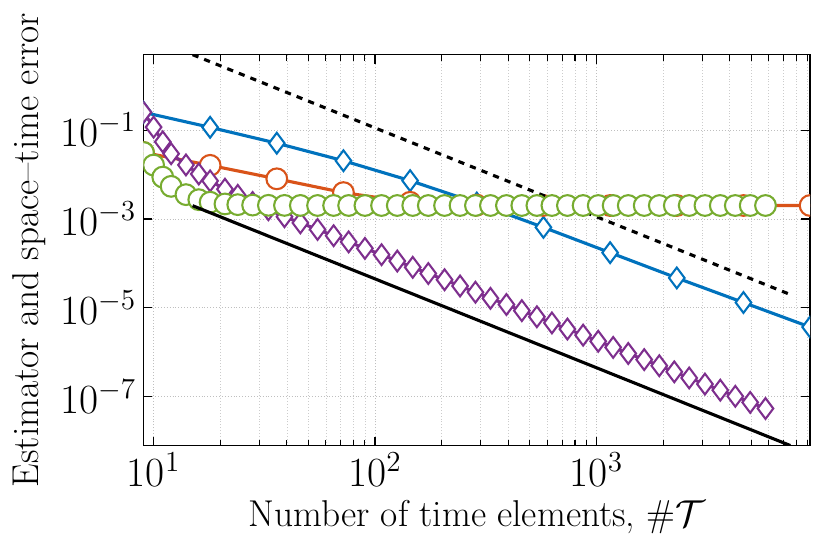}
\imasubcaption{$R=10$.}
\end{imasubfigure}
\hfill
\begin{imasubfigure}[t]{0.485\linewidth}
\centering\vspace{0pt}
\includegraphics[width=\textwidth]{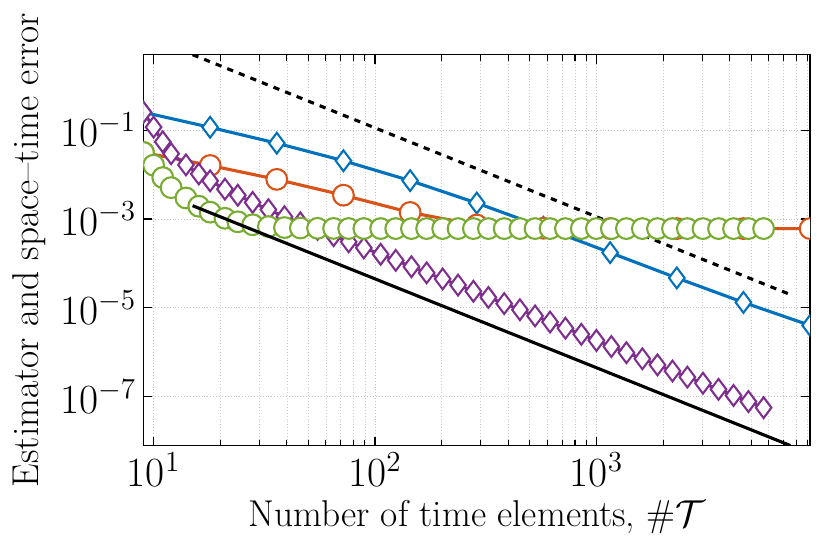}
\imasubcaption{$R=20$.}
\end{imasubfigure}
\par\smallskip
\begin{imasubfigure}[t]{0.485\linewidth}
\centering\vspace{0pt}
\includegraphics[width=\textwidth]{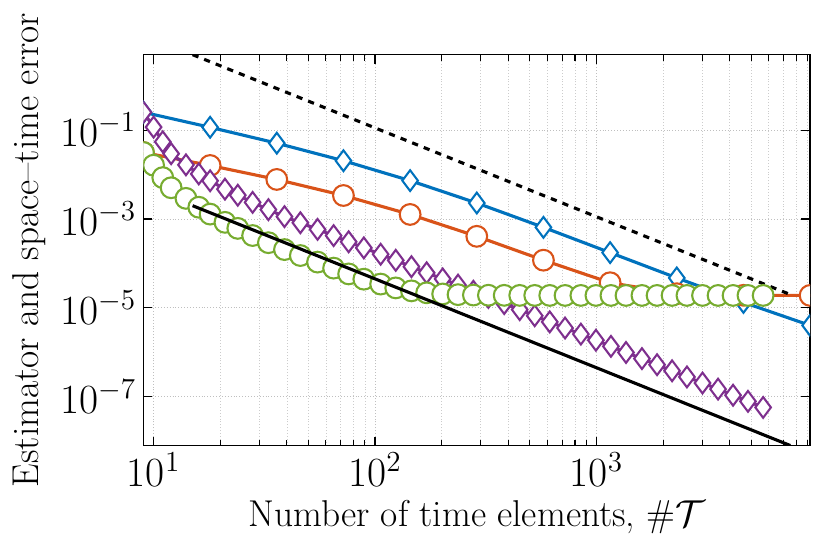}
\end{imasubfigure}
\hfill
\begin{imasubfigure}[t]{0.485\linewidth}
\centering\vspace{0pt}
\includegraphics[width=\textwidth]{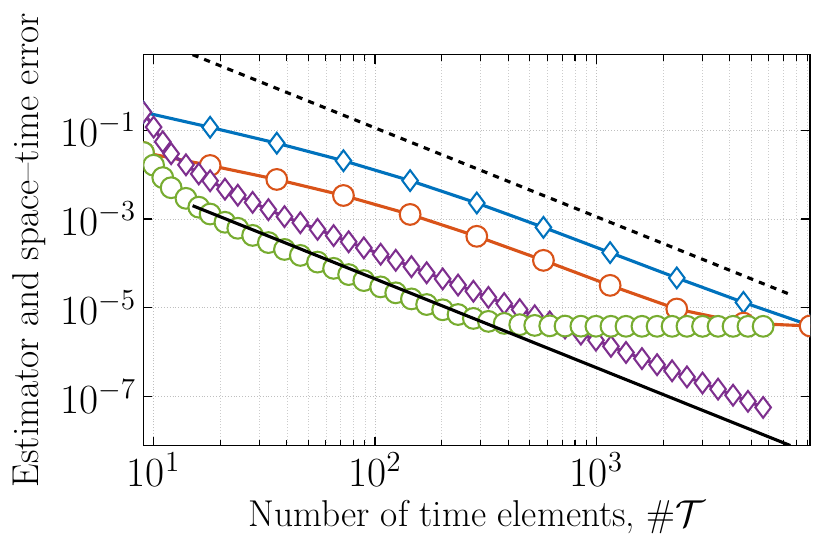}
\end{imasubfigure}
\par
\includegraphics[width=0.80\linewidth]{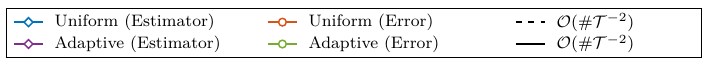}
\par
\begin{imasubfigure}[t]{0.485\linewidth}
\imasubcaption{$R=30$.}
\end{imasubfigure}\hfill
\begin{imasubfigure}[t]{0.485\linewidth}
\imasubcaption{$R=40$.}
\end{imasubfigure}
\caption{L-shaped configuration with the separated heat-kernel source and $u_0=0$:
uniform and adaptive convergence for $M=100$ and $R\in\{1,\,5,\,10,\,20,\,30,\,40\}$.
Every panel displays the residual estimator and the absolute space--time error over the
complete refinement history. Both reference powers are $\#\TT^{-2}$.
Both axes are logarithmic.}
\label{fig:nr_lshape_ranks}
\end{figure*}

\subsubsection{Laplace Sampling and Reduced Dimension}

Figure~\ref{fig:nr_lshape_compression} portrays the decay of the normalized
singular values and the convergence of the fixed-mesh space--time error.  For $M=25$,
$50$, $75$, and $100$, the numerical ranks of the combined solution/derivative
snapshot matrices are $38$, $76$, $94$, and $109$, respectively.  At these
maximum available dimensions, the absolute fixed-mesh space--time errors are
$4.16\times10^{-6}$, $8.61\times10^{-8}$,
$9.62\times10^{-9}$, and $7.99\times10^{-10}$.  As in the square problems,
these values improve as both $M$ and the available rank increase.  They do
not isolate the quadrature error estimated in
Lemma~\ref{lmm:quadrature_error} and Theorem~\ref{thm:fully_discrete_error}.
As in configuration~(b), the reduced Galerkin solution does not minimize the
measured space--time error.  Increasing $R$ therefore does not guarantee a
decrease in $E_{M,R}$ at every rank.

\begin{figure*}[!t]
\centering
\includegraphics[width=\linewidth]{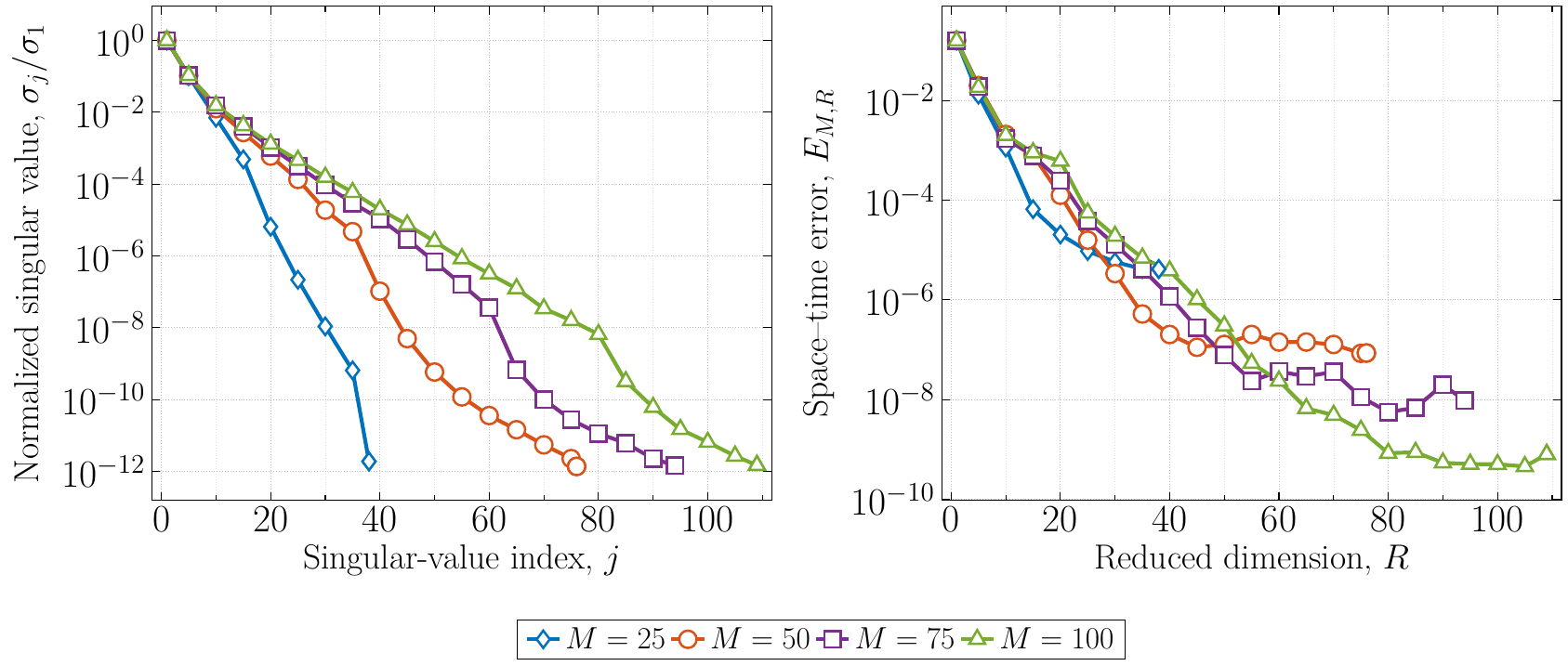}
\par\smallskip
\makebox[0.44\linewidth]{\small (A) Laplace-Snapshot Spectrum}\hfill
\makebox[0.44\linewidth]{\small (B) Error Versus Reduced Dimension}
\caption{L-shaped configuration with the separated heat-kernel source and
$u_0=0$: normalized singular values of the weighted, norm-transformed Laplace
solution/derivative snapshot matrices with $M\in\{25,\,50,\,75,\,100\}$ (left)
and the absolute fixed-mesh space--time error
versus $R$ (right).  Both vertical axes are logarithmic.}
\label{fig:nr_lshape_compression}
\end{figure*}

\subsubsection{Speed-Up}

Figure~\ref{fig:nr_lshape_speed} portrays the speed-up, and
Table~\ref{tab:nr_lshape_timings} gives the wall-clock time components and
totals.  The adaptive source construction takes $11.76$~s.  We perform it
once and reuse the separated source throughout the $(M,R)$ sweep, including
this cost once in each of $t_{\rm HF}$ and $t_{\rm MOR}$ as defined in
\eqref{eq:nr_hf_total}--\eqref{eq:nr_mor_total}.  At the reduced
dimensions listed in Table~\ref{tab:nr_lshape_timings}, the speed-up ranges from
$28.62$ to $31.38$.

\begin{figure*}[!t]
\centering
\includegraphics[width=0.55\linewidth]{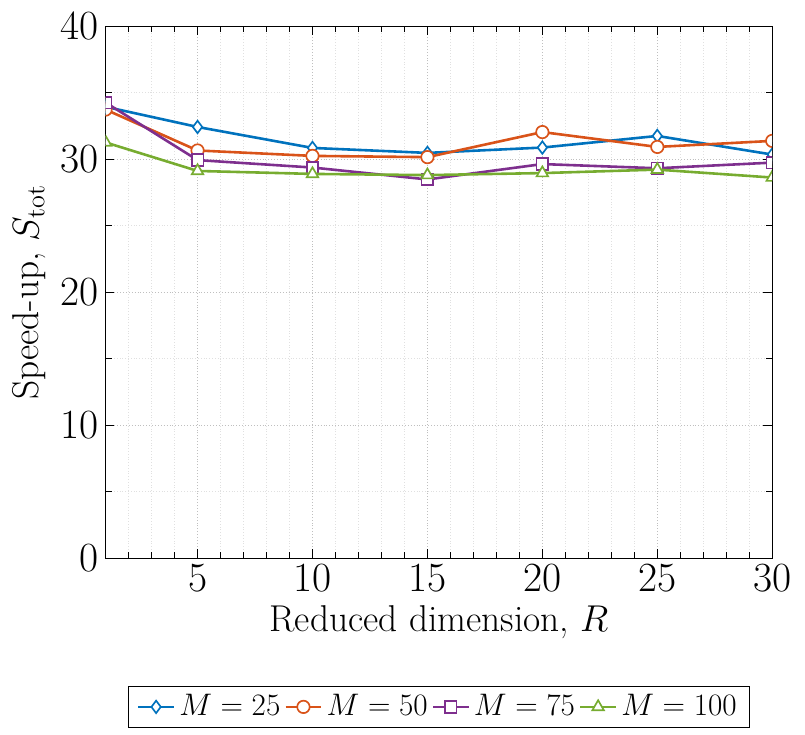}
\caption{L-shaped configuration with the separated heat-kernel source and
$u_0=0$: speed-up versus $R$ for
$M\in\{25,\,50,\,75,\,100\}$.  The totals include one adaptive source construction
and the offline costs specified in~\eqref{eq:nr_hf_total}--\eqref{eq:nr_mor_total}.}
\label{fig:nr_lshape_speed}
\end{figure*}

\begin{imatimingtable}
\centering
\begingroup
\normalsize
\setlength{\tabcolsep}{4.2pt}
\renewcommand{\arraystretch}{1.15}
\begin{tabular*}{\textwidth}{@{\extracolsep{\fill}}lrrr@{}}
\hline
Configuration & $t_{\rm assm}$ & $t_{\rm HF}^{\rm ad}$ & $t_{\rm HF}$ \\
\hline
Separated heat-kernel source, $u_0=0$ & 12.05 & 1747.15 & 1759.20 \\
\hline
\end{tabular*}

\medskip
\begin{tabular*}{\textwidth}{@{\extracolsep{\fill}}rrrrrrrrrr@{}}
\hline
$M$ & $R$ & $t_{\rm assm}$ & $t_{\rm Lap}$ & $t_{\rm RB}$ & $t_{\rm red}$ &
$t_{\rm MOR}^{\rm ad}$ & $t_{\rm rec}$ & $t_{\rm MOR}$ & $S_{\rm tot}$ \\
\hline
25  & 30 & 12.05 & 1.64 & 0.031 & 0.004 & 44.21 & 0.024 & 57.96 & 30.35 \\
50  & 30 & 12.05 & 3.09 & 0.061 & 0.003 & 40.84 & 0.024 & 56.07 & 31.38 \\
75  & 30 & 12.05 & 4.18 & 0.070 & 0.004 & 42.82 & 0.025 & 59.14 & 29.74 \\
100 & 30 & 12.05 & 6.15 & 0.113 & 0.004 & 43.11 & 0.030 & 61.46 & 28.62 \\
\hline
\end{tabular*}
\endgroup
\par\medskip
\caption{L-shaped configuration: wall-clock time components and totals
for the adaptive computations at the listed reduced dimensions.
All times are in seconds.}
\label{tab:nr_lshape_timings}
\end{imatimingtable}
\clearpage

\subsection{Summary of Numerical Results}
\label{sec:nr_discussion}

The three configurations illustrate the effects of time refinement, reduced
dimension, and Laplace sampling, and the associated computational costs.
\begin{itemize}
\item \textbf{Convergence under time refinement.}
Figures~\ref{fig:nr_square_abs_hf_mesh} and
\ref{fig:nr_square_ic_hf_mesh} show the observed asymptotic estimator order
$\#\TT^{-2}$ in the final adaptive refinements of both unit-square
configurations.  The adaptive meshes concentrate around the interior temporal
singularity in configuration~(a) and near the initial transient in
configuration~(b), while retaining larger time steps elsewhere.
Figures~\ref{fig:nr_square_abs_ranks}, \ref{fig:nr_square_ic_ranks}, and
\ref{fig:nr_lshape_ranks} show why the estimator and the solution error must
be considered separately.  Once model-reduction error dominates, further
time refinement decreases the estimator without a comparable improvement
in the reduced solution.

\item \textbf{Accuracy of the reduced solution.}
Figures~\ref{fig:nr_square_abs_ranks},
\ref{fig:nr_square_ic_ranks}, and
\ref{fig:nr_lshape_ranks} show that increasing $R$ from $5$
to $30$ lowers the final adaptive error by several orders of magnitude in
each configuration.  Figures~\ref{fig:nr_square_abs_compression},
\ref{fig:nr_square_ic_compression}, and \ref{fig:nr_lshape_compression}
display selected ranks from the computed integer-rank sweeps and show that
larger $M$ also permits larger numerical ranks and lower errors at
those ranks.
The L-shaped configuration further
shows how a nonseparable load can be incorporated through a separated
representation reused throughout the reduced computations.

\item \textbf{Speed-up.}  Figures~\ref{fig:nr_square_speed} and
\ref{fig:nr_lshape_speed} show speed-ups between $28.62$ and $75.08$ at the
largest tabulated ranks.  The reduction in wall-clock time persists with
assembly, source construction, Laplace solves, reduced-space construction,
and reconstruction included in~\eqref{eq:nr_hf_total}--\eqref{eq:nr_speedup}.
The timing tables show that the adaptive time-stepping loops account for the
largest measured costs in these experiments.  Reducing the dimension of the
systems solved in those loops therefore gives substantial savings despite
the additional offline computations, as anticipated in
Section~\ref{sec:costs}.
\end{itemize}

\FloatBarrier
\endgroup
\section{Concluding Remarks}
\label{sec:concluding_remarks}

In this work, we have combined the LT-MOR method with optimal-adaptive Radau
IIA time stepping to obtain a fully discrete approximation of parabolic
problems. We construct the reduced space from Laplace-domain samples of
both the solution and its time derivative. Our analysis accounts for
reduced-basis compression, Laplace sampling, and temporal discretization in
a single space--time error estimate, with a root-exponential compression
rate independent of the extremal eigenvalues of the spatially discrete
operator. The timing tables report speed-ups of approximately $29$ to $75$
over adaptive Radau IIA in the full finite element space, including offline
construction and reconstruction. For example, configuration~(a) with
$M=50$ and $R=30$ attains a final absolute space--time error of
$1.94\times10^{-9}$ against the high-fidelity reference with a speed-up of
approximately $64$.

For parameter-dependent parabolic problems, the same approach
would involve sampling the transformed problem with respect to both the
Laplace variable and the physical parameters. The resulting reduced space
could then be reused for different parameter values, with the time mesh
adapted separately to each evolution.

Future work will address the construction and analysis of a fully adaptive
method. A central step is to derive a posteriori error estimators for the
elliptic problems solved in the Laplace domain, allowing the spatial mesh
to be refined during snapshot computation. Together with indicators for
Laplace sampling and reduced-basis compression, and with the temporal
residual estimator, these estimates would guide spatial and temporal
refinement, the selection of Laplace samples, and reduced-space enrichment
according to their respective contributions to the error.

\appendix
\renewcommand*{\theHsection}{appendix.\Alph{section}}
\renewcommand*{\theHsubsection}{\theHsection.\arabic{subsection}}
\renewcommand*{\theHequation}{\theHsection.\arabic{equation}}
\renewcommand*{\theHtheorem}{\theHsection.\arabic{theorem}}
\section{Sinc-Type Methods}\label{appendix:sinc_methods}
In the following, we collect results concerning
the approximation properties of sinc methods on curves.
For a given $\vartheta>0$, we set
 \begin{equation*}
     \text{Sinc}(k,\vartheta)(x)
     \coloneqq
     \frac{\sin(\pi(x-k\vartheta)/\vartheta)}{\pi(x-k \vartheta)/\vartheta},
     \quad
     k \in \Z,
     \quad
     x \in \R.
 \end{equation*}
The value at $x=k\vartheta$ is defined by continuity, so that
$\operatorname{Sinc}(k,\vartheta)(k\vartheta)=1$.

\subsection{Sinc Interpolation}

The following is the corresponding extension of \cite[Theorem 4.2.2]{stenger2012numerical} from
$L^\infty(\mathbb{R},X)$ to $L^2(\mathbb{R},X)$,
where $X$ is a Hilbert space.

\begin{proposition}\label{prop:error_L2_sinc}
Assume that $F \in \mathcal{N}_2(\mathcal{D}_d;X)$. Then it holds that
\begin{align*}
    \Biggnorm{F-(\phi')^{1/2}\sum_{k \in \Z}\frac{F(z_k)}{\phi'(z_k)^{1/2}}\normalfont\text{Sinc}(k,\vartheta) \circ \phi }{L^2(\R,X)} \lesssim \frac{\norm{F}{\mathcal{N}_2(\mathcal{D}_d;X)}}{|\sinh(\pi d/\vartheta)|}.
\end{align*}
\end{proposition}
\begin{proof}
    Let $\psi(z):= \phi^{-1}(z) = \sinh(z)$. We first notice that the zeros of $\psi'=\cosh(z)$ are located at $z=\imath(k+\frac12)\pi$. This means that it does not have any zeros in the strip $\widehat{\mathcal{D}}_d$ for $d<\frac{\pi}{2}$. Therefore, we have that the principal branch of the complex square root of $\psi'$ denoted by $(\psi')^{1/2}$ is analytic in $\widehat{\mathcal{D}}_d$. As $F \in \mathcal{N}_2(\mathcal{D}_d;X)$, we get that $F\circ \psi (\psi')^{1/2} \in \mathcal{N}_2(\widehat{\mathcal{D}}_d;X).$

    The scalar estimate extends to Hilbert-space-valued functions with the
    same constant. Indeed, set
    $G:=F\circ\psi\,(\psi')^{1/2}$, let
    $\{e_n\}_{n\geq1}$ be an orthonormal basis of $X$, and apply the scalar
    result to the functions
    $z\mapsto \bigl(G(z),e_n\bigr)_X$.
    Summing the resulting squared estimates and using Parseval's identity
    gives the assertion for every finite-dimensional orthogonal projection
    of $G$. Passing to the limit proves the result for $G$, with a constant
    independent of the dimension of $X$.

    An application of \cite[Theorem 3.1.3 (b)]{stenger2012numerical} yields
    \begin{align*}
        \Bignorm{F\circ \psi (\psi')^{1/2}&-\sum_{k \in \Z}F(\psi(k\vartheta)) \psi'(k\vartheta)^{1/2}\normalfont\text{Sinc}(k,\vartheta)}{L^2(\R,X)} \\
        &\lesssim \frac{\norm{F\circ \psi (\psi')^{1/2}}{\mathcal{N}_2(\widehat{\mathcal{D}}_d;X)}}{|\sinh(\pi d/\vartheta)|}=\frac{\norm{F}{\mathcal{N}_2(\mathcal{D}_d;X)}}{|\sinh(\pi d/\vartheta)|}.
    \end{align*}
    A variable transformation yields
    \begin{align*}
        \Bignorm{F\circ \psi (\psi')^{1/2}&-\sum_{k \in \Z}F(\psi(k\vartheta)) \psi'(k\vartheta)^{1/2}\normalfont\text{Sinc}(k,\vartheta)}{L^2(\R,X)}\\
        &=  \Biggnorm{F-(\phi')^{1/2}\sum_{k \in \Z}\frac{F(z_k)}{\phi'(z_k)^{1/2}}\normalfont\text{Sinc}(k,\vartheta) \circ \phi }{L^2(\R,X)},
    \end{align*}
    thus concludeing the proof.
\end{proof}

\begin{theorem}\label{thm:error_L2_sinc}
Assume that $F \in \mathcal{N}_2(\mathcal{D}_d;X)$ for some $d \in (0,\pi/2)$ and furthermore that there exist $\alpha,C_{\rm dec}>0$ and $\nu>\frac12$ such that
$\norm{F(x)}{X}\leq\frac{C_{\rm dec}}{(\alpha^2+x^2)^{\nu/2}}$, for $x \in \R$.
For each $K \in \mathbb{N}$, we set
$\vartheta = \left( \frac{\pi d}{(\nu-\frac12) K} \right)^\frac{1}{2}$.
Then it holds that
\begin{align*}
   \Biggnorm{ F
        -
        (\phi')^{1/2}\sum_{k = -K}^{K}
        &
        \frac{F(z_k)}{\phi'(z_k)^{1/2}}
        \normalfont\text{Sinc}(k,\vartheta) \circ \phi}{L^2(\mathbb{R};X)} \\
    &
    \lesssim
    \left(
        \norm{F }{\mathcal{N}_2(\mathcal{D}_d;X)}
        +
        \frac{ C_{\rm dec} }{ d^{\frac{1}{4}} (\nu-\frac12)^{\frac34} \min\{\alpha^\nu,1\}}
        K^{\frac{1}{4}}
    \right)
    e^{
        -\sqrt{\pi d (\nu-\frac12) K}
    },
\end{align*}
where the hidden constant is independent of $K$, $\alpha$,
$C_{\rm dec}$, and the dimension of $X$, but may depend on $d$ and $\nu$.
\end{theorem}

\begin{proof}
For any $\vartheta>0$
\begin{equation}\label{eq:error_decomp_inter}
    \Biggnorm{ F
        -
        (\phi')^{1/2}\sum_{k = -K}^{K}
        \frac{F(z_k)}{\phi'(z_k)^{1/2}}
        \normalfont\text{Sinc}(k,\vartheta) \circ \phi}{L^2(\mathbb{R};X)}
    \leq
    A + B,
\end{equation}
where
\begin{equation*}
\begin{aligned}
    A
    &\coloneqq
    \Biggnorm{F-(\phi')^{1/2}\sum_{k \in \Z}\frac{F(z_k)}{\phi'(z_k)^{1/2}}\normalfont\text{Sinc}(k,\vartheta) \circ \phi }{L^2(\R;X)},\\
    B
    &\coloneqq
        \Biggnorm{(\phi')^{1/2}\sum_{|k|>K}
        \frac{F(z_k)}{\phi'(z_k)^{1/2}}
        \normalfont\text{Sinc}(k,\vartheta) \circ \phi}{L^2(\mathbb{R};X)}.
\end{aligned}
\end{equation*}
Observe that
\begin{equation*}
    B^2
    \leq
    \sum_{\seminorm{m}{}>K}
    \sum_{\seminorm{n}{}>K}
    \Biggnorm{\frac{F(z_m)}{\phi'(z_m)^{1/2}}}{X} \Biggnorm{\frac{F(z_n)}{\phi'(z_n)^{1/2}}}{X}
    \seminorm{I_{m,n}}{},
\end{equation*}
where
\begin{equation*}
\begin{aligned}
    I_{m,n}
    &
    \coloneqq
    \int_{\mathbb{R}}
    \phi'(\tau)
    \normalfont\text{Sinc}(m,\vartheta) \circ \phi(\tau)
      \normalfont\text{Sinc}(n,\vartheta) \circ \phi(\tau)
    \text{d} \tau
    \\
    &
    =
    \int_{\mathbb{R}}
    \normalfont\text{Sinc}(m,\vartheta)(\tau)
    \normalfont\text{Sinc}(n,\vartheta)(\tau)
    \text{d} \tau.
\end{aligned}
\end{equation*}
The estimate~\cite[Eq. (3.1.36)]{stenger2012numerical} reveals that
$\seminorm{I_{m,n}}{} \leq \vartheta$.
For $\vartheta>0$, and with $z_k=\sinh(\vartheta k)$ as in \eqref{eq:sinc_points}, one has that
\begin{equation*}
\begin{aligned}
    B^2
    &
    \leq
    {\vartheta}
    \sum_{\seminorm{m}{}>K}
    \sum_{\seminorm{n}{}>K}
    \Biggnorm{\frac{F(z_m)}{\phi'(z_m)^{1/2}}}{X} \Biggnorm{\frac{F(z_n)}{\phi'(z_n)^{1/2}}}{X}
    \\
    &\lesssim C_{\rm dec}^2
    {\vartheta}
    \sum_{m>K}
    \frac{
        (1+z_m^2)^{1/4}
    }{
       (\alpha^2+z_m^2)^{\nu/2}
    }
    \sum_{n>K}
     \frac{
        (1+z_n^2)^{1/4}
    }{
      (\alpha^2+z_n^2)^{\nu/2}
    }
    \\
    &\lesssim
    \frac{\vartheta C_{\rm dec}^2}{\min\{\alpha^{2\nu},1\}}
    \sum_{m>K}
    \cosh(\vartheta m)^{-(\nu-\frac12)}
    \sum_{n>K}
    \cosh(\vartheta n)^{-(\nu-\frac12)}
    \\
    &\lesssim
    \frac{\vartheta C_{\rm dec}^2}{\min\{\alpha^{2\nu},1\}}
    \sum_{m>K}
    e^{-(\nu-\frac12)m \vartheta}
    \sum_{n>K}
    e^{-(\nu-\frac12)n \vartheta}
    \\
    &\lesssim
    \frac{ C_{\rm dec}^2}{(\nu-\frac12)^2\vartheta \min\{\alpha^{2\nu},1\}}
    e^{-2(\nu-\frac12)K\vartheta}.
\end{aligned}
\end{equation*}
Proposition \ref{prop:error_L2_sinc}
and \eqref{eq:error_decomp_inter} together with $\vartheta = \left( \frac{\pi d}{(\nu-\frac12) K} \right)^\frac{1}{2}$ yield the final result.
\end{proof}

\subsection{Sinc Quadrature}
We recall approximation properties of the sinc quadrature rule.

\begin{proposition}[{\cite[Theorem 4.2.2, item (b)]{stenger2012numerical}}]
\label{prop:exp_conv_sinc_quad}
Let $F \in \mathcal{N}_1(\mathcal{D}_d;\mathbb{C})$.
Then, for $\vartheta>0$ and $M \in \mathbb{N}$,
\begin{equation*}
	\left\lvert
		\int_{\R}
		F(x)
		\normalfont\text{d}x
		-
        \vartheta
		\sum_{k=-\infty}^{\infty}
		\cosh(k \vartheta)
		F(\sinh(k \vartheta))
	\right \rvert
	\leq
	\frac{e^{-\frac{\pi d}{\vartheta}}}{\seminorm{\sinh(\pi d/\vartheta)}{}}
		\norm{F }{\mathcal{N}_1(\mathcal{D}_d;\mathbb{C})}.
\end{equation*}
\end{proposition}

\begin{theorem}\label{thm:exponential_convergence_sinc}
Assume that $F \in \mathcal{N}_1(\mathcal{D}_d;\mathbb C)$ for some $d \in (0,\pi/2)$ and furthermore that there exist $\alpha,\beta>0$ and $\nu>1/2$ such that $\seminorm{F(x)}{}\leq\frac{\beta^2}{(\alpha^2+x^2)^\nu}$, for $x \in \R$.
Then, for $\vartheta = \left(\frac{2\pi d}{(2\nu-1)M}\right)^\frac{1}{2}$, it holds that
\begin{equation}
\begin{aligned}
	\left\lvert
		\int_{\R}
		F(x)
		\normalfont\text{d}x
		-
        \vartheta
		\sum_{k=-M}^{M}
		\cosh(k \vartheta)
		F(\sinh(k \vartheta))
	\right \rvert
	\leq
    &
	\Bigg(
        \frac{2^{2\nu}\beta^2}{(2\nu-1)\min\{\alpha^{2\nu},1\}}
    \\
    &
        +
        \frac{2}{1-e^{-\sqrt{2\pi d(2\nu-1)}}}
	        \norm{F }{\mathcal{N}_1(\mathcal{D}_d;\mathbb C)}
    \Bigg)
    e^{
        -\sqrt{2\pi d(2\nu-1) M}
    }.
\end{aligned}
\end{equation}
\end{theorem}

\begin{proof}
Firstly, we have that
\begin{equation}\label{eq:error_quad}
	\left\lvert
		\int_{\R}
		F(z)
		\normalfont\text{d}z
		-
		\vartheta
		\sum_{k=-M}^{M}
		\cosh(k \vartheta)
		F(z_k)
	\right \rvert
    \leq
    A+B,
\end{equation}
where
\begin{equation*}
    A
    \coloneqq
	\left\lvert
		\int_{\R}
		F(z)
		\normalfont\text{d}z
		-
		\vartheta
		\sum_{k=-\infty}^{\infty}
		\cosh(k \vartheta)
		F(z_k)
	\right \rvert
    \quad
    \text{and}
    \quad
    B
    \coloneqq
    \vartheta
    \sum_{\seminorm{k}{}>M}
    \seminorm{\cosh(k \vartheta)}{}
    \seminorm{F(z_k)}{}.
\end{equation*}
Observe that
\begin{align*}
    B
    \leq
    \vartheta
    \beta^2
    \sum_{\seminorm{k}{}>M}
    \frac{\seminorm{\cosh(k \vartheta)}{}}{(\alpha^2+\sinh(k \vartheta)^2)^\nu}
    & \leq
    \frac{\vartheta \beta^2}{\min\{\alpha^{2\nu},1\}}
    \sum_{\seminorm{k}{}>M}
    \frac{1}{\seminorm{\cosh(k \vartheta)}{}^{2\nu-1}}
    \\
    &\leq
    \frac{2^{2\nu}\vartheta \beta^2}{\min\{\alpha^{2\nu},1\}}
    \sum_{k>M}
    e^{-(2\nu-1)k\vartheta}
    \\
    & \leq
    \frac{2^{2\nu}\beta^2}{(2\nu-1)\min\{\alpha^{2\nu},1\}}
    e^{-(2\nu-1)M\vartheta}.
\end{align*}
Recalling Proposition \ref{prop:exp_conv_sinc_quad} and
\eqref{eq:error_quad}, we obtain
\begin{equation*}
\begin{aligned}
	\left\lvert
		\int_{\R}
		F(z)
		\normalfont\text{d}z
		-
		\vartheta
		\sum_{k=-M}^{M}
		\cosh(k \vartheta)
		F(z_k)
	\right \rvert
    \leq
    &\frac{2e^{-2\pi d/\vartheta}}{1-e^{-2\pi d/\vartheta}}
	\norm{F }{\mathcal{N}_1(\mathcal{D}_d;\mathbb{C})}
    \\
    &+
    \frac{2^{2\nu}\beta^2}{(2\nu-1)\min\{\alpha^{2\nu},1\}}
    e^{-(2\nu-1)M \vartheta}.
\end{aligned}
\end{equation*}
By setting $\vartheta = \sqrt{\frac{2\pi d}{(2\nu-1)M}}$, we get the final result.
\end{proof}

\subsection{Auxiliary Results}
For $\alpha\geq1$, $\lambda>0$, we define
\begin{equation*}
    \Theta_{\alpha,\lambda}
    \coloneqq
    \int_{\partial\mathcal{D}_d}
    \frac{
        \seminorm{\normalfont\text{d}z}{}
    }{
        \seminorm{\alpha +\imath z +\lambda}{}^2
    }.
\end{equation*}
\begin{lemma}\label{lem:contour_integrals}
Let $0<d<\pi/2$.
\begin{itemize}
    \item[(i)] It holds that
    \begin{equation}\label{eq:theta_integral}
        \Theta_{\alpha,\lambda}
        \lesssim \frac{\lambda^{-1}}{\cos(d)^{2}},
    \end{equation}
    where the implied constant is independent of $\alpha\geq1$, $\lambda>0$, and $d$.
    \item[(ii)]
    We have that
    \begin{equation} \label{eq:sup_dd}
        \sup_{z \in \partial \mathcal{D}_d}
       \frac{\lambda}{\seminorm{\alpha+\imath z+\lambda}{}^2}
       \leq
       \frac{\lambda^{-1}}{\cos(d)^2}.
    \end{equation}
\end{itemize}
\end{lemma}

\begin{proof}
For $\alpha\geq1$ and $\lambda>0$, we have
\[
    \alpha+\lambda>1,\quad
    \alpha+\lambda-1\geq\lambda>0,\quad
    \text{and }
    (\alpha+\lambda)^2-1\geq\lambda^2.
\]
The following estimates therefore apply also at $\alpha=1$.
We first notice that $\partial \mathcal{D}_d$ can be parametrized by
$z=\sinh(x\pm \imath d)$, $x\in\R$.
Recalling that
\begin{equation*}
    \sinh(x \pm \imath d)
    =\sinh(x)\cos(d)\pm\imath\cosh(x)\sin(d),
\end{equation*}
we obtain, on the upper component of $\partial\mathcal D_d$,
\begin{align*}
    \seminorm{\alpha+\imath \sinh(x+\imath d)+\lambda}{}^2
    &=(\alpha+\lambda)^2-2(\alpha+\lambda)\sin(d)\cosh(x)+\cosh(x)^2-\cos(d)^2\\
    &=(\cosh(x)-(\alpha+\lambda)\sin(d))^2+((\alpha+\lambda)^2-1)\cos(d)^2.
\end{align*}
This is a convex quadratic polynomial in $\cosh(x)\geq1$. If
$(\alpha+\lambda)\sin(d)>1$, its minimum is attained at $\cosh(x)=(\alpha+\lambda)\sin(d)$ and hence
\begin{equation*}
    \seminorm{\alpha+\imath \sinh(x+\imath d)+\lambda}{}^2
    \geq ((\alpha+\lambda)^2-1)\cos(d)^2
    \geq \lambda^2\cos(d)^2.
\end{equation*}
If $(\alpha+\lambda)\sin(d)\leq1$, its minimum over $\cosh(x)\geq1$ is attained at
$\cosh(x)=1$, and therefore
\begin{equation*}
    \seminorm{\alpha+\imath \sinh(x+\imath d)+\lambda}{}^2
    \geq (\alpha+\lambda-\sin(d))^2
    \geq \lambda^2.
\end{equation*}
On the lower component, the cross term has the opposite sign and the
corresponding denominator is larger. Combining these observations yields
\eqref{eq:sup_dd}.

For~\eqref{eq:theta_integral}, the same parametrization gives
\begin{align*}
    \Theta_{\alpha,\lambda}
    &=\int_{\R}
        \frac{
            \seminorm{\cosh(x+\imath d)}{}
        }{
            \seminorm{\alpha +\imath \sinh(x+\imath d) +\lambda}{}^2
        }
        \normalfont\text{d}x
      +\int_{\R}
        \frac{
            \seminorm{\cosh(x-\imath d)}{}
        }{
            \seminorm{\alpha +\imath \sinh(x-\imath d) +\lambda}{}^2
        }
        \normalfont\text{d}x
      =:A+B.
\end{align*}
Since
\begin{equation*}
    \seminorm{\cosh(x\pm\imath d)}{}
    =\sqrt{\sinh(x)^2+\cos(d)^2}
    \leq \seminorm{\sinh(x)}{}+1,
\end{equation*}
we obtain, by symmetry,
\begin{align*}
    A
    \leq 2&\int_0^\infty
    \frac{\sinh(x)}
    {(\cosh(x)-(\alpha+\lambda)\sin(d))^2+((\alpha+\lambda)^2-1)\cos(d)^2}
    \normalfont\text{d}x\\
    +2&\int_0^\infty
    \frac{1}
    {(\cosh(x)-(\alpha+\lambda)\sin(d))^2+((\alpha+\lambda)^2-1)\cos(d)^2}
    \normalfont\text{d}x
    =:2A_1+2A_2.
\end{align*}
For $A_1$, the substitution $y=\cosh(x)$ yields
\begin{align*}
    A_1
    &=\int_1^\infty
    \frac{1}
    {(y-(\alpha+\lambda)\sin(d))^2+((\alpha+\lambda)^2-1)\cos(d)^2}
    \normalfont\text{d}y\\
    &\leq
    \int_{-\infty}^\infty
    \frac{1}
    {y^2+((\alpha+\lambda)^2-1)\cos(d)^2}
    \normalfont\text{d}y
    =\frac{\pi}{\sqrt{(\alpha+\lambda)^2-1}\cos(d)}
    \leq\frac{\pi}{\lambda\cos(d)}.
\end{align*}
To estimate $A_2$, set $x_\ast\coloneqq\operatorname{arcosh}(2(\alpha+\lambda))$. On
$[0,x_\ast]$, we use the lower bound
$((\alpha+\lambda)^2-1)\cos(d)^2$ for the denominator and obtain
\begin{align*}
    \int_0^{x_\ast}
    \frac{\normalfont\text{d}x}
    {(\cosh(x)-(\alpha+\lambda)\sin(d))^2+((\alpha+\lambda)^2-1)\cos(d)^2}
    &\leq
    \frac{\operatorname{arcosh}(2(\alpha+\lambda))}
    {((\alpha+\lambda)^2-1)\cos(d)^2}\\
    &\lesssim
    \frac{1}{(\alpha+\lambda-1)\cos(d)^2}\\
    &\leq
    \frac{1}{\lambda\cos(d)^2}.
\end{align*}
For $x\geq x_\ast$, we have $\cosh(x)\geq2(\alpha+\lambda)$ and hence
\begin{equation*}
    \cosh(x)-(\alpha+\lambda)\sin(d)
    \geq \cosh(x)-(\alpha+\lambda)
    \geq \frac12\cosh(x).
\end{equation*}
Consequently,
\begin{align*}
    \int_{x_\ast}^\infty
    \frac{\normalfont\text{d}x}
    {(\cosh x-(\alpha+\lambda)\sin d)^2
      +((\alpha+\lambda)^2-1)\cos^2 d}
    &\leq
    4\int_{x_\ast}^\infty\frac{\normalfont\text{d}x}{\cosh^2 x}\\
    &=4(1-\tanh(x_\ast))
    \leq\frac{4}{\cosh(x_\ast)^2}\\
    &=\frac{1}{(\alpha+\lambda)^2}\\
    &\leq\frac{1}{\lambda}.
\end{align*}
It follows that
\begin{equation*}
    A\lesssim\frac{1}{\lambda\cos(d)^2}.
\end{equation*}
For $B$, the cross term in the denominator is nonnegative, and therefore
\begin{align*}
    B
    &\leq\int_{\R}
    \frac{\sqrt{\sinh(x)^2+\cos(d)^2}}
    {\cosh(x)^2+(\alpha+\lambda)^2-\cos(d)^2}
    \normalfont\text{d}x\\
    \leq 2&\int_0^\infty
    \frac{\sinh(x)}{\cosh(x)^2+(\alpha+\lambda)^2-\cos(d)^2}
    \normalfont\text{d}x
    +2\int_0^\infty
    \frac{1}{\cosh(x)^2+(\alpha+\lambda)^2-\cos(d)^2}
    \normalfont\text{d}x\\
    &=:2B_1+2B_2.
\end{align*}
Using $y=\cosh(x)$, we find
\begin{align*}
    B_1
    &=\int_1^\infty\frac{\normalfont\text{d}y}{y^2+(\alpha+\lambda)^2-\cos(d)^2}
    \leq\frac{\pi}{2\sqrt{(\alpha+\lambda)^2-\cos(d)^2}}
    \leq\frac{\pi}{2\lambda}.
\end{align*}
Moreover, $\cosh(x)^2=1+\sinh(x)^2\geq1+x^2$, and hence
\begin{align*}
    B_2
    &\leq\int_0^\infty\frac{\normalfont\text{d}x}{x^2+(\alpha+\lambda)^2}
    =\frac{\pi}{2(\alpha+\lambda)}
    \leq\frac{\pi}{2\lambda}.
\end{align*}
Thus,
\begin{equation*}
    B\lesssim\frac{1}{\lambda}
    \leq\frac{1}{\lambda\cos(d)^2}.
\end{equation*}
Combining the estimates for $A$ and $B$ proves~\eqref{eq:theta_integral}.
\end{proof}
\section{Temporal Approximation Rates in Reduced Subspaces}
\label{sec:rates}
This appendix makes precise the rate-transfer statement used in the cost
comparison.
Let $I=(0,\tend)$, let $E$ be a finite-dimensional normed space, and let
$0<\tau<\infty$.  For an integer $m>\sigma>0$, set
\begin{equation*}
    I_{m,h}:=
    \bigl\{t\in I:t,t+h,\ldots,t+mh\in I\bigr\}
\end{equation*}
and define the modulus of smoothness
\begin{equation*}
    \omega_m(v,\rho)_{L^\tau(I;E)}
    :=\sup_{|h|\leq\rho}
    \norm{\Delta_h^m v}{L^\tau(I_{m,h};E)},
    \qquad
    \Delta_h^m v(t)
    :=\sum_{j=0}^m(-1)^{m-j}\binom{m}{j}v(t+jh).
\end{equation*}
The vector-valued Besov space $B^\sigma_{\tau,\tau}(I;E)$ consists of the
functions in $L^\tau(I;E)$ for which
\begin{equation}\label{eq:besov_norm_appendix}
    \seminorm{v}{B^\sigma_{\tau,\tau}(I;E)}
    :=
    \left(
        \int_0^{\tend}
        \bigl(\rho^{-\sigma}
        \omega_m(v,\rho)_{L^\tau(I;E)}\bigr)^\tau
        \frac{\normalfont\text{d}\rho}{\rho}
    \right)^{1/\tau}
    <\infty.
\end{equation}
Different choices of $m>\sigma$ give equivalent quasi-norms.  Since $E$ is
finite dimensional, this definition is independent, up to equivalence, of the
chosen norm and may be checked componentwise.
We first collect the two mapping properties needed below.  They are standard
consequences of the difference characterization
\eqref{eq:besov_norm_appendix}. See, e.g.,
\cite[Section~4.5]{devore_nonlinear_1998}.
\begin{lemma}
\label{lem:finite_dimensional_besov_mappings}
Let $E$ and $F$ be finite-dimensional normed spaces, and let $\sigma>\max\{0,\frac{1}{\tau}-1\}$ for
$0<\tau<\infty$.
\begin{enumerate}
\item If $L\colon E\to F$ is linear, then
\begin{equation*}
    L\colon B^\sigma_{\tau,\tau}(I;E)
    \rightarrow B^\sigma_{\tau,\tau}(I;F)
\end{equation*}
is bounded.
\item If $C\colon E\to E$ is linear, $g\in
B^\sigma_{\tau,\tau}(I;E)\cap L^2(I;E)$, and $z_0\in E$, then the solution of
\begin{equation*}
    z'(t)+Cz(t)=g(t),\qquad z(0)=z_0,
\end{equation*}
satisfies
\begin{equation*}
    z\in B^{\sigma+1}_{\tau,\tau}(I;E)\cap H^1(I;E).
\end{equation*}
\end{enumerate}
\end{lemma}

\begin{proof}
For the first assertion, finite differences commute with $L$, and therefore
\begin{equation*}
    \omega_m(Lv,\rho)_{L^\tau(I;F)}
    \leq \norm{L}{}
    \omega_m(v,\rho)_{L^\tau(I;E)}.
\end{equation*}
Insertion in \eqref{eq:besov_norm_appendix} proves the claim.
For the second assertion, variation of constants gives
\begin{equation}\label{eq:variation_constants_appendix}
    z(t)=e^{-tC}z_0+
    e^{-tC}\int_0^t e^{rC}g(r)\,\normalfont\text{d}r.
\end{equation}
Multiplication by a smooth matrix-valued function is bounded on
$B^\sigma_{\tau,\tau}(I;E)$.  Moreover, the primitive maps
$B^\sigma_{\tau,\tau}(I;E)\cap L^2(I;E)$ into
$B^{\sigma+1}_{\tau,\tau}(I;E)$.  Indeed, one can show for $\tau\geq1$ that
\begin{equation*}
   \seminorm{v}{B^{\sigma+1}_{\tau,\tau}(I;E)} \lesssim  \seminorm{v'}{B^{\sigma}_{\tau,\tau}(I;E)}.
\end{equation*}
For $0<\tau<1$, choose an integer $m>\sigma$ and use differences
of orders $m$ and $m+1$ in the Besov seminorms of $v'$ and $v$,
respectively.  Since $v$ is an absolutely continuous primitive,
the non-periodic modulus estimate
\cite[Theorem~3.4]{KOLOMOITSEV201812}, applied componentwise, gives
\begin{equation*}
    \begin{aligned}
    \omega_{m+1}(v,\rho)_{L^\tau(I;E)}^\tau
    \lesssim
    \rho^\tau\omega_m(v',\rho)_{L^\tau(I;E)}^\tau
    +
    \rho\int_0^\rho
        \eta^{\tau-2}
        \omega_m(v',\eta)_{L^\tau(I;E)}^\tau
        \,\normalfont\text{d}\eta.
    \end{aligned}
\end{equation*}
Multiplying by $\rho^{-(\sigma+1)\tau-1}$, integrating over
$(0,\tend)$, and applying Tonelli's theorem yields
\begin{equation*}
    \begin{aligned}
    \seminorm{v}{B^{\sigma+1}_{\tau,\tau}(I;E)}^\tau
    \lesssim
    \seminorm{v'}{B^\sigma_{\tau,\tau}(I;E)}^\tau
    +
    \int_0^{\tend}
        \eta^{\tau-2}
        \omega_m(v',\eta)_{L^\tau(I;E)}^\tau
        \left(
            \int_\eta^{\tend}
                \rho^{-(\sigma+1)\tau}
                \,\normalfont\text{d}\rho
        \right)
        \,\normalfont\text{d}\eta.
    \end{aligned}
\end{equation*}
The assumption $\sigma>\frac1\tau-1$ implies
$(\sigma+1)\tau>1$, and hence
\begin{equation*}
    \int_\eta^{\tend}
        \rho^{-(\sigma+1)\tau}
        \,\normalfont\text{d}\rho
    \leq
    \frac{\eta^{1-(\sigma+1)\tau}}
         {(\sigma+1)\tau-1}.
\end{equation*}
Consequently,
\begin{equation*}
    \begin{aligned}
    \seminorm{v}{B^{\sigma+1}_{\tau,\tau}(I;E)}^\tau
    &\lesssim
    \seminorm{v'}{B^\sigma_{\tau,\tau}(I;E)}^\tau
    +
    \int_0^{\tend}
        \eta^{-\sigma\tau-1}
        \omega_m(v',\eta)_{L^\tau(I;E)}^\tau
        \,\normalfont\text{d}\eta
    \\
    &\lesssim
    \seminorm{v'}{B^\sigma_{\tau,\tau}(I;E)}^\tau.
    \end{aligned}
\end{equation*}
Moreover, $v'\in L^2(I;E)$ ensures that its primitive $v$ belongs
to $H^1(I;E)$ and hence to $L^\tau(I;E)$, so the full Besov
quasi-norm is finite.
Applying the primitive estimate and the boundedness of smooth
matrix multiplication to
\eqref{eq:variation_constants_appendix} yields the claimed Besov
regularity.  Finally, variation of constants also gives
$z\in L^2(I;E)$, and therefore $z'=g-Cz\in L^2(I;E)$, so that
$z\in H^1(I;E)$.
\end{proof}
\begin{theorem}[Temporal regularity in finite-dimensional subspaces]
\label{thm:temporal_regularity_subspaces}
Let $0<\tau<\infty$ and $s>\max\{0,\tfrac1\tau-1\}$, and assume that the
right-hand side satisfies
\begin{equation}\label{eq:data_besov_assumption}
    f\in B^{s}_{\tau,\tau}(I;V^\star)\cap L^2(I;V^\star),
\end{equation}
for some finite-dimensional Hilbert space $V$.
Let $W\subset V$ be a finite-dimensional subspace, and let $\iota_W\colon W\to V$
denote the inclusion and $\iota_W^\star\colon V^\star\to W^\star$ the
restriction of functionals.  We denote by
$\mathcal R_W\colon W\to W^\star$ the Riesz map associated with the inner
product inherited from $V$ and set
\begin{equation*}
    A_W:=\iota_W^\star A\iota_W,
\end{equation*}
for some linear $A : V \to V^\star$.
Then, for every
$u_{0,W}\in W$, the solution of
\begin{equation}\label{eq:parabolic_problem_W}
\partial_tu_W+A_Wu_W=\iota_W^\star f,
    \qquad
    u_W(0)=u_{0,W},
\end{equation}
satisfies
\begin{equation*}
    u_W\in B^{s+1}_{\tau,\tau}(I;W)\cap H^1(I;W).
\end{equation*}
\end{theorem}
\begin{proof}
The map $\mathcal R_W^{-1}\iota_W^\star$ is bounded and linear from
$V^\star$ to $W$.  Applying the first part of
Lemma~\ref{lem:finite_dimensional_besov_mappings} gives
\begin{equation*}
    g:=\mathcal R_W^{-1}\iota_W^\star f
    \in B^{s}_{\tau,\tau}(I;W)\cap L^2(I;W).
\end{equation*}
Applying $\mathcal R_W^{-1}$ to \eqref{eq:parabolic_problem_W} gives the
finite system of linear ordinary differential equations
\begin{equation*}
    \partial_tu_W+\mathcal R_W^{-1}A_Wu_W=g
\end{equation*}
with constant coefficients.  Since $s>\max\{0,\tfrac1\tau-1\}$, the second
part of Lemma~\ref{lem:finite_dimensional_besov_mappings} applies and yields
$u_W\in B^{s+1}_{\tau,\tau}(I;W)\cap H^1(I;W)$.
\end{proof}

\section*{AI Use Disclosure}
OpenAI Codex with ChatGPT 6 (Astra) was used to assist with checking
mathematical correctness and editing the manuscript. All statements were
independently checked by the authors.

\section*{Acknowledgements}
This work was funded by the Deutsche Forschungsgemeinschaft (DFG, German
Research Foundation), Project-ID 258734477, SFB 1173, by the Austrian Science
Fund (FWF), special research programme ``Taming complexity in PDE systems''
(SFB F65) and project I6667-N, and by the European Research Council (ERC) under
the European Union's Horizon 2020 research and innovation programme (grant
agreement No. 101125225).

\end{document}